\documentclass[english,11pt]{smfart}

\usepackage{etex}
\usepackage{tcolorbox}

\usepackage{amsbsy}
\usepackage{amsmath,amsfonts,amssymb,amsthm,mathrsfs,mathtools}

\usepackage{bm}

\usepackage[a4paper,vmargin={3cm,3cm},hmargin={3.5cm,3.5cm}]{geometry}
\usepackage[font=sf, labelfont={sf,bf}, margin=1cm]{caption}
\usepackage{graphicx}
\usepackage{epsfig}
\usepackage{latexsym}
\usepackage{xcolor}
\usepackage{ae,aecompl}
\usepackage{soul,framed}
\usepackage{comment}

\usepackage{xcolor}
\usepackage[pdfpagemode=UseNone,bookmarksopen=false,colorlinks=true,urlcolor=blue,citecolor=blue,citebordercolor=blue,linkcolor=blue]{hyperref}
\usepackage{smfhyperref}
\usepackage[capitalize]{cleveref}

\usepackage{pstricks}
\usepackage{enumerate}
\usepackage{tikz,animate,media9}						
\usepackage{todonotes}
\usepackage{pifont}
\usepackage{bm,marvosym}
\usepackage{algorithm}
\usepackage{algorithmic}

\usepackage{bbm}

\usepackage{tcolorbox}

\definecolor{aleacolor}{rgb}{0.16,0.59,0.78}

\hypersetup{
	breaklinks,
	colorlinks=true,
	linkcolor=aleacolor,
	urlcolor=aleacolor,
	citecolor=aleacolor}

\newcount\colveccount
\newcommand*\colvec[1]{
	\global\colveccount#1
	\begin{pmatrix}
		\colvecnext
	}
	\def\colvecnext#1{
		#1
		\global\advance\colveccount-1
		\ifnum\colveccount>0
		\\
		\expandafter\colvecnext
		\else
	\end{pmatrix}
	\fi
}

\newcommand{\ndN}{\mathbb{N}}

\newcommand{\ndR}{\mathbb{R}}
\newcommand{\ndC}{\mathbb{C}}

\renewcommand{\Pr}[1]{\mathbb{P}(#1)}

\newcommand{\Prb}[1]{\mathbb{P}\left(#1\right)}

\newcommand{\Ex}[1]{\mathbb{E}[#1]}

\newcommand{\Exb}[1]{\mathbb{E}\left[#1\right]}

\newcommand{\Va}[1]{\mathbb{V}[#1]}

\newcommand{\one}{{\mathbbm{1}}}

\newcommand{\convd}{\,{\buildrel \mathrm{d} \over \longrightarrow}\,}

\newcommand{\convv}{\,{\buildrel \mathrm{v} \over \longrightarrow}\,}

\newcommand{\convp}{\,{\buildrel \mathrm{p} \over \longrightarrow}\,}

\newcommand{\eqdist}{\,{\buildrel \mathrm{d} \over =}\,}

\newcommand{\dd}{\mathrm d}

\newcommand{\cA}{\mathcal{A}}
\newcommand{\cB}{\mathcal{B}}
\newcommand{\cC}{\mathcal{C}}

\newcommand{\cG}{\mathcal{G}}
\newcommand{\cH}{\mathcal{H}}

\newcommand{\cK}{\mathcal{K}}

\newcommand{\cN}{\mathcal{N}}
\newcommand{\cO}{\mathcal{O}}
\newcommand{\cP}{\mathcal{P}}
\newcommand{\cQ}{\mathcal{Q}}

\newcommand{\cS}{\mathcal{S}}

\newcommand{\cU}{\mathcal{U}}

\newcommand{\Sym}{\mathrm{Sym}}

\newcommand{\mA}{\mathsf{A}}

\newcommand{\mE}{\mathsf{E}}

\newcommand{\mH}{\mathsf{H}}

\newcommand{\mN}{\mathsf{N}}

\newcommand{\mP}{\mathsf{P}}

\newcommand{\mS}{\mathsf{S}}

\newcommand{\mU}{\mathsf{U}}

\newcommand{\mfA}{\mathfrak{A}}

\newcommand{\mfR}{\mathfrak{R}}

\newcommand{\mfT}{\mathfrak{T}}

\newcommand{\bs}{\mathbf{s}}

\newcommand{\Aut}{\mathrm{Aut}}
\newcommand{\Autp}{\mathrm{Aut}^+}
\newcommand{\Autm}{\mathrm{Aut}^-}

\newtheorem{theorem}{Theorem}[section]

\newtheorem{corollary}[theorem]{Corollary}
\newtheorem{proposition}[theorem]{Proposition}
\newtheorem{lemma}[theorem]{Lemma}

\numberwithin{equation}{section}

\keywords{asymptotic enumeration; unlabelled planar graphs; Walsh index series}

\title{\textbf{Asymptotic enumeration of unlabelled planar graphs}}
\date{}

\author{Benedikt Stufler}

\address[Benedikt Stufler]{Vienna University of Technology}
\email{benedikt.stufler at tuwien.ac.at}

\begin{document}

\vspace {-0.5cm}

\begin{abstract}
	We resolve the classical and fundamental asymptotic enumeration problem of unlabelled planar graphs, which remained open for over seven decades. For explicit constants $\kappa, \rho>0$ we establish the formula
	\[
		g_n \sim \kappa n^{-7/2} \rho^{-n}
	\]
	for the number $g_n$ of unlabelled planar graphs with a given number $n$ of vertices that tends to infinity. Our approach yields similar formulas for the classes of connected and two-connected unlabelled planar graphs.
\end{abstract}


\maketitle

\section{Introduction}

We resolve the long-standing problem of determining the asymptotic number of unlabelled planar graphs. We prove precise asymptotic formulas for  simple planar graphs, as well as rooted and unrooted connected and two-connected simple planar graphs, in each case counted up to isomorphism. The result settles the asymptotic form of a classical enumeration problem already mentioned by Harary in 1955~\cite{zbMATH03110757} that had remained unresolved through more than seven decades of work on planar graphs and maps.

In his 1960 survey, Harary wrote that the enumeration of planar graphs was ``entirely untouched''~\cite[p.~88]{zbMATH03155303}. Tutte's 1963 census of rooted planar maps~\cite{zbMATH03187384} established a rich enumerative theory for graphs equipped with an embedding. The passage from maps to abstract graphs, however, requires accounting for the different embeddings of the same graph. For $3$-connected planar graphs, Whitney's uniqueness theorem provides a link between graph and map enumeration. The polyhedral asymptotics of Richmond and Wormald~\cite{zbMATH03781197} and the asymmetry results of Bender and Wormald~\cite{zbMATH03897726} resolved the $3$-connected case. In 1982, Walsh developed general relations for unlabelled graph enumeration through connectivity decompositions~\cite{zbMATH03702699}, and in 1987 Liskovets and Walsh presented their ten-step programme towards counting planar graphs~\cite{zbMATH04055646}. In their 2002 work, Bender, Gao and Wormald~\cite{MR1946145} determined the asymptotic number of labelled $2$-connected planar graphs.  Gim\'enez and Noy~\cite{zbMATH05859407} achieved a breakthrough in 2009 proving that the number $\ell_n$ of simple planar graphs on the vertex set $[n]$ satisfies
\[
	\ell_n\sim a n^{-7/2}\gamma_{\mathrm{l}}^{n}n!,
\]
where $a>0$ and $\gamma_{\mathrm{l}}\approx27.22687$. Their result resolved a history of rougher estimates by \cite{MR1946145,MR1973264,MR2047234,MR1393702} and also provided the basis for a detailed study of random labelled planar graphs. See Noy's survey~\cite{MR3727618}. 

The key argument of Gim\'enez and Noy's proof of their enumerative breakthrough involves an analytic integration step. An alternative approach employing ``combinatorial integration'' was  given later by Chapuy, Fusy, Kang and Shoilekova~\cite{MR2465772}. A third proof was presented by Stufler~\cite{zbMATH07665039} by deducing the asymptotic number of connected graphs from the number of $2$-connected graphs using results for the big-jump domain by Denisov, Dieker and Shneer \cite[Cor. 2.1]{MR2440928} and properties of subexponential probability distributions. See Foss, Korshunov and Zachary~\cite{MR3097424}.

For unlabelled planar graphs, the large number of symmetries makes a transfer of the asymptotic formula for labelled planar graphs impossible.  In particular, the unlabelled growth constant is strictly larger than $\gamma_{\mathrm{l}}$. See~\cite[Section~7]{zbMATH05859407}. A large number of occurrences of small symmetric subgraphs typically yields a large number of symmetries. Even at the $3$-connected level, asymmetry of large components leaves the symmetries of small components to be taken into account. In 2009, Gagarin, Labelle, Leroux and Walsh~\cite[Section~5.3]{MR2524178} described the enumeration of unlabelled planar graphs as ``one of the classical fundamental open problems in graph theory and combinatorics''. Likewise, the problem was singled out as a prominent open question by Noy, Requil\'e and Ru\'e~\cite{zbMATH07680235} in 2023.

Precise unlabelled asymptotics were obtained for restricted subclasses. Bodirsky, Fusy, Kang and Vigerske~\cite{MR2350456} enumerated unlabelled outerplanar graphs, and Drmota, Fusy, Kang, Kraus and Ru\'e~\cite{MR2873207} introduced the  general notion of subcritical graph classes that also include unlabelled series-parallel graphs. They proved asymptotic enumeration formulas which in the unrooted case exhibit the subexponential factor $n^{-5/2}$. For the cubic planar class, Bodirsky, Gr\"opl and Kang~\cite{zbMATH05255661} obtained structural counting recurrences and uniform random generation. The analysis of triangulation symmetries was developed by Brown~\cite{MR168485} and Kang and Spr\"ussel~\cite{zbMATH06841878}. Asymptotic numbers of unlabelled cubic planar graphs were recently obtained by Stufler~\cite{Stufler2026Cubic}, marking the first asymptotic enumeration formula for a critical class of unlabelled planar graphs.

Our main theorem concludes the seven-decade-long history of the asymptotic enumeration problem of planar graphs. Let $c_n^\bullet$, $c_n$ and $g_n$ denote, respectively, the numbers of isomorphism classes of vertex-rooted connected, connected, and arbitrary simple planar graphs on $n$ vertices. Likewise, let $b_n^\bullet$ and $b_n$ denote the numbers of isomorphism classes of two-connected simple planar graphs with and without a root vertex. All graphs are finite and undirected, and isomorphisms of rooted graphs are required to preserve the root.

\begin{theorem}
	\label{te:main}
	There are constants $\rho, \varrho, \kappa,\kappa_1,\kappa_1^\bullet, \kappa_2,\kappa_2^\bullet >0$ such that
	\begin{align*}
		g_n\sim\kappa n^{-7/2}\rho^{-n}, \qquad
		c_n\sim\kappa_1 n^{-7/2}\rho^{-n}, \qquad
		c_n^\bullet\sim\kappa_1^\bullet n^{-5/2}\rho^{-n} 
	\end{align*}
	and
	\begin{align*}
		b_n\sim\kappa_2 n^{-7/2}\varrho^{-n}, \qquad
		b_n^\bullet\sim\kappa_2^\bullet n^{-5/2}\varrho^{-n}
	\end{align*}
	as $n$ tends to infinity.
\end{theorem}

Numerical approximation of the involved constants yields $\rho \approx 0.036$ and $\varrho \approx 0.037$ without rounding. Our proof strategy builds a fruitful connection between systems of equations for enumerative generating functions and heavy-tailed phenomena in probability theory. We start at the Tutte decomposition of planar networks and their Walsh index series determined by Gagarin, Labelle, Leroux and Walsh~\cite{MR2524178}. Using bounds on the number of symmetric three-connected planar graphs by Bender and Wormald~\cite{zbMATH03897726} as well as precise bivariate enumerative estimates in the three-connected case by Bender and Richmond~\cite{zbMATH03836076} and Bender and Wormald~\cite{zbMATH04059436} we verify that unlabelled planar networks form a critical class. We prove uniform local counterparts of tail asymptotics due to Asmussen and Foss~\cite[Thm.~1(ii)]{zbMATH07163694} for the population of subcritical heavy-tailed multivariate branching processes. See Theorem~\ref{thm:tree} below. The recursive systems of generating series for unlabelled planar networks match those for the population of such a process. Applying the estimates on local probabilities to unlabelled planar networks determines their precise asymptotic number and yields concentration bounds on the number of fixed vertices and edges of coupled automorphisms. These bounds enable us to de-root the networks and obtain asymptotic counting formulas for two-connected unlabelled planar graphs. The block decomposition of connected rooted graphs yields a coupling with a branching process constructed for general block-weighted classes of unlabelled graphs by Stufler~\cite{zbMATH06918043}. For subcritical graph classes~\cite{MR2873207}, which are the focus of~\cite{zbMATH06918043}, this branching process is critical with a light-tailed offspring distribution. In the present setting of the critical class of unlabelled planar graphs, this branching process is subcritical with a heavy-tailed offspring distribution. This facilitates again the application of our results on branching processes and allows us to pass to connected unrooted planar graphs. We perform the final step to unlabelled planar graphs without connectivity constraints using estimates on unlabelled Gibbs partitions by Stufler~\cite{zbMATH07359155} which encompass the relevant multiset decomposition of an unlabelled planar graph into its connected components.

The framework we establish in this work, and in particular the connection to branching processes, constitutes a solid foundation for the analysis of random unlabelled planar graphs, which so far has been almost untouched. In follow-up works we aim to perform a comprehensive probabilistic analysis of their typical shape.

\subsection*{Notation}
We use the convention that $\ndN = \{1, 2, \ldots\}$ and $\ndN_0 = \{0, 1, 2, \ldots\}$ denote the sets of positive and nonnegative integers. For each $n \in \ndN_0$ we set $[n] = \{1, \ldots, n\}$. In particular,~$[0]=\emptyset$. All considered random variables are defined on a common probability space whose measure is denoted by $\mathbb{P}$. Unspecified limits are taken as $n$ tends to infinity.
We use $\convd$ and $\convp$ to denote convergence in distribution and probability. We let $\convv$ denote convergence in the vague topology. Equality in distribution is denoted by $\eqdist$. 
We let $O_{\mathrm{p}}(1)$ denote an unspecified random variable $X_n$ of a stochastically bounded sequence $(X_n)_{n \ge 1}$. 
The total variation distance is denoted by $d_{\mathrm{TV}}$. 
For a random variable $X$ and some event $E$ we use the notation $\Ex{X,E} = \Ex{X \one_E}$ with $\one_E$ denoting the indicator variable for $E$.

For a power series $f(x) \in \ndR[[x]]$ we let $[x^n]f(x)$ denote the $n$th coefficient of~$f$. We say a power series $g(x)$ dominates $f(x)$ coefficient-wise if $[x^n]f(x) \le [x^n]g(x)$ for all~$n \in \ndN_0$. We denote this by $f(x) \le_{\mathrm{coeff}} g(x)$. We use similar notations for multivariate power series.

We let $O(1)$  denote an unspecified sequence $a_n$ with $\limsup_{n \to \infty} |a_n| < \infty$. Depending on the context, $a_n$ may depend on further parameters $t_1, t_2, \ldots$. If we state that the $O$ term is uniform for some range of these parameters, it means that $\limsup_{n \to \infty} \sup_{t_1, t_2, \ldots} |a_n| < \infty$, with the indices $t_1, t_2, \ldots$ constrained to that range. Given a sequence $b_n$ we use the short notation $O(b_n)$ for $b_n O(1)$. We use similar conventions for the $o$-notation and $\Theta$-notation defined as follows. The term $o(1)$ denotes an unspecified sequence that tends to zero as $n$ tends to infinity. The term $\Theta(1)$ denotes an unspecified sequence $\bar{a}_n$ such that there exist $c,C>0$ and $N>0$ such that for all $n>N$ we have $c < \bar{a}_n < C$.

\section{Tutte decomposition and Walsh index series for planar networks}
\label{sec:tuttedecomp}

We recall the Tutte decomposition of planar networks and their Walsh index series following Gagarin, Labelle, Leroux and Walsh~\cite{MR2524178}.

\subsection{Planar networks}

\label{sec:pn}

All graphs considered in this paper are simple, unless stated otherwise. Let $0$ and $1$ be two  vertices, called the \emph{poles}.  The \emph{link} is the graph consisting only of vertices $0$ and $1$ joined by a single edge $01$.  Apart from the link, a planar network is a finite (simple) connected graph $N$ with poles $0$ and $1$ and at least one \emph{internal} or non-pole vertex such that the graph
\begin{align*}
	\overline{N} = N \cup \{01\}
\end{align*}
is planar and $2$-connected. The edge $01$ is added only when it is not already present.  View the edge between the poles as oriented from $0$ to $1$. We do not consider the graph consisting of two isolated poles as a network. 

Let $\Autp(N)$ be the group of automorphisms of $N$ that fix both poles, and let $\Autm(N)$ be the set of automorphisms interchanging them. The latter may be empty.  When it is not, multiplication by any chosen element  $\tau \in \Autm(N)$ gives a bijection \[
\Autp(N) \longrightarrow \Autm(N), \qquad \sigma \mapsto \tau \sigma.
\]
For $\sigma\in\Autp(N)\cup\Autm(N)$, let $v_i(\sigma)$ be the number of cycles of $\sigma$ of length $i$ on internal vertices.  An orbit of $i$ edges is called \emph{cylindrical} when $\sigma^i$ fixes the two ends of each edge separately, and \emph{M\"obius} when $\sigma^i$ interchanges them.  Denote the numbers of these two kinds of edge orbit by $c_i(\sigma)$ and $m_i(\sigma)$. The Walsh weight of $(N,\sigma)$ is defined by
\begin{align*}
	w(N,\sigma)= \left(\prod_{i\ge1}x_i^{v_i(\sigma)}\right) \left(\prod_{i\ge1}a_i^{c_i(\sigma)} \right)\left(\prod_{i\ge1}b_i^{m_i(\sigma)}\right).
\end{align*}
When the pole edge is present in $N$, it contributes $a_1$ for a pole-preserving automorphism and $b_1$ for a pole-reversing automorphism.  

Two networks are termed isomorphic if there exists a graph isomorphism between them that maps $0$ to $0$ and $1$ to $1$. Let $\cA$ be an isomorphism-closed class of networks, and fix a transversal $\mfA$ of its pole-preserving isomorphism classes.  Define the Walsh index series
\begin{align*}
	W_{\cA}^{+}(\boldsymbol x,\boldsymbol a,\boldsymbol b)&=\sum_{N\in\mfA} \frac{1}{|\Autp(N)|} \sum_{\sigma\in\Autp(N)}w(N,\sigma),\\
	W_{\cA}^{-}(\boldsymbol x,\boldsymbol a,\boldsymbol b)&=\sum_{N\in\mfA} \frac{1}{|\Autp(N)|} \sum_{\sigma\in\Autm(N)}w(N,\sigma).
\end{align*}
The second inner sum is understood to be zero when no pole-reversing automorphism exists. Note also that if $\Autm(N) \ne \emptyset$, then $|\Autp(N)| = |\Autm(N)|$. By Burnside's lemma, we may define the ordinary generating series
\begin{align*}
	\cA(x,y)&=W_{\cA}^{+} (x,x^2,\ldots;y,y^2,\ldots;y,y^2,\ldots),\\
	\cA^\tau(x,y)&=W_{\cA}^{-}(x,x^2,\ldots;y,y^2,\ldots;y,y^2,\ldots)
\end{align*}
so that $\cA(x,y)$ counts all network isomorphism classes by internal vertices and edges, while $\cA^\tau(x,y)$ counts exactly those isomorphism classes admitting a pole-interchanging automorphism. For a series $F=F(\boldsymbol x,\boldsymbol a,\boldsymbol b)$ and $r\ge1$, write
\begin{align*}
	F_{\langle r  \rangle}=F(x_r,x_{2r},\ldots;a_r,a_{2r},\ldots;b_r,b_{2r},\ldots).
\end{align*}
For additional series $U(\boldsymbol x,\boldsymbol a,\boldsymbol b)$ and $V(\boldsymbol x,\boldsymbol a,\boldsymbol b)$  we set
\begin{align*}
	F[\boldsymbol x;U;V] := F(\boldsymbol x;U_{\langle 1 \rangle},U_{\langle 2 \rangle},\ldots;V_{\langle 1 \rangle},V_{\langle 2 \rangle},\ldots).
\end{align*}

\subsection{The Tutte decomposition}

\label{sec:tutte}

Let $\cN$ denote the class of planar networks. The Tutte decomposition partitions $\cN$ into series networks $\cS$, parallel networks $\cP$, and polyhedral networks $\cH$, yielding
\begin{align}
	\label{eq:wn}
	W_{\cN}^{\pm} = W_{\cS}^{\pm}+W_{\cP}^{\pm}+W_{\cH}^{\pm}.
\end{align}

\subsubsection*{Series networks.}
The class $\cS$ of series networks consists of the networks $N$ without a pole edge that have a cut vertex. Since $\overline N$ is $2$-connected, every cut vertex of such a network separates the poles. These vertices therefore determine a unique ordered chain $N_1, N_2, \ldots, N_k$, $k \ge 2$, of non-series networks such that $N$ is obtained by identifying the second pole of $N_i$ with the first pole of $N_{i+1}$ for all $1 \le i \le k-1$. This construction is called a series composition of networks. The first pole of $N_1$ and the second pole of $N_k$ are the poles of the resulting network. Any pole-preserving automorphism of $N$ fixes each cut vertex of $N$ and hence specialises to a pole-preserving automorphism of $N_i$ for each $1 \le i \le k$. Hence
\begin{align}
	\label{eq:wsp1}
	W_{\cS}^+ = \sum_{i \ge 2} \left(W_\cP^+ + W_\cH^+\right)^i x_1^{i-1} = \frac{\left(W_\cP^+ + W_\cH^+\right)^2 x_1}{1 - x_1 \left(W_\cP^+ + W_\cH^+\right)}.
\end{align}
From~\eqref{eq:wn} it follows that
\begin{align}
	\label{eq:wsp2}
	W_{\cN}^+ = \sum_{i \ge 1} \left(W_\cP^+ + W_\cH^+\right)^i x_1^{i-1} = \frac{W_\cP^+ + W_\cH^+}{1 - x_1 \left(W_\cP^+ + W_\cH^+\right)}.
\end{align}
By~\eqref{eq:wn} this is equivalent to
\begin{align}
	\label{eq:wsp3}
	W_{\cS}^{+}=\frac{x_1\left(W_{\cN}^{+}\right)^2}{1+x_1W_{\cN}^{+}}.
\end{align}
A pole-reversing automorphism $\sigma$ of $N$ maps $N_{i}$ to $N_{k-i+1}$ in a pole-interchanging way for each $1 \le i \le k$. This way, $\sigma^2$ is a pole-preserving automorphism of $N_{i}$. All internal-vertex-cycle and edge-cycle lengths of $\sigma^2 \vert_{N_{i}}$ are doubled in $\sigma$ if $i \ne k-i+1$. If $i=k-i+1$ (that is, if $k$ is odd and $i = (k+1)/2$), then $\sigma$ restricts to a pole-reversing automorphism of $N_{i}$. Hence
\begin{align}
	\label{eq:wss1}
	W_\cS^- &= \left(x_1 + x_2\left(W_\cP^- + W_\cH^-\right)\right) \sum_{i \ge 1} \left( \left( W_\cP^+ \right)_{\langle 2 \rangle} + \left( W_\cH^+ \right)_{\langle 2 \rangle} \right)^ix_2^{i-1}  \\
	&= \left(x_1 + x_2\left(W_\cP^- + W_\cH^-\right)\right)  \frac{ \left( W_\cP^+ \right)_{\langle 2 \rangle} + \left( W_\cH^+ \right)_{\langle 2 \rangle} }{1 - x_2 \left( \left( W_\cP^+ \right)_{\langle 2 \rangle} + \left( W_\cH^+ \right)_{\langle 2 \rangle} \right) }. 	\nonumber
\end{align}
Note that~\eqref{eq:wsp2} implies
\[
	\left(W_\cN^+\right)_{\langle2\rangle} =  \sum_{i\ge1}\left(\left(W_\cP^+\right)_{\langle2\rangle}+\left(W_\cH^+\right)_{\langle2\rangle}\right)^i x_2^{i-1}.
\]
Consequently, 
\begin{align}
	\label{eq:wss4}
	W_\cS^-=\left(x_1+x_2\left(W_\cP^-+W_\cH^-\right)\right)\left(W_\cN^+\right)_{\langle2\rangle}.
\end{align}

Alternatively, we may view $N$ as the series composition of $N_1$, $N'$ and $N_k$ with $N'$ denoting the possibly empty series composition of $N_2, \ldots, N_{k-1}$. By analogous arguments we arrive at
\begin{align}
	\label{eq:wss2}
	W_{\cS}^{-}=\left(x_1+x_2W_{\cN}^{-}\right)\left(W_{\cN}^{+}-W_{\cS}^{+}\right)_{\langle2\rangle}.
\end{align}
This yields
\begin{align}
	\label{eq:wss3}	W_{\cS}^{-}=\frac{\left(x_1+x_2W_{\cN}^{-}\right)\left(W_{\cN}^{+}\right)_{\langle2\rangle}}{1+x_2\left(W_{\cN}^{+}\right)_{\langle2\rangle}}.
\end{align}

\subsubsection*{Parallel networks.}
Besides the networks containing their pole edge, the class $\cP$ of parallel networks contains precisely the $2$-connected networks for which $\{0,1\}$ is a separating pair. For ease of notation we let $\cK$ denote the class of non-parallel networks so that
\begin{align}
	\label{eq:wk}
	W_{\cK}^{\pm}=W_{\cS}^{\pm}+W_{\cH}^{\pm}.
\end{align}
In particular, each network in $\cK$ has non-adjacent poles.

A parallel network is  obtained by taking an unordered collection of $\cK$-networks with disjoint sets of internal vertices, making a binary choice of whether to add the link network or not, and identifying all $0$ poles with each other and identifying the $1$ poles with each other. We refer to these components as \emph{branches}. If the link network is included, it also counts as a branch. We count the link network as a parallel network and all other parallel networks are required to have at least two branches.

An automorphism of a parallel network permutes the non-link branches (and fixes the link network if it is a branch). For a pole-preserving automorphism, a cycle of $r$ branches contributes $r^{-1}\left(W_{\cK}^{+}\right)_{\langle r\rangle}$. Since the branches are unordered, the factor $r^{-1}$ is necessary  to avoid over-counting. We arrive at
\begin{align}
	\label{eq:wpp1}
	W_{\cP}^{+}&=(1+a_1)\exp\left(\sum_{r\ge1}\frac{\left(W_{\cK}^{+}\right)_{\langle r\rangle}}{r}\right)-1-W_{\cK}^{+}.
\end{align}
Subtracting $1 + W_\cK^+$ is necessary to ensure the constraint in the definition of parallel networks that excludes zero branches  or a single non-link branch.

For a pole-reversing automorphism $\sigma$ of a parallel network with a cycle of $r$ branches, the power $\sigma^r$  preserves the poles when $r$ is even and reverses them when $r$ is odd. The corresponding contributions are therefore $r^{-1}\left(W_{\cK}^{+}\right)_{\langle r\rangle}$ for even $r$ and $r^{-1} \left(W_{\cK}^{-}\right)_{\langle r\rangle}$ for odd $r$. Hence
\begin{align}
	W_{\cP}^{-}&=(1+b_1)\exp\left(\sum_{\substack{r\ge1\\r\ \mathrm{odd}}}\frac{\left(W_{\cK}^{-}\right)_{\langle r\rangle}}{r}+\sum_{\substack{r\ge1\\r\ \mathrm{even}}}\frac{\left(W_{\cK}^{+}\right)_{\langle r\rangle}}{r}\right)-1-W_{\cK}^{-}. \label{eq:parallel-walsh-minus}
\end{align}

\subsubsection*{Polyhedral networks.}

Let $\cQ$ be the class of simple $3$-connected planar graphs on at least four vertices. Let $\cQ_{0,1}$ be the class of networks obtained by choosing an edge of a graph in $\cQ$, labelling its endpoints $0$ and $1$, and deleting that edge. For each network in $\cQ_{0,1}$ we fix once and for all time an orientation of each edge, and refer to this orientation as its canonical orientation. Every polyhedral network is obtained uniquely from a core in $\cQ_{0,1}$ by replacing each core edge with a network in $\cN$. That is, for any edge $uv$ of the core with its canonical orientation from $u$ to $v$ we delete the edge $uv$, take an arbitrary planar network $N_{uv}$, and identify the $0$ pole of $N_{uv}$ with $u$ and the $1$ pole of $N_{uv}$ with $v$.

An automorphism $\sigma$ of a polyhedral network induces an automorphism $\bar{\sigma}$ of its core and permutes the edge replacements. For a cylindrical cycle of $\bar{\sigma}$ with $r$ core edges, the map $\sigma^r$ preserves the poles of networks attached at these $r$ core edges, giving the contribution $\left(W_{\cN}^{+}\right)_{\langle r\rangle}$. For a M\"obius cycle of $\bar{\sigma}$ with $r$ core edges, the map $\sigma^r$ reverses the poles of each component, giving $\left(W_{\cN}^{-}\right)_{\langle r\rangle}$. The substitution rule~\cite[Thm.~15]{MR2524178} gives the Walsh index series for the class $\cH$ of polyhedral networks
\begin{align}
	\label{eq:wh}
	W_{\cH}^{\pm}=W_{\cQ_{0,1}}^{\pm}[\boldsymbol x;W_{\cN}^{+};W_{\cN}^{-}].
\end{align}

\section{Block decomposition and Walsh index series for graphs}
\label{sec:bd}

We briefly recall the block decomposition of connected graphs and the resulting equations of cycle index sums. We refer the reader to~\cite[Sec. 4.2]{MR1629341} for a detailed exposition.

\subsection{Walsh index sums for graphs}

For any isomorphism-closed class $\cA$ of finite simple graphs and any integer $n \ge 0$ we let $\cA[n]$  denote the set of graphs in $\cA$ with vertex set $[n]$. For any graph $A$ in $\cA$ we let $\Aut(A)$ denote the set of graph automorphisms of $A$. A pair $(A, \sigma)$ with $\sigma \in \Aut(A)$ is called a \emph{symmetry}. As before, let $v_j(\sigma)$, $c_j(\sigma)$ and $m_j(\sigma)$ denote the numbers of vertex cycles, cylindrical edge cycles and M\"obius edge cycles of length $j$ of $\sigma$. We set
\[
	\Sym_\cA[n] = \{ (A, \sigma) \mid A \in \cA[n], \sigma \in \Aut(A)\}
\]
and define the Walsh index series
\begin{align*}
	W_{\cA}(\boldsymbol{x}; \boldsymbol{a}; \boldsymbol{b}) = \sum_{n \ge 0} \frac{1}{n!}\sum_{(A, \sigma) \in \Sym_\cA[n]} \prod_{j \ge 1} x_j^{v_j(\sigma)} a_j^{c_j(\sigma)} b_j^{m_j(\sigma)}.
\end{align*}
By Burnside's lemma we obtain the ordinary generating series of~$\cA$ by
\begin{align*}
	\cA(x) = W_{\cA}(x,x^2, \ldots; \boldsymbol{1}; \boldsymbol{1}),
\end{align*}
with the convention $\boldsymbol{1} = (1,1, \ldots)$. That is, $[x^n]\cA(x)$ counts the number of unlabelled graphs in $\cA$ with $n$ vertices. 

The class $\cA^\bullet$ of (vertex) rooted graphs in $\cA$ is formed by taking all ways of marking a vertex of a graph in $\cA$. Any isomorphism between rooted graphs is required to map root vertices to each other. Accordingly, symmetries of the class $\cA^\bullet$ are required to preserve the root vertex, and we define $\Sym_{\cA^\bullet}[n]$ accordingly. We set
\[
	W_{\cA^\bullet} = x_1 \frac{\partial W_\cA}{\partial x_1}, \qquad \cA^\bullet(x) = W_{\cA^\bullet}(x, x^2, \ldots; \boldsymbol{1}; \boldsymbol{1}).
\]
Hence $\cA^\bullet(x)$ is the ordinary generating series for unlabelled rooted graphs in $\cA$. 

The class $\cA'$ of derived graphs in $\cA$ is defined similarly, except that the marked vertex has a fixed placeholder label and is not counted in the total number of vertices. Let
\[
	W_{\cA'} = \frac{\partial W_\cA}{\partial x_1}, \qquad \cA'(x) = W_{\cA'}(x, x^2, \ldots; \boldsymbol{1}; \boldsymbol{1}).
\]
In general, $\cA'(x)$ is not necessarily the derivative of $\cA(x)$. The class $\cA''$ of doubly derived graphs is obtained by iterating this construction, with $W_{\cA''} = \frac{\partial^2 W_\cA}{\partial x_1^2}$.

We let $\cA^\to$ denote the class of all graphs obtained by taking a graph from $\cA$ and distinguishing and orienting a root edge. Any isomorphism between graphs with an oriented root edge is required to preserve start vertices and end vertices of the root edges. We set
\[
	W_{\cA^\to} = 2a_1 \frac{\partial W_\cA}{\partial a_1}, \qquad \cA^\to(x) = W_{\cA^\to}(x, x^2, \ldots; \boldsymbol{1}; \boldsymbol{1}).
\]
Hence $\cA^\to(x)$ is the ordinary generating series for unlabelled graphs in $\cA$ with an oriented root edge.

\subsection{Block decomposition}

A block of a connected graph is a maximal two-connected subgraph. We count the link graph as $2$-connected. Any two distinct blocks intersect at most at one vertex. The cut vertices of the graph are precisely the vertices where at least two blocks intersect.

Let $\cC$ and $\cB$ denote the classes of connected  and two-connected planar graphs. The block decomposition~\cite[Prop. 2 in Sec. 4.2]{MR1629341} states
\begin{align}
	\label{eq:block}
	\cC^\bullet(x) = x \exp\Bigl(\sum_{i \ge 1} \frac{1}{i} W_{\cB'}(\cC^\bullet(x^i), \cC^\bullet(x^{2i}), \ldots ; \boldsymbol{1}; \boldsymbol{1}) \Bigr). 
\end{align}
This is because for any connected rooted planar graph we may consider the set of blocks containing the root vertex. Thus the graph decomposes into a root vertex~$o$, a collection of derived two-connected planar graphs whose marked placeholder vertices get identified with $o$, and for each normal vertex $v$ (i.e. all but the marked placeholder vertex) of this collection a rooted connected planar graph whose root vertex gets identified with $v$. We refer the reader to~\cite[Sec. 4.2]{MR1629341} for details.

We may write
\begin{align}
	\cC^\bullet(x) = \mathscr{E}(x, \cC^\bullet(x)),
\end{align}
for
\begin{align*}
	\mathscr{E}(x,u) = x \exp\Bigl(\sum_{i \ge 2} \frac{1}{i} W_{\cB'}(\cC^\bullet(x^i), \cC^\bullet(x^{2i}), \ldots ; \boldsymbol{1}; \boldsymbol{1})  + W_{\cB'}(u, \cC^\bullet(x^{2}), \ldots ; \boldsymbol{1}; \boldsymbol{1})\Bigr).
\end{align*}

\subsection{Two-connected planar graphs and networks}

We let $\cB_{0,1}$ denote the class of all planar networks obtained by taking a graph from $\cB^\to$, deleting the root edge and declaring its start and end vertices the south and north poles. It will be notationally convenient to allow the case of two poles and no edge as an exception. By~\cite[Prop.~16]{MR2524178}
\begin{align}
	\label{eq:bed}
	x_1^2 W_{\cB_{0, 1}}^+ = 2 \frac{\partial W_{\cB}}{\partial a_1}, \qquad
	x_2 W_{\cB_{0, 1}}^- = 2 \frac{\partial W_{\cB}}{\partial b_1}. 
\end{align}
The class $\cN$ of planar networks relates to $\cB_{0,1}$ by
\begin{align}
	\label{eq:bn}
	W_{\cN}^+ = (1 + a_1)W_{\cB_{0, 1}}^+ - 1, \qquad W_{\cN}^- = (1 + b_1)W_{\cB_{0, 1}}^- - 1.
\end{align}
This is because for each network in $\cB_{0,1}$ we may add the root edge or not, except for the case of two poles and no edges where we always have to add the edge to obtain a network from $\cN$.

\subsection{Dissymmetry theorem}

We let $\cO$ denote the class of cycle graphs of length at least three. With $\varphi$ denoting Euler's totient function, the Walsh index series of $\cO$ is given by
\begin{align*}
	W_{\cO}(\boldsymbol{x};\boldsymbol{a};\boldsymbol{b}) = \sum_{n \ge 3} \frac{1}{2n} \sum_{d \mid n} \varphi(d) (x_d a_d)^{n/d} + \frac{2x_1 b_1 + x_2 b_1^2 + x_1^2 a_2}{4} \, \frac{x_2 a_2}{1 - x_2 a_2}.
\end{align*}
This is due to the action of the dihedral group on polygons. See~\cite[Eq.~(31)]{MR2524178} for details. We recall the following consequence of the dissymmetry theorem:

\begin{proposition}[{\cite[Thm.~9, Cor.~10]{MR2524178}}]
	\label{pro:dissym}
	The Walsh index series for two-connected planar graphs is given by
	\begin{align}
		\label{eq:dis}
		W_{\cB} &= W_{\cQ}[\boldsymbol{x};W_{\cN}^{+};W_{\cN}^{-}] + W_{\cO}[\boldsymbol{x};W_{\cN}^{+} - W_{\cS}^{+};W_{\cN}^{-} - W_{\cS}^{-}]  \\
		&\quad + \frac{x_1^2}{2} \left(W_{\cN}^{+} - W_{\cK}^{+}(1 + W_{\cN}^{+}) + \frac{(W_{\cS}^{+})^2 - (W_{\cS}^{+})_{\langle 2 \rangle}}{2}\right) \notag \\
		&\quad + \frac{x_2}{2} \left(W_{\cN}^{-} - W_{\cK}^{-}(1 + W_{\cN}^{-}) + \frac{(W_{\cS}^{-})^2 - (W_{\cS}^{+})_{\langle 2 \rangle}}{2}\right). \notag
	\end{align}
\end{proposition}

Similar to networks, $2$-connected planar graphs admit a Tutte decomposition into cycle graphs and $3$-connected graphs that are glued together at separating pairs of vertices. The first term in~\eqref{eq:dis} counts $2$-connected planar graphs with a marked $3$-connected component whose edges get substituted by networks. The second term counts $2$-connected planar graphs with a marked cycle component (of length at least three) whose edges get substituted by non-series networks. The remaining terms account for the link graph and for removing these marks. We refer the reader to~\cite{MR2524178} for details.

\section{Three-connected planar maps and networks}
\label{sec:isopmg}

A cornerstone of this paper is the fact established by Bender and Wormald~\cite{zbMATH03897726} that only an exponentially small proportion of $3$-connected planar maps of a given size admit non-trivial automorphisms. We recall the relevant background as well as generating series and properties of c-nets by Bender and Richmond~\cite{zbMATH03836076}.

\subsection{Three-connected planar maps}

A planar map is a cellular embedding of a connected multigraph in the sphere, considered up to orientation-preserving homeomorphism.  A rooted map carries a distinguished oriented edge, with the incident face on its right taken as the outer face. By Whitney's uniqueness theorem~\cite{zbMATH03008955}, an unlabelled $3$-connected planar graph has a unique spherical embedding up to homeomorphism. These homeomorphisms need not be orientation-preserving. Hence a $3$-connected planar graph may correspond to one or two planar maps. Moreover, any graph automorphism of a $3$-connected planar map is induced by a homeomorphism of the sphere that likewise may be orientation-preserving or orientation-reversing.

\begin{lemma}[{\cite[Propositions~2.1--2.3]{Stufler2026Cubic}}]
	\label{le:reaut}
	Let $G$ be a $3$-connected planar graph, let $\{u,v\}$ be an edge of $G$, and let $a$ be the number of automorphisms of $G$ fixing $u$ and $v$ separately.
	\begin{enumerate}
		\item We have $a\in\{1,2\}$.  A non-identity automorphism fixing both endpoints $u$ and $v$ reverses the orientation of the sphere and is an involution.
		\item The set of automorphisms interchanging $u$ and $v$ is either empty or has size $a$, and every such automorphism is an involution.
		\item The graph rooted at the oriented edge from $u$ to $v$ gives rise to exactly $2/a$ rooted planar maps (without vertex labels).
	\end{enumerate}
\end{lemma}

Let $q_{n,m}$ be the number of (simple) $3$-connected planar maps with $n$ vertices and $m$ edges, rooted at an oriented edge, and set
\begin{align*}
	\cQ_{\mathrm{map}}(x,y)=\sum_{n\ge4}\sum_m q_{n,m}x^ny^m.
\end{align*}
Let $n \ge 4$. Since a $3$-connected graph with $n$ vertices has minimum degree at least three and a simple planar graph with $n$ vertices has at most $3n-6$ edges, only indices $\lceil3n/2\rceil\le m\le3n-6$  may satisfy $q_{n,m}>0$. 

\begin{proposition}[{\cite[Theorem~4.1]{zbMATH03897726}}]
	\label{pro:expmap}
	Let $q_{n,m}^{\mathrm{sym}}$ denote the number of rooted $3$-connected planar maps with $n$ vertices and $m$ edges that admit a non-identity graph automorphism of the underlying unrooted graph.  There are constants $K>0$ and $\eta\in]0,1[$ such that for all $n \ge 4$ and $m$ with  $\lceil3n/2\rceil\le m\le3n-6$ it holds that 
	\[
		q_{n,m}^{\mathrm{sym}} \le K\eta^n q_{n,m}.
	\]
\end{proposition}
\begin{proof}
	Let $n$ and $m$ be in the specified range. Euler's formula gives that any $3$-connected planar map with $n$ vertices and $m$ edges has $f=m-n+2$ faces with $1/2<f/n<2$. By~\cite[Theorem~4.1]{zbMATH03897726} it follows that the number of  unrooted $3$-connected planar maps with $n$ vertices and $m$ edges whose underlying graph admits a non-trivial automorphism is bounded by $C \theta^n q_{n,m}$ for constants $C>0$ and $0< \theta<1$ that do not depend on $n$ or $m$.  Each such unrooted map corresponds to at most $4m$ rooted maps. By $m \le 3n-6$ it follows that
	\[
		q_{n,m}^{\mathrm{sym}}  \le C 4(3n-6) \theta^n q_{n,m}.
	\]
	Selecting a constant $\theta < \eta < 1$ and a sufficiently large constant $K$ without any dependence on $n$ or $m$ we obtain
	\[
		C 4(3n-6) \theta^n \le K \eta^n.
	\]This completes the proof.
\end{proof}

\subsection{Asymptotic formulas for parameter-dependent sums}

We recall a standard approximation result for sums with parameter dependence. For $\sigma>0$, let
\[
\varphi_{\sigma^2}(x) := \frac{1}{\sqrt{2\pi \sigma^2}} \exp\left(-\frac{x^2}{2\sigma^2}\right), \qquad x\in\ndR,
\]
denote the density of a centred normal distribution with variance $\sigma^2$.

\begin{lemma}
	\label{le:sum}
	Let $\beta > 2$. Let $I$ be a compact space and let $A,\mu,\sigma^2\colon I \to ]0,\infty[$ be continuous. For $\theta \in I$ and $m,n \ge 1$, let $p_{m,n}(\theta) \ge 0$ be given. Set
	\[
		x_{m,n}(\theta) := \frac{n-\mu(\theta)m}{\sqrt{m}}.
	\]
	Suppose that for each fixed $R > 0$ we have
	\[
		m^{\beta + 1/2} p_{m,n}(\theta) = A(\theta) \varphi_{\sigma^2(\theta)}(x_{m,n}(\theta)) + o(1)
	\]
	uniformly for $\theta \in I$ and $m$ satisfying $|x_{m,n}(\theta)| \le R$. Suppose that there are constants $c_1,c_2,B > 0$  such that $c_1 < 1/\mu(\theta) < c_2$ for all $\theta \in I$ and
	\[
		p_{m,n}(\theta) \le \frac{B m^{-\beta - 1/2}}{1+x_{m,n}(\theta)^2}
	\]
	for $n$ large enough, $\theta \in I$,  and $c_1 n \le m \le c_2 n$. Suppose that
	\[
		\sup_{\theta \in I} \sum_{m \notin [c_1 n,c_2 n]} p_{m,n}(\theta) = o(n^{-\beta}).
	\]
	Then
	\[
		\sum_{m \ge 1} p_{m,n}(\theta) \sim A(\theta) \mu(\theta)^{\beta - 1} n^{-\beta}
	\]
	uniformly in $\theta \in I$ as $n \to \infty$.
\end{lemma}
\begin{proof}
	Let $(\theta_n)_{n \ge 1}$ denote an arbitrary sequence in $I$. We evaluate $A,\mu,\sigma^2$ and $p_{m,n}$ at $\theta_n$. To simplify notation, we omit this dependence throughout the proof. 
	
	For $s \in \ndR$ let $m(s) := \lfloor n/\mu + s \sqrt{n} \rfloor$ and set $f_n(s) := n^{\beta + 1/2} p_{m(s),n}$ if $c_1n \le m(s) \le c_2n$ and $f_n(s) :=0$ otherwise. This way
	\[
		\int_{\ndR} f_n(s)\,\dd s = n^{\beta} \sum_{c_1 n \le m \le c_2 n} p_{m,n}.
	\]
	Let $s$ be fixed. Note that
	\begin{align}
		\label{eq:fo1}
		0 \le \frac{n}{\mu} + s\sqrt{n} - m(s) < 1.
	\end{align}
	Hence
	\[
		x_{m(s),n} = \frac{n-\mu m(s)}{\sqrt{m(s)}} = \frac{-\mu s + O(n^{-1/2})}{\sqrt{m(s) / n}} = -\mu^{3/2}s + o(1).
	\]
	Both $1/\mu - c_1$ and $c_2 - 1/\mu$ are positive and uniformly bounded away from zero. Hence $c_1 n \le m(s) \le c_2 n$ for all large $n$ (when evaluating $\mu$ at $\theta_n \in I$). Since $\mu$ and $\sigma^2$ are bounded  away from zero and infinity, it follows that
	\begin{align*}
		f_n(s) = \left(\frac{n}{m(s)}\right)^{\beta + 1/2} \bigl(A \varphi_{\sigma^2}(x_{m(s),n}) + o(1)\bigr) = A\mu^{\beta + 1/2} \varphi_{\sigma^2}(\mu^{3/2}s) + o(1).
	\end{align*}
	
	We are going to apply dominated convergence to $f_n(s) - A\mu^{\beta + 1/2} \varphi_{\sigma^2}(\mu^{3/2}s)$. The following bounds are uniform in $s$. If $c_1 n \le m(s) \le c_2 n$ then by~\eqref{eq:fo1} 
	\[
		0 \le \frac{1}{\sqrt{n}}\left(\frac{n}{\mu} + s\sqrt{n} - m(s)\right) = s + \frac{n - \mu m(s)}{\mu\sqrt{n}} = s + \frac{\sqrt{m(s)/n}}{\mu} x_{m(s),n} < \frac{1}{\sqrt{n}}.
	\]
	Since $m(s)/n \le c_2$ and $1/\mu < c_2$, it follows that
	\[
		|s| \le \frac{1}{\sqrt{n}} + \frac{\sqrt{m(s)/n}}{\mu}|x_{m(s),n}| \le 1 + c_2^{3/2}|x_{m(s),n}|.
	\]
	Using $(a + b)^2 \le 2(a^2 + b^2)$ it follows that for some constant $C>0$
	\[
		1 + s^2 \le 3 + 2c_2^3 x_{m(s),n}^2 \le C(1 + x_{m(s),n}^2).
	\]
	Hence
	\[
		f_n(s) = n^{\beta + 1/2} p_{m(s),n} \le  B\left(\frac{n}{m(s)}\right)^{\beta + 1/2} \frac{1}{1 + x_{m(s),n}^2} \le \frac{BC}{c_1^{\beta + 1/2}(1 + s^2)}.
	\]
	This upper bound remains valid when $m(s) \notin [c_1 n,c_2 n]$. Furthermore, for some constants $C',c'>0$ we have
	\[
		A\mu^{\beta + 1/2} \varphi_{\sigma^2}(\mu^{3/2}s) \le C'\exp(-c's^2).
	\]
	Hence we may apply dominated convergence, yielding
	\[
		\int_{-\infty}^\infty \left|f_n(s) - A\mu^{\beta + 1/2} \varphi_{\sigma^2}(\mu^{3/2}s)\right|\,\dd s \to 0.
	\]
	Hence
	\begin{align*}
		n^{\beta} \sum_{c_1 n \le m \le c_2 n} p_{m,n} &= \int_{-\infty}^\infty f_n(s)\,\dd s \\
		&= A\mu^{\beta + 1/2} \int_{-\infty}^\infty \varphi_{\sigma^2}(\mu^{3/2}s)\,\dd s + o(1) \\
		&= A\mu^{\beta - 1} + o(1).
	\end{align*}
	By the last assumption of the lemma this remains valid when the sum index $m$ ranges over all positive integers. This completes the proof.
\end{proof}

\subsection{Three-connected planar networks}

Set
\begin{align}
	\label{eq:qdef}
	Q(x,y)=\frac{\cQ_{\mathrm{map}}(x,y)}{2x^2y}=\frac12\sum_{n\ge4}\sum_m q_{n,m}x^{n-2}y^{m-1}.
\end{align}

\begin{proposition}
	\label{pro:contribu}
	The series $Q(x_1,a_1)$ is precisely the contribution to the Walsh index series $W_{\cQ_{0,1}}^{+}$ of the summands corresponding to trivial automorphisms. 
\end{proposition}
\begin{proof}
	If a network from $\cQ_{0,1}$ only admits the identity as an automorphism, then by Lemma~\ref{le:reaut} it corresponds to two rooted planar maps and gets counted twice by $q_{n,m}$. In the complementary case, Lemma~\ref{le:reaut} ensures that it has precisely two automorphisms and corresponds to exactly one rooted planar map.
\end{proof}

The formula of Mullin and Schellenberg for rooted $c$-nets \cite{MR0218275}, in the form used by Bender, Gao and Wormald~\cite[Eq.~(9)]{MR1946145}, gives
\begin{align}
	\label{eq:qexp}
	Q(x,y)=\frac{y}{2} \left(\frac1{1+xy}+\frac1{1+y}-1-\frac{(1+u(x,y))^2(1+v(x,y))^2}{(1+u(x,y)+v(x,y))^3}\right),
\end{align}
where $u(x,y)$ and $v(x,y)$ are the unique bivariate power series with non-negative coefficients that  satisfy $u(0,0)=v(0,0)=0$ and solve the equations
\begin{align}
	\label{eq:uv}
	u=xy(1+v)^2,\qquad v=y(1+u)^2.
\end{align}
The implicit function theorem ensures that $u(x,y)$ and $v(x,y)$ converge in a neighbourhood of $(0,0)$. Set 
\begin{align*}
	\chi(t)=\frac{(1+3t)(1-t)^3}{16t^3},\qquad \psi(t)=\frac{3t^2}{(1-t)(1+3t)},\qquad 0<t<1.
\end{align*}
Note that
\[
\frac{\partial \chi}{\partial t}(t)=-\frac{3(1-t)^2(1+t)^2}{16t^4}<0,
\]
so $\chi$ is a strictly decreasing bijection from $]0,1[$ onto $]0,\infty[$. Hence for all $x>0$ we may set
\begin{align*}
	\zeta(x)=\psi(\chi^{-1}(x)) >0.
\end{align*}
We also set
\begin{align}
	\label{eq:u0v0}
	u_0 := \frac{1}{3\chi^{-1}(x)}, \qquad v_0 := \frac{1 + 3\chi^{-1}(x)}{3(1 - \chi^{-1}(x))}
\end{align}
so that
\begin{align}
	\label{eq:uv0}
	x\zeta(x) = \frac{u_0}{(1 + v_0)^2}, \qquad \zeta(x) = \frac{v_0}{(1 + u_0)^2}, \qquad 4u_0v_0 = (1 + u_0)(1 + v_0).
\end{align}

Bender and Richmond~\cite{zbMATH03836076} and Bender and Wormald~\cite{zbMATH04059436} determined bivariate asymptotic formulas for the coefficients of  $Q(x,y)$. We determine the following uniform expression as a relatively direct consequence of their results using Lemma~\ref{le:sum}.

\begin{proposition}
	\label{pro:kcore}
	With $u_0$ and $v_0$ as in~\eqref{eq:u0v0} and $p = v_0/(1 + v_0)$, we have
	\begin{align*}
		[y^n]Q(x,y) &\sim \frac{1 + 2p}{2 \cdot 3^5 x\zeta(x) (u_0 v_0)^3 \sqrt{2\pi p}} n^{-5/2} \zeta(x)^{-n}
	\end{align*}
	uniformly for $x$ in any compact subinterval of $]0,\infty[$.
\end{proposition}
\begin{proof}
	Let $x$ vary in a compact subinterval of $]0, \infty[$. Let $i, j \ge 3$. A planar map with $i + 1$ vertices and $j + 1$ faces has $i + j$ edges. By~\eqref{eq:qdef} it follows that for $m \ge 6$
	\[
		2x \zeta(x)^{m} [y^{m-1}]Q(x,y) = \sum_{i + j = m} q_{i + 1,m} x^i \zeta(x)^m.
	\]
	By \cite[Thm. 2]{zbMATH04059436} we have uniformly as $i + j$ tends to infinity,
	\begin{align}
		\label{q:local}
		q_{i + 1,i + j} \sim \frac{1}{3^5 ij} \binom{2i}{j + 3} \binom{2j}{i + 3}
	\end{align}
	when the binomial coefficients are nonzero. Otherwise $q_{i + 1,i + j} = 0$.  Set $q := \frac{u_0}{1 + u_0}$. By~\eqref{eq:uv0} we have 
	\[
		4pq = \frac{4u_0v_0}{1 + u_0 + v_0 + u_0v_0} = 1.
	\]
	For $t= \chi^{-1}(x)$ we have $p = \frac{1 + 3t}{4}$ and $q = \frac{1}{1 + 3t}$. Hence both $p$ and $q$ stay in a compact subinterval of $]0,1[$ when $x$ stays in a compact subinterval of $]0,\infty[$. By~\eqref{eq:uv0} we obtain for $i + j = m$ 
	\begin{align}
		\label{eq:tbinom}
		\binom{2i}{j + 3} \binom{2j}{i + 3} x^i \zeta(x)^m &= \binom{2i}{j + 3} \binom{2j}{i + 3} (x\zeta(x))^i \zeta(x)^j \\
		&= \frac{\Prb{\mathrm{Bin}(2i,p) = j + 3} \Prb{\mathrm{Bin}(2j,q) = i + 3}}{(u_0 v_0)^3}. \nonumber
	\end{align}
	
	We aim to apply Lemma~\ref{le:sum} for $\beta = 5/2$ to the sum $\sum_{i = 3}^{m - 3} q_{i + 1,m} x^i \zeta(x)^m$. Set $z := \frac{m - (1 + 2p)i}{\sqrt{i}} = \frac{j - 2pi}{\sqrt{i}}$. This way $j/i = 2p + z / \sqrt{i}$. Using the local limit theorem for the binomial distribution it follows that when $z$ remains bounded we have as $m \to \infty$
	\begin{align*}
		\sqrt{i} \Prb{\mathrm{Bin}(2i,p) = j + 3} &= \varphi_{2p(1 - p)}(z) + o(1), \\
		\sqrt{i} \Prb{\mathrm{Bin}(2j,q) = i + 3} &= \varphi_{1 - q}(-2qz) + o(1).
	\end{align*}
	Since $4pq = 1$, we have
	\[
		\sigma^2(x) := \left(\frac{1}{2p(1 - p)} + \frac{4q^2}{1 - q}\right)^{-1} = \frac{2p(1 - p)(4p - 1)}{1 + 2p}.
	\]
	Using~\eqref{q:local} it follows that uniformly for bounded $z$ as $m \to \infty$
	\begin{align}
		\label{eq:sa1}
		i^3 q_{i + 1,m} x^i \zeta(x)^m \sim \frac{\varphi_{2p(1 - p)}(z) \varphi_{1 - q}(-2qz)}{3^5 (u_0 v_0)^3 2p}
		= \frac{\varphi_{\sigma^2(x)}(z)}{3^5 (u_0 v_0)^3 \sqrt{2\pi p(1 + 2p)}}. 
	\end{align}
	This verifies the first assumption of Lemma~\ref{le:sum} with $\mu(x) = 1 + 2p$ and $A(x) = (3^5 (u_0 v_0)^3 \sqrt{2\pi p(1 + 2p)})^{-1}$. Let $c_1 = 1/3$ and $c_2 = 2/3$. Since $1/4 < p < 1$ we have $c_1 < 1/\mu(x) < c_2$. We have $q_{i + 1,m} = 0$ unless $j + 3 \le 2i$ and $i + 3 \le 2j$. In particular, all summands of $\sum_{i = 3}^{m - 3} q_{i + 1,m} x^i \zeta(x)^m$ equal zero unless $\frac{m}{3} + 1 \le i \le \frac{2m}{3} - 1$. 
	
	Hence in order to apply Lemma~\ref{le:sum} it remains to verify that for some $C>0$
	\begin{align}
		\label{eq:sa2}
		q_{i + 1,m} x^i \zeta(x)^m \le \frac{C i^{-3}}{1 + z^2}
	\end{align}
	for all large enough $m$ and $m/3 \le i \le 2m/3$. Note that in this range $i/2 \le j \le 2i$. When $z$ is bounded,~\eqref{eq:sa2} follows readily from~\eqref{eq:sa1}. Suppose  that $|z| \ge 1$. By standard properties of the binomial distribution it holds that
	\begin{align}
		\label{eq:binni}
		\Prb{\mathrm{Bin}(n,r) = k} \le \frac{1}{|k - nr|}, \qquad k \ne nr, \quad 0<r<1, \quad 0 \le k \le n.
	\end{align}
	To see this, note that $\Prb{\mathrm{Bin}(n,r) = k'} \ge \Prb{\mathrm{Bin}(n,r) = k}$ for all integers $k'$ from $k$ to $\lfloor (n + 1)r \rfloor$, and there are at least $|k - nr|$ such integers.
	
	By the definition of $z$ and $4pq = 1$ we have
	\[
		j + 3 - 2ip = z\sqrt{i} + 3, \qquad i + 3 - 2jq = -2qz\sqrt{i} + 3.
	\]
	Using~\eqref{eq:binni}, $q>1/4$ and $|z|\ge 1$ it follows that
	\begin{align*}
		\Prb{\mathrm{Bin}(2i,p) = j + 3} \Prb{\mathrm{Bin}(2j,q) = i + 3} \le \frac{1}{(|z|\sqrt{i} - 3)(|z|\sqrt{i}/2 - 3)} =O(1 / (iz^2)).
	\end{align*}
	Using~\eqref{q:local}, \eqref{eq:tbinom}, $j \ge i/2$ and $|z| \ge 1$ it follows that
	\[
		q_{i + 1,m} x^i \zeta(x)^m = O\left(\frac{1}{ij} \frac{1}{iz^2}\right) = O\left(\frac{i^{-3}}{1 + z^2}\right).
	\]
	This verifies~\eqref{eq:sa2}. Hence we may apply Lemma~\ref{le:sum}, yielding
	\begin{align*}
		2x \zeta(x)^{m} [y^{m-1}]Q(x,y) = \sum_{i = 3}^{m - 3} q_{i + 1,m} x^i \zeta(x)^m \sim A(x) \mu(x)^{3/2} m^{-5/2}.
	\end{align*}
	Setting $m = n + 1$ it follows that
	\begin{align*}
		[y^n]Q(x,y) \sim \frac{A(x) \mu(x)^{3/2}}{2x\zeta(x)} n^{-5/2} \zeta(x)^{-n} = \frac{1 + 2p}{2 \cdot 3^5 x\zeta(x) (u_0 v_0)^3 \sqrt{2\pi p}} n^{-5/2} \zeta(x)^{-n} 
	\end{align*}
	uniformly for $x$ in any compact subinterval of $]0,\infty[$.
\end{proof}

\subsection{Boundary values}

The following equations on boundary values of the series $Q(x,y)$ all follow from identities established by Bender and Richmond~\cite{zbMATH03836076}. They are crucial for ensuring that unlabelled planar networks form a critical class in the next section. Hence we provide an explicit justification. To stay consistent with previous sections we derive them from~\eqref{eq:qexp} and~\eqref{eq:uv}.

\begin{proposition}[{\cite{zbMATH03836076}}]
	\label{pro:ccurv}
	For all $0<t<1$,
	\begin{align*}
		Q(\chi(t),\psi(t))&=\frac{5t^4(1-t)}{2(t+3)(2t+1)(3t+1)^2},\\
		\frac{\partial Q}{\partial y}(\chi(t),\psi(t))&=\frac{t^2(1-t)^2(17t^4+146t^3+419t^2+288t+58)}{2(t+3)^2(2t+1)^2(3t+1)^2}, \\
		\frac{\partial Q}{\partial x}(\chi(t),\psi(t))&=\frac{128t^7(t+6)}{(1-t)^2(t+3)^2(3t+1)^4}.
	\end{align*}
\end{proposition}
\begin{proof}
	For fixed $x > 0$ the system of equations~\eqref{eq:uv} is well-conditioned in the sense of Bell, Burris and Yeats~\cite[Def.~1]{zbMATH05799449}. By~\eqref{eq:uv0} we have
	\[
		u_0 = x \zeta(x) (1+v_0)^2,\qquad v_0=\zeta(x)(1+u_0)^2.
	\]
	That is, $(u_0, v_0)$ solves~\eqref{eq:uv} at $y = \zeta(x)$. The Jacobian of $(xy(1 + v)^2,y(1 + u)^2)$ with respect to $u$ and $v$ at $(y,u,v) = (\zeta(x),u_0,v_0)$ is given by
	\[
	\begin{pmatrix}
		0 & 2x\zeta(x)(1 + v_0) \\
		2\zeta(x)(1 + u_0) & 0
	\end{pmatrix}.
	\]
	By~\eqref{eq:uv0} we have
	\[
		4x\zeta(x)^2(1 + u_0)(1 + v_0) = \frac{4u_0v_0}{(1 + u_0)(1 + v_0)} = 1.
	\]
	Hence the Jacobian has eigenvalues $1$ and $-1$. By~\cite[Thm.~21(d)]{zbMATH05799449} it follows that $u(x,\cdot)$ and $v(x,\cdot)$ have radius of convergence $\zeta(x)$ and
	\begin{align}
		\label{eq:u00v}
		u(x,\zeta(x)) = u_0, \qquad v(x,\zeta(x)) = v_0.
	\end{align}
	
	Let $0 < y < \zeta(x)$. Since $\zeta$ is continuous there exists $x' > x$ with $y < \zeta(x')$. Hence $u$ and $v$ are finite at $(x',\zeta(x'))$ and hence analytic in a neighbourhood of $(x,y)$. By Proposition~\ref{pro:kcore} the same holds for $Q$.
	
	Write $u = u(x,y)$ and $v = v(x,y)$. By~\eqref{eq:qexp}
	\[
		2Q(x,y) = \frac{y}{1 + xy} + \frac{y}{1 + y} - y - \frac{y(1 + u)^2(1 + v)^2}{(1 + u + v)^3}.
	\]
	Taking logarithms in~\eqref{eq:uv} and differentiating with respect to $z \in \{x,y\}$ yields
	\begin{align*}
		\frac{\partial u}{\partial z} - \frac{2u}{1 + v}\frac{\partial v}{\partial z} &= u\frac{\partial}{\partial z}\log(xy), \\
		\frac{\partial v}{\partial z} - \frac{2v}{1 + u}\frac{\partial u}{\partial z} &= v\frac{\partial}{\partial z}\log y.
	\end{align*}
	Hence
	\begin{align}
		\label{eq:uvsum}
		\Bigl(\frac{2v}{1 + u} - 1\Bigr)\frac{\partial u}{\partial z} + \Bigl(\frac{2u}{1 + v} - 1\Bigr)\frac{\partial v}{\partial z} = -u\frac{\partial}{\partial z}\log x - (u + v)\frac{\partial}{\partial z}\log y.
	\end{align}
	Using
	\[
		\log\frac{(1 + u)^2(1 + v)^2}{(1 + u + v)^3} = 2\log(1 + u) + 2\log(1 + v) - 3\log(1 + u + v)
	\]
	and~\eqref{eq:uvsum} we obtain
	\begin{align*}
		&(1 + u + v)\frac{\partial}{\partial z}\log\frac{(1 + u)^2(1 + v)^2}{(1 + u + v)^3} \\
		&\qquad= \Bigl(\frac{2(1 + u + v)}{1 + u} - 3\Bigr)\frac{\partial u}{\partial z} + \Bigl(\frac{2(1 + u + v)}{1 + v} - 3\Bigr)\frac{\partial v}{\partial z} \\
		&\qquad= \Bigl(\frac{2v}{1 + u} - 1\Bigr)\frac{\partial u}{\partial z} + \Bigl(\frac{2u}{1 + v} - 1\Bigr)\frac{\partial v}{\partial z} \\
		&\qquad= -u\frac{\partial}{\partial z}\log x - (u + v)\frac{\partial}{\partial z}\log y.
	\end{align*}
	Hence
	\begin{align*}
		\frac{\partial}{\partial y}\log\frac{y(1 + u)^2(1 + v)^2}{(1 + u + v)^3} &= \frac{1}{y} - \frac{u + v}{y(1 + u + v)} = \frac{1}{y(1 + u + v)}, \\
		\frac{\partial}{\partial x}\log\frac{y(1 + u)^2(1 + v)^2}{(1 + u + v)^3} &= -\frac{u}{x(1 + u + v)}.
	\end{align*}
	Multiplying by $y(1 + u)^2(1 + v)^2/(1 + u + v)^3$ yields
	\begin{align*}
		\frac{\partial}{\partial y}\left(\frac{y(1 + u)^2(1 + v)^2}{(1 + u + v)^3}\right) &= \frac{(1 + u)^2(1 + v)^2}{(1 + u + v)^4}, \\
		\frac{\partial}{\partial x}\left(\frac{y(1 + u)^2(1 + v)^2}{(1 + u + v)^3}\right) &= -\frac{yu(1 + u)^2(1 + v)^2}{x(1 + u + v)^4}.
	\end{align*}
	Hence by~\eqref{eq:qexp} we have
	\begin{align*}
		2\frac{\partial Q}{\partial y}(x,y) &= \frac{1}{(1 + xy)^2} + \frac{1}{(1 + y)^2} - 1 - \frac{(1 + u)^2(1 + v)^2}{(1 + u + v)^4}, \\
		2\frac{\partial Q}{\partial x}(x,y) &= -\frac{y^2}{(1 + xy)^2} + \frac{yu(1 + u)^2(1 + v)^2}{x(1 + u + v)^4}.
	\end{align*}
	Letting $y \uparrow \zeta(x)$ we have $u \uparrow u_0$ and $v \uparrow v_0$ by~\eqref{eq:u00v}, and  $\frac{\partial Q}{\partial z}(x,y) \uparrow \frac{\partial Q}{\partial z}(x,\zeta(x))<\infty$ and $Q(x,y) \uparrow Q(x, \zeta(x))<\infty$ since $u_0, v_0<\infty$. By~\eqref{eq:uv0} we have $1 + u_0 + v_0 = 3u_0v_0$ and hence
	\[
	\frac{(1 + u_0)^2(1 + v_0)^2}{(1 + u_0 + v_0)^3} = \frac{16}{27u_0v_0}, \qquad \frac{(1 + u_0)^2(1 + v_0)^2}{(1 + u_0 + v_0)^4} = \frac{16}{81(u_0v_0)^2}.
	\]
	It follows that
	\begin{align*}
		2Q(x,\zeta(x)) &= \frac{\zeta(x)}{1 + x\zeta(x)} + \frac{\zeta(x)}{1 + \zeta(x)} - \zeta(x) - \frac{16\zeta(x)}{27u_0v_0}, \\
		2\frac{\partial Q}{\partial y}(x,\zeta(x)) &= \frac{1}{(1 + x\zeta(x))^2} + \frac{1}{(1 + \zeta(x))^2} - 1 - \frac{16}{81(u_0v_0)^2}, \\
		2\frac{\partial Q}{\partial x}(x,\zeta(x)) &= -\frac{\zeta(x)^2}{(1 + x\zeta(x))^2} + \frac{16\zeta(x)}{81xu_0v_0^2}.
	\end{align*}
	Substituting $x = \chi(t)$, $\zeta(x) = \psi(t)$ and the expressions for $u_0$ and $v_0$ in~\eqref{eq:u0v0} yields the asserted formulas.
\end{proof}

We record specific bounds that will be used later. We suppress the function argument $t$ in order to shorten the involved expressions.
\begin{lemma}
	\label{le:chipsiq}
	On the interval $t \in [5/8, 1[$ we have
	\begin{align}
		\label{eq:chipsi}
		\chi \psi &\le \frac{27}{640}, \\
		\label{eq:jq}
		\psi \bigl((1 + \chi \psi)^2 - 1\bigr) + 2(1 + \psi)(1 + \chi \psi)^2 \frac{\partial Q}{\partial y}(\chi, \psi) &< \frac{1}{5}, \\
		\label{eq:dq}
		\chi^2 \psi^2 + \frac{5}{4} \chi^2(1 + \chi \psi)^2 \Bigl(\psi^3 + 2(1 + \psi) \left(\frac{\partial Q}{\partial x}(\chi, \psi) + \psi^2 \frac{\partial Q}{\partial y}(\chi, \psi)\right)\Bigr) &< \frac{1}{145}.
	\end{align}
\end{lemma}
\begin{proof}
	We carry out the following calculations on rational functions using Mathematica. The function
	\begin{align*}
		\chi\psi = \frac{3(1-t)^2}{16t} 
	\end{align*}
	is decreasing for $t \in [5/8, 1[$. Evaluating at $t=5/8$ yields~\eqref{eq:chipsi}.
	
	By Proposition~\ref{pro:ccurv}, the left-hand side of~\eqref{eq:jq} equals
	\begin{align}
		\label{eq:jqleft}
		\frac{(1 - t)(17t^4 + 200t^3 + 914t^2 + 576t + 85)}{256(2t + 1)(3t + 1)}.
	\end{align}
	Taking the derivative yields
	\[
		-\frac{(t + 1)(t + 3)(153t^4 + 656t^3 + 474t^2 + 72t - 11)}{128(2t + 1)^2(3t + 1)^2}.
	\]
	The derivative is negative for $5/8 \le t < 1$, since $72t - 11 \ge 34$. Hence~\eqref{eq:jqleft} is  decreasing on $[5/8, 1[$ and evaluating at $t=5/8$ yields the upper bound
	\[
		\frac{3495745}{18087936} < \frac{1}{5}.
	\]
	This proves~\eqref{eq:jq}.
	
	By Proposition~\ref{pro:ccurv}  the left-hand side of~\eqref{eq:dq} simplifies to
	\begin{align}
		\label{eq:dqleft}
		\frac{(1 - t)^3(255t^5 + 2405t^4 + 8870t^3 - 2182t^2 + 23691t + 13041)}{262144t^2(2t + 1)}.
	\end{align}
	Its derivative equals
	\begin{multline*}
		-\frac{(1 - t)^2}{131072t^3(2t + 1)^2} \Bigl(1275t^7 + 9875t^6 + 29835t^5 \\
		+ 10971t^4 + 13801t^3 + 71073t^2 + 57489t + 13041\Bigr) < 0.
	\end{multline*}
	Thus~\eqref{eq:dqleft} is decreasing on $[5/8,1[$. Evaluating at $t=5/8$ yields the upper bound
	\[
		\frac{2905114329}{429496729600} < \frac{1}{145}.
	\]
	This proves~\eqref{eq:dq}.
\end{proof}

\section{Criticality of planar networks}
\label{sec:ncrit}

\subsection{Decomposition of non-series planar networks}

\label{sec:dnpn}

Let $\cU = \cP + \cH$ denote the class of (unlabelled) non-series planar networks. Set $\boldsymbol{1} = (1,1, \ldots)$. For any class $\cA \in \{\cN, \cS, \cP, \cH, \cU\}$,
\begin{align*}
	\mA^\pm = \mA^\pm(\boldsymbol x; a_1) = W_{\cA}^\pm(x_1, x_2, x_3, \ldots; a_1,\boldsymbol{1}; \boldsymbol{1}).
\end{align*}
For any integer $r \ge 2$ let
\begin{align*}
	\mA_r^\pm = \mA_r^\pm(\boldsymbol x; a_1) =  W_{\cA}^\pm(x_r, x_{2r}, x_{3r}, \ldots; \boldsymbol{1}; \boldsymbol{1}).
\end{align*}
Put
\begin{align*}
	\mE^+ &= \sum_{r \ge 2} \frac{\mS_r^+ + \mH_r^+}{r}, \\
	\mE^- &= \sum_{j \ge 1} \frac{\mS_{2j}^+ + \mH_{2j}^+}{2j} + \sum_{j \ge 1} \frac{\mS_{2j + 1}^- + \mH_{2j + 1}^-}{2j + 1}.
\end{align*}
From~\eqref{eq:wn},~\eqref{eq:wsp2} and~\eqref{eq:wss4} we obtain
\begin{align}
	\label{eq:tmcp}
	\mN^+ &= \frac{\mU^+}{1 - x_1 \mU^+}, \\
	\label{eq:tmcm}
	\mN^- &= (1 + x_2 \mN_2^+)\mU^- + x_1 \mN_2^+.
\end{align}
Lemma~\ref{le:reaut} implies that all non-trivial automorphisms that preserve or interchange the poles of a network from $\cQ_{0,1}$ are involutions. By Proposition~\ref{pro:contribu} this allows us to define
\begin{align*}
	D^{+}(x_1, x_2,a_1,a_2,b_1) &= W_{\cQ_{0,1}}^{+}-Q(x_1,a_1),\\
	D^{-}(x_1, x_2,a_1,a_2,b_1)&=W_{\cQ_{0,1}}^{-}.
\end{align*}
Hence $D^{+}$ is precisely the contribution of non-trivial pole-preserving automorphisms, while $D^{-}$ records all pole-reversing automorphisms. In particular, $D^-$ and $D^+$ have non-negative coefficients and~\eqref{eq:wh} yields
\begin{align}
	\label{eq:mh}
	\mH^+ &= Q(x_1, \mN^+) + D^+(x_1, x_2, \mN^+, \mN_2^+, \mN^-), \\
	\label{eq:mh2}
	\mH^- &= D^-(x_1, x_2, \mN^+, \mN_2^+, \mN^-).
\end{align}
Moreover,
\begin{align}
	\label{eq:dpdom}
	D^{+}(x,x^2,y,y^2,y) \le_{\mathrm{coeff}}  Q(x,y).
\end{align}
Since the number of pole-reversing automorphisms of a network is bounded by the number of pole-preserving automorphisms, we also have
\begin{align}
	\label{eq:dmdom}
	D^{-}(x,x^2,y,y^2,y) \le_{\mathrm{coeff}}  2 Q(x,y).
\end{align}
Equations~\eqref{eq:wpp1} and~\eqref{eq:parallel-walsh-minus} give
\begin{align}
	\label{eq:mpp}
	\mP^+ &= (1 + a_1) \exp(\mS^+ + \mH^+ + \mE^+) - 1 - \mS^+ - \mH^+, \\
	\label{eq:mpm}
	\mP^- &= 2 \exp(\mS^- + \mH^- + \mE^-) - 1 - \mS^- - \mH^-.
\end{align}
Using $\mS^\pm = \mN^\pm - \mU^\pm$ it follows that
\begin{align}
	\label{eq:mup}
	\mU^+ &= (1 + a_1) \exp(\mN^+ - \mU^+ + \mH^+ + \mE^+(\boldsymbol x)) - 1 - \mN^+ + \mU^+, \\
	\label{eq:mum}
	\mU^- &= 2 \exp(\mN^- - \mU^- + \mH^- + \mE^-(\boldsymbol x)) - 1 - \mN^- + \mU^-.
\end{align}
Set
\begin{align*}
	L^+(\boldsymbol x, a_1, u,v) := \frac{u}{1 - x_1 u}, \qquad L^-(\boldsymbol x, a_1, u,v) := v + (x_1 + x_2 v)\mN_2^+.
\end{align*}
Note that
\begin{align*}
	\Phi^+(\boldsymbol x, a_1, u,v) &:= (1 + a_1) \exp \bigl(L^+ - u + Q(x_1, L^+) + \mE^+ + D^+(x_1, x_2, L^+, \mN_2^+, L^-)\bigr)\\ &\quad\,\,\,- 1 - L^+ + u, \\
	\Phi^-(\boldsymbol x, a_1, u,v) &:= 2 \exp \bigl(L^- - v + \mE^-  + D^-(x_1, x_2, L^+, \mN_2^+, L^-)\bigr) - 1 - L^- + v
\end{align*}
have non-negative coefficients. $\Phi^-$ does not depend on $a_1$ and the only occurrence of $a_1$ in $\Phi^+$ is in the factor $1+ a_1$ before the exponential. Plugging~\eqref{eq:tmcp}--\eqref{eq:mh2} into~\eqref{eq:mup} and~\eqref{eq:mum} we obtain
\begin{align}
	\label{eq:tmns}
	\mU^\pm = \Phi^\pm(\boldsymbol x, a_1, \mU^+, \mU^-).
\end{align}

\subsection{Criticality for general parameters}
\label{sec:mnb}

Let $\bm{s} = (s_2, s_3, \ldots)$ denote a list of non-negative real numbers. Let $s_*$ denote the radius of convergence of $s_1 \mapsto \mN^+(s_1, \bs; 1)$ and set $\bs_* = (s_*, \bs; 1)$. Suppose that there exist $\lambda_1, \lambda_2, \ldots \ge 0$ with
\begin{align}
	\label{eq:cps}
	 \sum_{i \ge 1} \lambda_i \le s_*, \qquad s_j = \sum_{i \ge 1} \lambda_i^j, \quad (j \ge 2).
\end{align}

\begin{lemma}
	\label{le:mprd}
	Suppose that~\eqref{eq:cps} holds. If $s_* < 1$ and $\mN^+(\bs_*) < \infty$, then
	\begin{align}
		\label{eq:mnbbp}
		\mN^-(\bs_*) \le \mN^+(\bs_*),
	\end{align}
	and for every integer $r \ge 2$,
	\[
		\mN_r^-(\bs_*) \le \mN_r^+(\bs_*) \le \mN^+(\bs_*).
	\]
\end{lemma}
\begin{proof}
	For $j \ge 2$, monotonicity of $\ell^p$-norms gives $s_j^{1/j} \le s_2^{1/2}$ and
	\begin{align}
		\label{eq:pwn}
		\sup_{j \ge 2} s_j^{1/j} = \sqrt{s_2} \le \sum_{i \ge 1} \lambda_i \le s_*.
	\end{align}
	Note that $\mN^\pm(s_1, \bs; 1)$ is an evaluated cycle index sum, since all variables that mark edge cycles in the Walsh index series get substituted by $1$.  By the definitions in Section~\ref{sec:tuttedecomp}, any unlabelled planar network $N$ contributes 
	\[
	\frac{1}{|\Autp(N)|}\sum_{\sigma \in \mathrm{Aut}^\pm(N)}\prod_{j \ge 1} s_j^{v_j(\sigma)}
	\]
	to $\mN^\pm(s_1, \bs; 1)$. Since we assumed $\sum_{i \ge 1} \lambda_i \le s_*$, we may write $s_* = x + \sum_{i \ge 1} \lambda_i$ for some $x \ge 0$. With $s_j = \sum_{i \ge 1} \lambda_i^j$ for $j \ge 2$ by assumption and substituting $s_1$ by $s_*$ we obtain the expression
	\[
	f^\pm(N) := \frac{1}{|\Autp(N)|}\sum_{\sigma \in \mathrm{Aut}^\pm(N)} \Bigl(x + \sum_{i \ge 1} \lambda_i\Bigr)^{v_1(\sigma)} \prod_{j \ge 2} \Bigl(\sum_{i \ge 1} \lambda_i^j\Bigr)^{v_j(\sigma)}.
	\]
	There is a combinatorial interpretation of this expression. Consider all possible ways $\gamma$ to mark the internal vertices of $N$ with non-negative integers. Let $\mathrm{Aut}^\pm(N, \gamma)$ consist of the automorphisms in $\mathrm{Aut}^\pm(N)$ that preserve marks and fix every vertex marked $0$. This way,
	\[
	f^\pm(N) = 	\frac{1}{|\Autp(N)|}\sum_{\gamma} |\mathrm{Aut}^\pm(N, \gamma)|  x^{|\gamma^{-1}(0)|} \prod_{i \ge 1} \lambda_i^{|\gamma^{-1}(i)|} .
	\]
	If $\Autm(N, \gamma)$ is non-empty, choose $\tau \in \Autm(N, \gamma)$. As in Section~\ref{sec:pn} we have that multiplication by $\tau$ gives a bijection
	\[
	\Autp(N, \gamma) \longrightarrow \Autm(N, \gamma), \qquad \sigma \longmapsto \tau\sigma.
	\]
	In particular, $|\Autm(N, \gamma)| \in \{0, |\Autp(N, \gamma)|\}$ and hence $f^-(N) \le f^+(N)$. Since this holds for any planar network $N$, we have
	\[
	0 \le \mN^-(\bs_*) \le \mN^+(\bs_*).
	\]
	
	For any integer $r \ge 2$, we may repeat the same argument with $\lambda_i$ replaced by $\lambda_i^r$ and $x = 0$ to obtain
	\[
	0 \le \mN_r^-(\bs_*) \le \mN_r^+(\bs_*).
	\]
	Moreover, $0 \le \lambda_i \le s_* < 1$ implies
	\[
	s_r \le \sum_{i \ge 1} \lambda_i \le s_*, \qquad s_{rj} \le s_j \quad (j \ge 2).
	\]
	Hence
	\[
	\mN_r^+(\bs_*) = \mN^+(s_r, s_{2r}, \ldots; 1) \le \mN^+(\bs_*). \qedhere
	\]
\end{proof}

Note that $\zeta$ is strictly decreasing. 
\begin{lemma}
	\label{le:dana}
	Let $\eta\in]0,1[$ be as in Proposition~\ref{pro:expmap}. For every $\widehat x>0$ and $0<\widehat z<\zeta(\eta\widehat x)$, the series $D^+(x_1,x_2,a_1,a_2,b_1)$ and $D^-(x_1,x_2,a_1,a_2,b_1)$ are analytic in a neighbourhood of the closed polydisc given by
	\[
	|x_1|\le\widehat x,\qquad |x_2|\le\widehat x^2,\qquad |a_1|\le\widehat z,\qquad |a_2|\le\widehat z^2,\qquad |b_1|\le\widehat z.
	\]
\end{lemma}
\begin{proof}
	Let $K>0$ and $\eta\in]0,1[$ be as in Proposition~\ref{pro:expmap}. Fix integers $n\ge4$ and $m$ with $\lceil3n/2\rceil\le m\le3n-6$, and fix a transversal $\mfA$ of the pole-preserving isomorphism classes in $\cQ_{0,1}$. For a network $N\in\mfA$ with $n-2$ internal vertices and $m-1$ edges, put $a=|\Autp(N)|$. By Lemma~\ref{le:reaut}, we have $a\in\{1,2\}$. After substituting $x_1=x$, $x_2=x^2$, $a_1=y$, $a_2=y^2$ and $b_1=y$, every Walsh monomial of $N$ becomes $x^{n-2}y^{m-1}$. Hence the contributions of $N$ to $D^+(x,x^2,y,y^2,y)$ and $D^-(x,x^2,y,y^2,y)$ are, respectively,
	\[
	\frac{a-1}{a}x^{n-2}y^{m-1},\qquad \frac{|\Autm(N)|}{a}x^{n-2}y^{m-1}.
	\]
	Whenever either contribution is non-zero, the graph $\overline N$ admits a non-trivial automorphism. By Lemma~\ref{le:reaut}, the network $N$ gives rise to exactly $2/a$ rooted planar maps, all counted by $q_{n,m}^{\mathrm{sym}}$. Since $a-1\le1$ and $|\Autm(N)|\le a\le2$, summing over $N$ and applying Proposition~\ref{pro:expmap} yields
	\begin{align*}
		[x^{n-2}y^{m-1}]D^+(x,x^2,y,y^2,y)&\le\frac12q_{n,m}^{\mathrm{sym}}\le\frac{K}{2}\eta^n q_{n,m},\\
		[x^{n-2}y^{m-1}]D^-(x,x^2,y,y^2,y)&\le q_{n,m}^{\mathrm{sym}}\le K\eta^n q_{n,m}.
	\end{align*}
	By~\eqref{eq:qdef}, it follows that
	\begin{align}
		\label{eq:dpb}
		D^+(x,x^2,y,y^2,y)&\le_{\mathrm{coeff}}K\eta^2Q(\eta x,y),\\
		\label{eq:dmb}
		D^-(x,x^2,y,y^2,y)&\le_{\mathrm{coeff}}2K\eta^2Q(\eta x,y).
	\end{align}
	The factor $\eta^2$ accounts for the fact that $x$ marks the $n-2$ internal vertices after the substitution $x_1=x$ and $x_2=x^2$.
	
	Now fix $\widehat x>0$ and $0<\widehat z<\zeta(\eta\widehat x)$. By continuity of $\zeta$, we may choose $r>\widehat x$ and $t>\widehat z$ such that $t<\zeta(\eta r)$. Proposition~\ref{pro:ccurv} and the preceding bounds give
	\begin{align*}
		D^+(r,r^2,t,t^2,t)&\le K\eta^2Q(\eta r,t)<\infty,\\
		D^-(r,r^2,t,t^2,t)&\le2K\eta^2Q(\eta r,t)<\infty.
	\end{align*}
	Since both five-variable series have non-negative coefficients, they converge absolutely and locally uniformly in the open polydisc
	\[
		|x_1|<r,\qquad |x_2|<r^2,\qquad |a_1|<t,\qquad |a_2|<t^2,\qquad |b_1|<t.
	\]
	This open polydisc contains the closed polydisc in the statement. Hence the proof is complete.
\end{proof}

\begin{proposition}
	\label{pro:mnc}
	Suppose that ~\eqref{eq:cps} holds and that
	\begin{align}
		\label{eq:mpr}
		0 < s_* \le  \chi(5/8).
	\end{align}
	Then
	\begin{align}
		\label{eq:nsum}
		\mN^+(\bs_*) < \infty, \qquad \mN^-(\bs_*) < \infty,
	\end{align}
	and there is a unique $t_* \in [5/8, 1[$ such that
	\begin{align}
		\label{eq:mcp}
		s_* = \chi(t_*), \qquad \mN^+(\bs_*) = \psi(t_*).
	\end{align}
	Let $J_\Phi$ be the Jacobian of the function $(\Phi^+, \Phi^-)$ with respect to $(u, v)$ at the point $\bigl((s_*,\bs),1,\mU^+(\bs_*),\mU^-(\bs_*)\bigr)$. The coefficients of $J_\Phi$ are non-negative and
	\begin{align}
		\label{eq:mjb}
		\|J_\Phi\|_\infty \le 1/5.
	\end{align}
\end{proposition}
\begin{proof}
	Since $\chi$ is strictly decreasing, it follows by~\eqref{eq:mpr} that there is a unique $t_* \in [5/8, 1[$ with $\chi(t_*) = s_*$. Hence $\zeta(s_*) = \psi(t_*)$. For $0 < s_1 < s_*$, Equation~\eqref{eq:mh} yields
	\[
	Q(s_1, \mN^+(s_1, \bs; 1)) \le \mH^+(s_1, \bs; 1) \le \mN^+(s_1, \bs; 1) < \infty.
	\]
	By Proposition~\ref{pro:kcore}, the radius of convergence of $y \mapsto Q(s_1, y)$ is $\zeta(s_1)$. Hence $\mN^+(s_1, \bs; 1) \le \zeta(s_1)$. Letting $s_1 \uparrow s_*$ it follows that
	\begin{align}
		\label{eq:ch2}
		\mN^+(\bs_*) \le \zeta(s_*) = \psi(t_*) < \infty.
	\end{align}
	Since $s_* < 1$, we may apply Lemma~\ref{le:mprd}, yielding
	\begin{align}
		\label{eq:aa}
		\mN^-(\bs_*) \le \mN^+(\bs_*), \\
		\label{eq:bb}
		\mN_r^-(\bs_*) \le \mN_r^+(\bs_*) \le \mN^+(\bs_*)
	\end{align}
	for every integer $r \ge 2$. In particular,~\eqref{eq:nsum} holds.
	
	By the definition of $L^\pm$,
	\[
	\frac{\partial L^+}{\partial u} = \frac{1}{(1 - s_1 u)^2}, \qquad \frac{\partial L^-}{\partial v} = 1 + s_2 \mN_2^+, \qquad \frac{\partial L^+}{\partial v} = \frac{\partial L^-}{\partial u} = 0.
	\]
	In the definition of $\Phi^\pm$ the terms having the exponentials as factors equal $1 + \Phi^+ + L^+ - u$ and $1 + \Phi^- + L^- - v$, respectively. Hence,
	\begin{align*}
		\frac{\partial \Phi^+}{\partial u} &= (\Phi^+ + L^+ - u) \bigl((1 - x_1 u)^{-2} - 1\bigr) \\
		&\quad\,+ \frac{1 + \Phi^+ + L^+ - u}{(1 - x_1 u)^2} \left(\frac{\partial Q}{\partial y}(x_1, L^+) + \frac{\partial D^+}{\partial a_1}(x_1, x_2, L^+, \mN_2^+, L^-)\right), \\
		\frac{\partial \Phi^+}{\partial v} &= (1 + \Phi^+ + L^+ - u)(1 + x_2 \mN_2^+) \frac{\partial D^+}{\partial b_1}(x_1, x_2, L^+, \mN_2^+, L^-), \\
		\frac{\partial \Phi^-}{\partial u} &= \frac{1 + \Phi^- + L^- - v}{(1 - x_1 u)^2} \frac{\partial D^-}{\partial a_1}(x_1, x_2, L^+, \mN_2^+, L^-), \\
		\frac{\partial \Phi^-}{\partial v} &= (\Phi^- + L^- - v) x_2 \mN_2^+ \\
		&\quad\,+ (1 + \Phi^- + L^- - v)(1 + x_2 \mN_2^+) \frac{\partial D^-}{\partial b_1}(x_1, x_2, L^+, \mN_2^+, L^-).
	\end{align*}
	Since $\Phi^\pm$ have non-negative coefficients, all derivatives are also non-negative when evaluated at the point
	\begin{align}
		\label{eq:eval}
		(\boldsymbol x, a_1, u, v) = \bigl((s_*, \bs),1, \mU^+(\bs_*), \mU^-(\bs_*)).
	\end{align}
	By~\eqref{eq:tmns} this evaluation maps $\Phi^\pm$ to $\mU^\pm(\bs_*)$. By~\eqref{eq:tmcp} and~\eqref{eq:tmcm} it also maps $L^\pm$ to $\mN^\pm(\bs_*)$. Using~\eqref{eq:tmcp} again it follows that the evaluation maps $1 + \Phi^+ + L^+ - u$ to $1 + \mN^+(\bs_*)$, and $1 + \Phi^- + L^- - v$ to $1 + \mN^-(\bs_*)$. Letting $(J_\Phi)_{ij}$, $i,j \in \{+,-\}$ denote the coefficients of $J_\Phi$, it follows that
	\begin{align*}
		(J_\Phi)_{++} &= \mN^+(\bs_*) \bigl((1 + s_* \mN^+(\bs_*))^2 - 1\bigr) \\
		&\quad\,+ (1 + \mN^+(\bs_*))(1 + s_* \mN^+(\bs_*))^2 \left(\frac{\partial Q}{\partial y}(\bm{w}_{**}) + \frac{\partial D^+}{\partial a_1}(\bm{w}_*)\right), \\
		(J_\Phi)_{+-} &= (1 + \mN^+(\bs_*))(1 + s_2 \mN_2^+(\bs_*)) \frac{\partial D^+}{\partial b_1}(\bm{w}_*), \\
		(J_\Phi)_{-+} &= (1 + \mN^-(\bs_*))(1 + s_* \mN^+(\bs_*))^2 \frac{\partial D^-}{\partial a_1}(\bm{w}_*), \\
		(J_\Phi)_{--} &= \mN^-(\bs_*) s_2 \mN_2^+(\bs_*) + (1 + \mN^-(\bs_*))(1 + s_2 \mN_2^+(\bs_*)) \frac{\partial D^-}{\partial b_1}(\bm{w}_*)
	\end{align*}
	with
	\begin{align}
		\label{eq:wdef}
		\boldsymbol{w}_* := (s_*, s_2, \mN^+(\bs_*), \mN_2^+(\bs_*), \mN^-(\bs_*)), \qquad \boldsymbol{w}_{**} := (s_*, \mN^+(\bs_*)).
	\end{align}
	Due to the link network we have $\mN^+(\bs_*) \ge 1$. Hence~\eqref{eq:bb} yields $\mN_2^+(\bs_*) \le \psi(t_*) \le \psi(t_*)^2$. By~\eqref{eq:pwn} we have $s_2 \le s_*^2$. Using~\eqref{eq:ch2} it follows that we have coordinatewise
	\begin{align}
		\label{eq:wbound}
		\boldsymbol{w}_* \le (s_*, s_*^2, \psi(t_*), \psi(t_*)^2, \psi(t_*)), \qquad \boldsymbol{w}_{**} \le (s_*, \psi(t_*)).
	\end{align}
	By differentiating~\eqref{eq:dpdom} and~\eqref{eq:dmdom} it follows that
	\begin{align}
		\label{eq:dd1}
		\frac{\partial D^+}{\partial a_1}(\bm{w}_*) + \frac{\partial D^+}{\partial b_1}(\bm{w}_*) &\le \frac{\partial Q}{\partial y}(s_*, \psi(t_*)), & \frac{\partial D^+}{\partial x_1}(\bm{w}_*) &\le \frac{\partial Q}{\partial x}(s_*, \psi(t_*)), \\
		\label{eq:dd2}
		\frac{\partial D^-}{\partial a_1}(\bm{w}_*) + \frac{\partial D^-}{\partial b_1}(\bm{w}_*) &\le 2 \frac{\partial Q}{\partial y}(s_*, \psi(t_*)), & \frac{\partial D^-}{\partial x_1}(\bm{w}_*) &\le 2 \frac{\partial Q}{\partial x}(s_*, \psi(t_*)).
	\end{align}
	Note that $1 + s_2 \mN_2^+(\bs_*) \le (1 + s_* \psi(t_*))^2$. Hence each row sum of $J_\Phi$ is bounded by
	\[
		\psi(t_*) \bigl((1 + s_* \psi(t_*))^2 - 1\bigr) + 2(1 + \psi(t_*))(1 + s_* \psi(t_*))^2 \frac{\partial Q}{\partial y}(s_*, \psi(t_*)).
	\]
	By Lemma~\ref{le:chipsiq} and $5/8 \le t_* < 1$ it follows that
	\[
		\|J_\Phi\|_\infty \le 1/5.
	\]

	We next prove that equality holds in~\eqref{eq:ch2}. Consider the terms in the definition of $\Phi^\pm$. By~\eqref{eq:mpp},~\eqref{eq:mpm} and $\mN^{\pm}(\bs_*)<\infty$ it follows that $\mE^\pm(\bs) < \infty$.  Since $\zeta$ is strictly decreasing it follows by~\eqref{eq:wbound} and Lemma~\ref{le:dana} that the functions $D^\pm$ are analytic in a neighbourhood of $\bm{w}_*$. By~\eqref{eq:tmcp} 
	\[
		1 - s_* \mU^+(\bs_*) = \frac{1}{1 + s_* \mN^+(\bs_*)} > 0.
	\]
	Suppose now that $\mN^+(\bs_*) < \psi(t_*)$. Then by Proposition~\ref{pro:kcore} and continuity of $\zeta$ it follows that $Q$ is analytic in a neighbourhood of $(s_*, \mN^+(\bs_*))$.
	Hence
	\[
		(x_1, u, v) \mapsto \Phi^\pm( (x_1, \bs), 1, u,v)
	\]
	is analytic in a neighbourhood of the point $(s_*, \mU^+(\bs_*), \mU^-(\bs_*))$. With $I$ denoting the unit matrix, we have that $I - J_\Phi$ is invertible since $\|J_\Phi\|_\infty$ is smaller than one. Hence we may apply the implicit function theorem to~\eqref{eq:tmns}, yielding that $x_1 \mapsto \mU^\pm(x_1, \bs; 1)$ admits an analytic continuation in a neighbourhood of $s_*$. By~\eqref{eq:tmcp} it follows likewise that $x_1 \mapsto \mN^+(x_1, \bs; 1)$ admits an analytic continuation in some neighbourhood of $s_*$. This contradicts Pringsheim's theorem~\cite[Theorem~IV.6]{MR2483235}. Hence $\mN^+(\bs_*) = \psi(t_*)$ and the proof is complete.
\end{proof}

\begin{proposition}
	Suppose that~\eqref{eq:cps} and~\eqref{eq:mpr} hold. We have
	\begin{align}
		\label{eq:mdb}
		s_* \mN^+(\bs_*) &\le \frac{27}{640}, \\
		\label{eq:mdb2}
		s_*^2 \frac{\partial \mN^\pm}{\partial x_1}(\bs_*) &< \frac{1}{145}.
	\end{align}
\end{proposition}
\begin{proof}
	By~\eqref{eq:mcp} and~\eqref{eq:chipsi},
	\[
		s_* \mN^+(\bs_*) = \chi(t_*) \psi(t_*) \le \frac{27}{640}.
	\]
	This proves~\eqref{eq:mdb}.

	We use the notation $\boldsymbol{w}_*$ and $\boldsymbol{w}_{**}$ from~\eqref{eq:wdef}. By~\eqref{eq:tmcp},~\eqref{eq:tmcm}, and~\eqref{eq:tmns} it follows that at the point
	\[
		\boldsymbol{p} = \bigl((s_*, \bs),1, \mU^+(\bs_*), \mU^-(\bs_*))
	\]
	we have $L^\pm(\boldsymbol{p}) = \mN^\pm(\bs_*)$,  $\Phi^\pm(\boldsymbol{p}) = \mU^\pm(\bs_*)$, and $(\Phi^+ + L^+ - u)(\boldsymbol{p}) = \mN^+(\bs_*)$. By an elementary differentiation it follows that
	\begin{align*}
		\frac{\partial \Phi^+}{\partial x_1}(\boldsymbol{p}) &= \mN^+(\bs_*)^3 + (1 + \mN^+(\bs_*)) \Biggl(\frac{\partial Q}{\partial x}(\boldsymbol{w}_{**}) + \frac{\partial D^+}{\partial x_1}(\boldsymbol{w}_*) \\
		&\qquad + \mN^+(\bs_*)^2 \left(\frac{\partial Q}{\partial y}(\boldsymbol{w}_{**}) + \frac{\partial D^+}{\partial a_1}(\boldsymbol{w}_*)\right) + \mN_2^+(\bs_*) \frac{\partial D^+}{\partial b_1}(\boldsymbol{w}_*)\Biggr), \\
		\frac{\partial \Phi^-}{\partial x_1}(\boldsymbol{p}) &= \mN^-(\bs_*) \mN_2^+(\bs_*) + (1 + \mN^-(\bs_*)) \Biggl(\frac{\partial D^-}{\partial x_1}(\boldsymbol{w}_*) \\
		&\qquad + \mN^+(\bs_*)^2 \frac{\partial D^-}{\partial a_1}(\boldsymbol{w}_*) + \mN_2^+(\bs_*) \frac{\partial D^-}{\partial b_1}(\boldsymbol{w}_*)\Biggr).
	\end{align*}
	Using $\mN^+(\bs_*) = \psi(t_*)$ from Proposition~\ref{pro:mnc} and~\eqref{eq:dd1},~\eqref{eq:dd2} it follows that 
	\begin{align}
		\label{eq:haensel}
		\frac{\partial \Phi^\pm}{\partial x_1}(\boldsymbol{p})  &\le \psi(t_*)^3 + 2(1 + \psi(t_*)) \frac{\partial Q}{\partial x}(s_*, \psi(t_*)) \\
		&\quad\,\,+ 2(1 + \psi(t_*)) \psi(t_*)^2 \frac{\partial Q}{\partial y}(s_*, \psi(t_*)). \nonumber
	\end{align}
	By~\eqref{eq:mjb} it follows that for $0< s_1 < s_*$
	\[
		\frac{\partial \mU^\pm}{\partial x_1}(s_1, \bs; 1) \le \max_{\divideontimes \in \{+,-\}} \frac{\partial \Phi^\divideontimes}{\partial x_1}(\boldsymbol{p}) + \frac{1}{5} \max_{\divideontimes \in \{+,-\}} \frac{\partial \mU^\divideontimes}{\partial x_1}(s_1, \bs; 1).
	\]
	Rearranging and letting $s_1 \uparrow s_*$ yields
	\begin{align}
		\label{eq:gretel}
		\frac{\partial \mU^\pm}{\partial x_1}(\bs_*) &\le \frac{5}{4} \max_{\divideontimes \in \{+,-\}} \frac{\partial \Phi^\divideontimes}{\partial x_1}(\boldsymbol{p}).
	\end{align}
	Differentiating~\eqref{eq:tmcp} and~\eqref{eq:tmcm} yields
	\begin{align*}
		\frac{\partial \mN^+}{\partial x_1}(\bs_*) &= \mN^+(\bs_*)^2 + (1 + s_* \mN^+(\bs_*))^2 \frac{\partial \mU^+}{\partial x_1}(\bs_*), \\
		\frac{\partial \mN^-}{\partial x_1}(\bs_*) &= \mN_2^+(\bs_*) + (1 + s_2 \mN_2^+(\bs_*)) \frac{\partial \mU^-}{\partial x_1}(\bs_*).
	\end{align*}
	Using~\eqref{eq:wbound} it follows that
	\[
		s_*^2 \frac{\partial \mN^\pm}{\partial x_1}(\bs_*) \le s_*^2 \psi(t_*)^2 + s_*^2(1 + s_* \psi(t_*))^2 \max_{\divideontimes \in \{+,-\}} \frac{\partial \mU^\divideontimes}{\partial x_1}(\bs_*).
	\]
	Using~\eqref{eq:haensel} and~\eqref{eq:gretel} and~\eqref{eq:dq} it follows that this is bounded by $1/145$. Hence the proof is complete.
\end{proof}

\begin{lemma}
	\label{le:biw}
	Suppose that~\eqref{eq:cps} and~\eqref{eq:mpr} hold. Let $0 \le x_1 \le s_*$ and $0 \le a_1 \le 1$, with $x_1 < s_*$ or $a_1 < 1$. 	There exists $\epsilon>0$ such that  
	\begin{align*}
		\mN^\pm\bigl((x_1 + \epsilon,((1+ \epsilon)^j s_j)_{j \ge 2});a_1 + \epsilon\bigr) &< \infty, \\
		W_{\cB}\bigl(x_1 + \epsilon,((1+ \epsilon)^j s_j)_{j \ge 2};a_1 + \epsilon,\boldsymbol{1};\boldsymbol{1}\bigr) &< \infty, \\
		 W_{\cB'}\bigl(x_1 + \epsilon,((1+ \epsilon)^j s_j)_{j \ge 2};a_1 + \epsilon,\boldsymbol{1};\boldsymbol{1}\bigr) &< \infty.
	\end{align*}
\end{lemma}
\begin{proof}
	Let $t \ge 0$ and set $y_1(t) := x_1 + t$ and $y_j(t) := (1 + t)^j s_j$ for $j \ge 2$. Set $\boldsymbol{y}(t) = (y_j(t))_{j \ge 1}$.  By~\eqref{eq:nsum} and $0 \le a_1 \le 1$ we have
	\[
		u_0 := \mU^+((x_1,\bs);a_1) < \infty, \qquad v_0 := \mU^-((x_1,\bs);a_1) < \infty.
	\]
	Our first aim is to show that $\Phi^\pm(\boldsymbol{y}(t),a_1 + t,u,v)$ is analytic near $(0,u_0,v_0)$.
	
	Since $\mN^+(\bs_*) \ge 1$ we have by~\eqref{eq:mpr} and~\eqref{eq:mdb} that
	\[
		0 < s_* \le 27/640.
	\]
	Recall that $\sum_{i \ge 1} \lambda_i \le s_* $  by~\eqref{eq:cps} and $s_j \le s_*^j$, $j \ge 2$ by~\eqref{eq:pwn}. Hence for $0 \le t < 1 / \sqrt{s_*} - 1$ we have for all $k \ge 1$ and $j \ge 2$
	\[
		y_{jk}(t) = \sum_{i \ge 1} \bigl((1 + t)^j \lambda_i^{j-1}\bigr)^{k} \lambda_i^k \le s_*^{(j/2 - 1)k} \sum_{i \ge 1} \lambda_i^k.
	\]
	If $N$ is a planar network with $n \ge 1$ internal vertices and $\sigma$ is one of its automorphisms, then $\sum_{k \ge 1} k v_k(\sigma) = n$ and it follows that for $j \ge 2$
	\[
		\prod_{k \ge 1} y_{jk}(t)^{v_k(\sigma)} \le s_*^{(j/2 - 1)n} \, s_*^{v_1(\sigma)} \prod_{k \ge 2} s_k^{v_k(\sigma)}.
	\]
	Since $s_*^{(j/2 - 1)n} \le s_*^{j/2 - 1}$ and $\mN_j^\pm(\boldsymbol{y}(t);a_1 + t) = W_{\cN}^\pm(y_j(t),y_{2j}(t),y_{3j}(t),\ldots;\boldsymbol{1};\boldsymbol{1})$ it follows that
	\begin{align}
		\label{eq:nj}
		0 \le \mN_j^\pm(\boldsymbol{y}(t);a_1 + t) -1  \le s_*^{j/2 - 1} \bigl(\mN^\pm(\bs_*) - 1\bigr).
	\end{align}
	Since we count the link as a parallel network, we have
	\[
		(\mS_j^\pm + \mH_j^\pm)(\boldsymbol{y}(t);a_1 + t) \le \mN_j^\pm(\boldsymbol{y}(t);a_1 + t) - 1.
	\]
	Recall that by~\eqref{eq:aa} and~\eqref{eq:mcp} we have $\mN^-(\bs_*) \le \mN^+(\bs_*) = \zeta(s_*)$. It follows that
	\begin{align}
		\label{eq:epm}
		\mE^\pm(\boldsymbol{y}(t); a_1 + t) \le \bigl(\zeta(s_*) - 1\bigr) \sum_{j \ge 2} \frac{s_*^{j/2 - 1}}{j} < \infty.
	\end{align}
	
	Consider the network corresponding to the complete graph on four vertices. The identity contributes the term $x_1^2 a_1^6/2$ to $\mN^+((x_1,\bs);a_1)$. The transposition of the poles contributes $x_1^2 a_1/2$ to $\mN^-((x_1,\bs);a_1)$. At the point $\bs_* = (s_*, \bs; 1)$ each contribution equals $s_*^2/2$. Since we assumed $x_1 \le s_*$ and $a_1 \le 1$ it follows that $x_1^2 a_1^6/2 \le x_1^2 a_1 / 2$ and
	\[
		\mN^\pm((x_1,\bs);a_1) \le \mN^\pm(\bs_*) - \frac{s_*^2 - x_1^2 a_1}{2} < \zeta(s_*).
	\]
	On the other hand, the contributions of the same network and the link network yield $\zeta(s_*) = \mN^+(\bs_*) \ge 1 + s_*^2/2 > 1$. It follows that there exists $b < \zeta(s_*)$ such that
	\[
		\mN^\pm((x_1,\bs);a_1) < b, \qquad \sqrt{\zeta(s_*)} < b.
	\]
	Recall that by~\eqref{eq:mdb} we have $s_* \zeta(s_*) \le 27/640 < 1$. Since $\zeta$ is continuous it follows that there exists $r > s_*$ such that $rb < 1$ and $b < \zeta(r)$. By \eqref{eq:dpdom} and~\eqref{eq:dmdom} 
	\begin{align}
		\label{eq:dbound}
		D^\pm(r,r^2,b,b^2,b) \le 2 Q(r,b) < \infty.
	\end{align}
	
	Consider now the functions $\Phi^\pm(\boldsymbol{y}(t),a_1 + t,u,v)$. Their definition involves the functions $D^\pm$, whose arguments at the point $(t,u,v) = (0,u_0,v_0)$ satisfy, in order,
	\begin{align*}
		y_1(0) &= x_1 < r, \\
		y_2(0) &= s_2 \le s_*^2 < r^2, \\
		L^+(\boldsymbol{y}(0),a_1,u_0,v_0) &= \mN^+((x_1,\bs);a_1) < b, \\
		\mN_2^+(\boldsymbol{y}(0);a_1) &\le \mN^+(\bs_*) = \zeta(s_*) < b^2, \\
		L^-(\boldsymbol{y}(0),a_1,u_0,v_0) &= \mN^-((x_1,\bs);a_1) < b.
	\end{align*}
	For the fourth inequality we used~\eqref{eq:nj} for $j=2$. 	All five arguments are analytic functions of $(t,u,v)$ near $(0,u_0,v_0)$. This is trivial for the polynomials $y_1(t)$ and $y_2(t)$. The function $\mN_2^+(\boldsymbol{y}(t);a_1+t)$ is analytic at $t=0$ by~\eqref{eq:nj}. The denominator $1 - y_1(t)u$ in $L^+(\boldsymbol{y}(t), a_1+t, u, v)$ has value
	\begin{align}
		\label{eq:onexu}
		1 - x_1 u_0 = \frac{1}{1 + x_1 \mN^+((x_1,\bs);a_1)} > 0
	\end{align}
	at $(0,u_0,v_0)$ by~\eqref{eq:tmcp}. The function $L^-(\boldsymbol{y}(t), a_1+t, u, v)$ involves only sums and products of $v$, $y_1(t)$, $y_2(t)$ and $\mN_2^+(\boldsymbol{y}(t);a_1 + t)$. 
	
	By~\eqref{eq:dbound} it follows that the $D^\pm$ terms in $\Phi^\pm(\boldsymbol{y}(t),a_1 + t,u,v)$ are analytic at $(0,u_0,v_0)$. Likewise it follows that the $Q$ and $L^\pm$ terms are analytic at $(0,u_0,v_0)$. By~\eqref{eq:epm} the same holds for the $\mE^\pm$ terms. Hence the function $\Phi^\pm(\boldsymbol{y}(t),a_1 + t,u,v)$ is analytic at $(0,u_0,v_0)$.

	Our next aim is to show $\mN^\pm(\boldsymbol{y}(t); a_1 + t) < b$ for all sufficiently small $t \ge 0$.  Recall that $J_\Phi$ denotes the Jacobian of $(\Phi^+,\Phi^-)$ with respect to $(u,v)$ at the point $((s_*,\bs),1,\mU^+(\bs_*),\mU^-(\bs_*))$. Since $x_1 \le s_*$ and $a_1 \le 1$ we have $u_0 \le \mU^+(\bs_*)$ and $v_0 \le \mU^-(\bs_*)$. Since $(\Phi^+,\Phi^-)$ has non-negative coefficients each entry of its Jacobian  at $((x_1,\bs),a_1,u_0,v_0)$ is bounded by the corresponding entry of $J_\Phi$.
	
	By~\eqref{eq:tmns} the following functions of $h$ vanish at $h = 0$
	\begin{align*}
		&\Phi^+((x_1,\bs),a_1,u_0 + h,v_0 + h) - u_0 - h, \\
		&\Phi^-((x_1,\bs),a_1,u_0 + h,v_0 + h) - v_0 - h.
	\end{align*}
	By~\eqref{eq:mjb} we have $\|J_\Phi\|_\infty \le 1/5$ and hence their derivatives at $0$ satisfy
	\[
		\left(\frac{\partial \Phi^\pm}{\partial u} + \frac{\partial \Phi^\pm}{\partial v}\right)((x_1,\bs),a_1,u_0,v_0) - 1 \le \frac{1}{5} - 1 < 0.
	\]
	Hence for sufficiently small $h>0$ both functions are negative. Since $1 - x_1 u_0 > 0$ by~\eqref{eq:onexu} and $L^\pm((x_1,\bs),a_1,u_0,v_0) < b$, we may fix such an $h$ small enough that
	\[
		1 - x_1(u_0 + h) > 0, \qquad L^\pm((x_1,\bs),a_1,u_0 + h,v_0 + h) < b.
	\]
	For this fixed $h$ we have for all sufficiently small $t \ge 0$
	\begin{align}
		\label{eq:phit}
		\Phi^+(\boldsymbol{y}(t),a_1 + t,u_0 + h,v_0 + h) &< u_0 + h, \\
		\Phi^-(\boldsymbol{y}(t),a_1 + t,u_0 + h,v_0 + h) &< v_0 + h, \notag
	\end{align}
	as well as $1 - y_1(t)(u_0 + h) > 0$ and $L^\pm(\boldsymbol{y}(t),a_1 + t,u_0 + h,v_0 + h) < b$.

	We claim that
	\begin{align}
		\label{eq:naim}
		\mU^+(\boldsymbol{y}(t);a_1 + t) \le u_0 + h, \qquad \mU^-(\boldsymbol{y}(t);a_1 + t) \le v_0 + h.
	\end{align}
	In order to show this, let $U_{<n}^\pm$ denote these sums restricted to networks with fewer than $n$ internal vertices. Note that
	\[
		\Phi^+(\boldsymbol{0},a_1,u,v) = a_1, \qquad \Phi^-(\boldsymbol{0},a_1,u,v) = 1,
	\]
	since the terms involving $Q$, $D^\pm$ and $\mE^\pm$ in the definition of $\Phi^\pm$ count networks with at least one internal vertex. Here we let $\boldsymbol{0}=(0,0, \ldots)$. Hence each monomial of $\Phi^\pm(\boldsymbol{x},a_1,u,v)$ involving $u$ or $v$ contains a factor $x_j$ for some $j \ge 1$. By~\eqref{eq:tmns} it follows that
	\[
		U_{<n+1}^\pm \le \Phi^\pm(\boldsymbol{y}(t),a_1 + t,U_{<n}^+,U_{<n}^-).
	\]
	Since $U_{<0}^+ = U_{<0}^- = 0$ it follows by induction on $n$ and~\eqref{eq:phit} that $U_{<n}^+ \le u_0 + h$ and $U_{<n}^- \le v_0 +h$ for all $n \ge 0$. This verifies~\eqref{eq:naim}.
	
	Recall that
	\begin{align*}
		L^+(\boldsymbol{y}(t),a_1 + t,u,v) &= \frac{u}{1 - y_1(t)u}, \\
		L^-(\boldsymbol{y}(t),a_1 + t,u,v) &= v + \bigl(y_1(t) + y_2(t)v\bigr)\mN_2^+(\boldsymbol{y}(t);a_1 + t).
	\end{align*}
	Since $1 - y_1(t)(u_0 + h) > 0$, the first expression is increasing in $u$ for $0 \le u \le u_0 + h$. Clearly the second expression is increasing in $v$. Hence by~\eqref{eq:naim},~\eqref{eq:tmcp} and~\eqref{eq:tmcm}
	\begin{align}
		\label{eq:nt}
		\mN^\pm(\boldsymbol{y}(t);a_1 + t) \le L^\pm(\boldsymbol{y}(t),a_1 + t,u_0 + h,v_0 + h) < b.
	\end{align}
	
	It remains to verify the assertions concerning $W_{\cB}$ and $W_{\cB'}$. Let $0 < t < 1/\sqrt{s_*} - 1$ be sufficiently small so that $x_1 + t < r$,  $(1 + t)s_* < r$ and~\eqref{eq:nt} holds. Equation~\eqref{eq:dis} expresses $W_{\cB}(\boldsymbol{y}(t); a_1 + t,\boldsymbol{1}; \boldsymbol{1})$ as the sum of four terms. As for the first two terms, it holds that
	\begin{align}
		\label{eq:wqupper}
		W_{\cQ}[\boldsymbol{x};W_{\cN}^{+};W_{\cN}^{-}](\boldsymbol{y}(t); a_1 + t,\boldsymbol{1}; \boldsymbol{1}) &\le W_{\cQ}((r^i)_{i \ge 1};(b^i)_{i \ge 1};(b^i)_{i \ge 1})	\\
		\label{eq:woupper}
		W_{\cO}[\boldsymbol{x};W_{\cN}^{+} - W_{\cS}^{+};W_{\cN}^{-} - W_{\cS}^{-}](\boldsymbol{y}(t); a_1 + t,\boldsymbol{1}; \boldsymbol{1}) & \le W_{\cO}((r^i)_{i \ge 1};(b^i)_{i \ge 1};(b^i)_{i \ge 1}).
	\end{align}
	To see this, note that by~\eqref{eq:pwn} we have $y_1(t) < r$ and $y_j(t) \le r^j$ for $j \ge 2$. Furthermore, $\mN^\pm(\boldsymbol{y}(t);a_1 + t) < b$ by~\eqref{eq:nt} and
	\[
		\mN_j^\pm(\boldsymbol{y}(t);a_1 + t) \le \mN^\pm(\bs_*) \le \zeta(s_*) < b^2 \le b^j
	\]
	by~\eqref{eq:nj}, \eqref{eq:aa} and~\eqref{eq:mcp}. This readily implies~\eqref{eq:wqupper} and~\eqref{eq:woupper}. Furthermore, it follows easily by the choice of $r$ and $b$ that these upper bounds are finite.
	
	It remains to check that the last two terms of~\eqref{eq:dis} are finite. This follows readily by~\eqref{eq:nt}, together with 
	\[
		\mS_2^+(\boldsymbol{y}(t);a_1 + t) \le \mN_2^+(\boldsymbol{y}(t);a_1 + t) \le \mN^+(\bs_*) < \infty
	\]
	by~\eqref{eq:nj}. It follows readily that
	\[
		W_{\cB}(\boldsymbol{y}(t);a_1 + t,\boldsymbol{1};\boldsymbol{1}) < \infty.
	\]
	Since $W_{\cB'} = \partial W_{\cB}/\partial x_1$ it follows readily that
	\[
		W_{\cB'}(\boldsymbol{y}(t/2);a_1 + t/2,\boldsymbol{1};\boldsymbol{1}) < \infty.
	\]
	This completes the proof.
\end{proof}

\subsection{Network weights}

\label{sec:nweights}

Define the exponential generating series $N_{\mathrm{lab}}(x)$ of labelled planar networks by
\[
N_{\mathrm{lab}}(x) := W_{\cN}^{+}(x,0,0,\ldots;\boldsymbol{1};\boldsymbol{1}).
\]
Moreover, define the ordinary generating series $N(x)$ of unlabelled planar networks, and the ordinary generating series $N^\tau(x)$ of pole-symmetric unlabelled planar networks by
\begin{align*}
	N(x) &:= W_{\cN}^{+}(x,x^2,x^3,\ldots;\boldsymbol{1};\boldsymbol{1}), \\
	N^\tau(x) &:= W_{\cN}^{-}(x,x^2,x^3,\ldots;\boldsymbol{1};\boldsymbol{1}).
\end{align*}
This way,
\begin{align}
	\label{eq:nlabcoef}
	N_{\mathrm{lab}}(x)\le_{\mathrm{coeff}}N(x), \qquad N^\tau(x) \le_{\mathrm{coeff}}N(x).
\end{align}
In the notation of Bender, Gao and Wormald~\cite[Eq. (11)]{MR1946145}, $N_{\mathrm{lab}}(x)$ is denoted by $D(x,1)$. Let
\begin{align*}
	y_0(t)=\frac{1+2t}{(1+3t)(1-t)}e^{-h(t)}-1,\qquad 0<t<1, 
\end{align*}
with
\begin{align*}
	h(t)=\frac{t^2(1-t)(18+36t+5t^2)}{2(3+t)(1+2t)(1+3t)^2}. 
\end{align*}
By~\cite[Lemma~2]{MR1946145}, the function $y_0(t)$ is strictly increasing from zero to infinity on~$]0,1[$. Hence there is a unique $t_0^{\mathrm{lab}}\in]0,1[$ satisfying $y_0(t_0^{\mathrm{lab}})=1$. By~\cite[Lemma~3(i)]{MR1946145}, the series $N_{\mathrm{lab}}(x)$ has radius of convergence $\chi(t_0^{\mathrm{lab}})$.

\begin{proposition}
	\label{pro:rhb}
	The radius of convergence $\varrho$ of $N(x)$ satisfies
	\begin{align*}
		\left( \frac{4}{27} \right)^3 \le \varrho \le \chi(t_0^{\mathrm{lab}}) < \chi(5/8) = \frac{621}{16000} < 1.
	\end{align*}
	In particular, $t_0^{\mathrm{lab}}>5/8$.
\end{proposition}
\begin{proof}
	Let $M_{2,m}$ denote the number of all rooted non-separable planar maps with $m$ edges. Tutte's~\cite{MR0146823} well-known counting formula states
	\begin{align*}
		M_{2,m} =\frac{2(3m-3)!}{m!(2m-1)!} = \frac{2}{m(2m-1)}\binom{3(m-1)}{m-1}.
	\end{align*}
	By the binomial theorem, for every integer $k\ge0$,
	\[
		\binom{3k}{k}2^{2k}\le(1+2)^{3k}=27^k.
	\]
	Consequently,
	\begin{align*}
		M_{2,m} \le\frac{2}{m(2m-1)} \left(\frac{27}{4}\right)^{m-1} \le 2\left(\frac{27}{4}\right)^{m-1}.
	\end{align*}
	For $n\ge1$, adding the edge between the poles (if absent) in an unlabelled planar network with $n$ internal vertices yields a simple two-connected planar graph on $n+2$ vertices and hence at most $3n$ edges. Choose a planar embedding and root it at the edge between the poles, directed from the first pole to the second.  This way,
	\[
		[x^n] N(x) \le 2 \sum_{m=1}^{3n} M_{2,m} \le 4 \sum_{m=1}^{3n} \left(\frac{27}{4}\right)^{m-1} \le  \frac{16}{23}\left(\frac{27}{4}\right)^{3n}.
	\]
	Consequently,
	\[
		\varrho \ge (4/27)^3.
	\]
	Furthermore, since the series $N_{\mathrm{lab}}(x)$ has radius of convergence $\chi(t_0^{\mathrm{lab}})$, we obtain by~\eqref{eq:nlabcoef} 
	\[
		\varrho \le \chi(t_0^{\mathrm{lab}}).
	\]
	By an elementary calculation
	\[
		h(5/8) = \frac{67925}{1472736} > \frac1{23}.
	\]
	Since $e^r>1+r$ for all $r>0$, it follows that $e^{h(5/8)}>24/23$, and therefore
	\[
		1 + y_0(5/8) = \frac{48}{23} e^{-h(5/8)} < 2.
	\]
	That is, $y_0(5/8) < 1 = y_0(t_0^{\mathrm{lab}})$. Since $y_0$ is strictly increasing this yields
	\[
		t_0^{\mathrm{lab}} > 5/8.
	\]
	Since  $\chi$ is strictly decreasing, this implies
	\[
		\chi(t_0^{\mathrm{lab}}) < \chi(5/8) = \frac{621}{16000} < 1.
	\]
\end{proof}

\begin{corollary}
	\label{co:conca}
	Consider the case $\lambda_1 = \varrho$, $\lambda_j = 0$ for $j \ge 2$. In other words, $s_j = \varrho^j$. Then $s_* = \varrho \in [(4/27)^3, \chi(5/8)]$ and
	\[
		\mN^+(\bs_*) = N(\varrho), \qquad \mN^-(\bs_*) = N^\tau(\varrho).
	\]
\end{corollary}
\begin{proof}
	For $0 < x < \varrho$ we have by~\eqref{eq:mh}
	\[
		Q(x, N(x)) \le N(x) < \infty.
	\]
	By Proposition~\ref{pro:kcore} the series $y \mapsto Q(x,y)$ has radius of convergence $\zeta(x)$. Hence $N(x) \le \zeta(x)$. Letting $x \uparrow \varrho$ we obtain
	\[
		\mN^+(\varrho, \bs; 1) = N(\varrho) \le \zeta(\varrho) < \infty.
	\]
	Hence $\varrho \le s_*$. Since
	\[
		N_{\mathrm{lab}}(x) \le_{\mathrm{coeff}} \mN^+(x, \bs; 1),
	\]
	we also have
	\[
		\varrho \le s_* \le \chi(t_0^{\mathrm{lab}}) < \chi(5/8).
	\]
	Hence~\eqref{eq:cps} and~\eqref{eq:mpr} hold. Suppose that $\varrho < s_*$. Then we may apply Lemma~\ref{le:biw} with $x_1 = \varrho$ and $a_1 = 1$, yielding that there exists $\epsilon>0$ with
	\[
		\mN^\pm\bigl((\varrho + \epsilon,((1+ \epsilon)^j \varrho^j)_{j \ge 2}); 1 + \epsilon\bigr) < \infty.
	\]
	Note that $(1 + \epsilon)\varrho \le \varrho + \epsilon$ since $\varrho < 1$. Hence
	\[
		N((1 + \epsilon)\varrho) = \mN^+(((1 + \epsilon)^j\varrho^j)_{j \ge 1};1) \le \mN^+\bigl((\varrho + \epsilon,((1+ \epsilon)^j \varrho^j)_{j \ge 2}); 1 + \epsilon\bigr) < \infty.
	\]
	But $(1 + \epsilon)\varrho > \varrho$, a contradiction to $\varrho$ being the radius of convergence of $N(x)$. Hence $s_* = \varrho$, which implies $\mN^+(\bs_*) = N(\varrho)$ and $\mN^-(\bs_*) = N^\tau(\varrho)$. Proposition~\ref{pro:rhb} now completes the proof.
\end{proof}

\subsection{Weights from rooted connected graphs}
\label{sec:cweights}

We let $\rho$ denote the radius of convergence of the ordinary generating series $\cC^\bullet(x) = \sum_{n \ge 1} c_n^\bullet x^n$ of connected vertex-rooted planar graphs. In~\eqref{eq:block} we recalled that the block decomposition yields the well-known equation $\cC^\bullet(x) = \mathscr{E}(x,\cC^\bullet(x))$.

\begin{proposition}
	\label{pro:tuttobene}
	We have $27/2048 \le \rho \le e^{-1}$ and $\rho < \cC^\bullet(\rho) < \infty$.
\end{proposition}
\begin{proof}
	For $n \ge 0$, let $T_{3,n}$ denote the number of rooted simple triangulations on $n + 3$ vertices (counting the triangle, so that $T_{3,0}=1$). The index $3$ indicates that these maps are $3$-connected. By Tutte's formula~\cite[Eq.~(1.5)]{MR130841} we have
	\[
		T_{3,n} = \frac{2(4n + 1)!}{(n + 1)!(3n + 2)!} = \frac{2(4n + 1)}{(n + 1)(3n + 1)(3n + 2)} \binom{4n}{n} \le \binom{4n}{n} \le \left(\frac{256}{27}\right)^n.
	\]
	Let $n \ge 3$. We may extend an $n$-vertex connected vertex-rooted planar graph to a simple triangulation by adding ``blue'' edges, orienting one of the edges incident to the root vertex as directed away from it, and fixing an embedding. The triangulation has precisely $3n-6$ edges. This gives us at most $T_{3,n-3}$ choices for the triangulation and at most $2^{3n-6}$ choices for the original edges. It follows that
	\begin{align}
		\label{eq:goaway}
		c_n^\bullet \le \left(\frac{256}{27}\right)^{n-3}  2^{3n-6} \le 8 \left(\frac{2048}{27}\right)^{n - 3}.
	\end{align}
	Thus $\rho \ge 27/2048$. By~\eqref{eq:block} (keeping only $i=1$ and the contribution of the link graph) we have for all $0 < x < \rho$
	\[
		\cC^\bullet(x) \ge x \exp(\cC^\bullet(x)).
	\]
	Since $u e^{-u} \le e^{-1}$ for all $u \ge 0$ it follows that $\rho \le e^{-1}$. Moreover, $u e^{-u}$ tends to zero as $u$ tends to infinity. Hence $\cC^\bullet(\rho) < \infty$. The contribution from graphs with at most two vertices gives $\cC^\bullet(\rho) \ge \rho + \rho^2 > \rho$.
\end{proof}

\begin{corollary}
	\label{pro:cweights}
	Consider the case where the list of weights $(\lambda_i)_{i \ge 1}$ is constructed by concatenating $c_n^\bullet$ copies of $\rho^n$ for each $n \ge 1$. This way, $s_j = \cC^\bullet(\rho^j)$ for $j \ge 2$. Conditions~\eqref{eq:cps} and~\eqref{eq:mpr} hold, and
	\begin{align}
		\label{eq:crad}
		\rho < s_* = \cC^\bullet(\rho) \le \chi(t_0^{\mathrm{lab}}) < \chi(5/8).
	\end{align}
	Moreover, 
	\begin{align}
		\label{eq:cm}
		\frac{\partial \mathscr{E}}{\partial u}(\rho,\cC^\bullet(\rho)) =   \cC^\bullet(\rho) W_{\cB''}(\cC^\bullet(\rho),\bs;\boldsymbol{1};\boldsymbol{1}) < \frac{1}{20}.
	\end{align}
\end{corollary}
\begin{proof}
	By Proposition~\ref{pro:tuttobene} we have $\cC^\bullet(\rho)<\infty$, so \eqref{eq:block} yields
	\begin{align}
		\label{eq:tr1}
		W_{\cB'}(\cC^\bullet(\rho),\cC^\bullet(\rho^2), \ldots;\boldsymbol{1};\boldsymbol{1})  < \infty.
	\end{align}
	For an automorphism of a $2$-connected planar graph with $f$ fixed points, let $e$ denote the number of edges whose endpoints are both fixed. The $f$ fixed vertices together with these edges form a planar graph. Hence $e \le 3f$. There are $2e$ ways to distinguish such an edge and orient it, and $f$ ways to distinguish a fixed vertex. Hence
	\[
		x_1 W_{\cB_{0,1}}^+(\boldsymbol{x};\boldsymbol{1};\boldsymbol{1}) \le_{\mathrm{coeff}} 6 W_{\cB'}(\boldsymbol{x};\boldsymbol{1};\boldsymbol{1}).
	\]
	By~\eqref{eq:tr1} and~\eqref{eq:bn} it follows that $\mN^+( (\cC^\bullet(\rho^i))_{i \ge 1};1) < \infty$. Hence $\cC^\bullet(\rho) \le s_*$.
	
	The contribution of the identity automorphisms yields
	\[
		N_{\mathrm{lab}}(x_1) \le_{\mathrm{coeff}} \mN^+((x_1,\bs);1), \qquad \bs = (\cC^\bullet(\rho^i))_{i \ge 2}.
	\]
	The series $N_{\mathrm{lab}}(x)$ has radius of convergence $\chi(t_0^{\mathrm{lab}})$. By Proposition~\ref{pro:rhb} it follows that $s_* \le \chi(t_0^{\mathrm{lab}}) < \chi(5/8)$. Moreover,
	\[
		\sum_{i \ge 1} \lambda_i = \cC^\bullet(\rho) \le s_*.
	\]
	This verifies that Conditions~\eqref{eq:cps} and~\eqref{eq:mpr} hold.
	
	By~\eqref{eq:block} we have
	\[
		\frac{\partial \mathscr{E}}{\partial u}(\rho,\cC^\bullet(\rho)) = \cC^\bullet(\rho) W_{\cB''}((\cC^\bullet(\rho^i))_{i \ge 1};\boldsymbol{1};\boldsymbol{1}).
	\]
	We have
	\begin{align*}
		W_{\cB''}\bigl((\cC^\bullet(x^j))_{j \ge 1};\boldsymbol{1};\boldsymbol{1}\bigr)  \le_{\mathrm{coeff}}  \frac{\partial}{\partial x_1}\bigl(x_1 W_{\cB_{0,1}}^+(\boldsymbol{x};\boldsymbol{1};\boldsymbol{1})\bigr)\Big|_{x_j = \cC^\bullet(x^j),\,j \ge 1}.
	\end{align*}
	To see this, note that the left-hand side enumerates unlabelled connected planar graphs with a marked block that carries an ordered pair of two distinct marked vertices $u$ and $v$ which are not cutvertices. We may select a neighbour $w$ of $u$, delete the edge between $u$ and $w$, and declare $u$ the south pole and $w$ the north pole. If $v=w$, the resulting object falls into a class counted by $W_{\cB_{0,1}}^+((\cC^\bullet(x^j))_{j \ge 1}; \boldsymbol{1}; \boldsymbol{1})$. If $v \ne w$, it falls into a class counted by $\cC^\bullet(x) \frac{\partial W_{\cB_{0,1}}^+}{\partial x_1}((\cC^\bullet(x^j))_{j \ge 1}; \boldsymbol{1}; \boldsymbol{1})$.
	
	By~\eqref{eq:bn} we have
	\[
		W_{\cB_{0,1}}^+(\boldsymbol{x};\boldsymbol{1};\boldsymbol{1}) = \frac{1 + \mN^+(\boldsymbol{x};1)}{2}.
	\]
	Using $\cC^\bullet(\rho) \le s_*$ we obtain by $s_* \le \chi(5/8) = 621/16000$, \eqref{eq:mdb} and~\eqref{eq:mdb2}
	\begin{align*}
		\frac{\partial \mathscr{E}}{\partial u}(\rho,\cC^\bullet(\rho)) &\le \frac{s_*}{2}(1 + \mN^+(\bs_*)) + \frac{s_*^2}{2}\frac{\partial \mN^+}{\partial x_1}(\bs_*)  < \frac{1}{20}.
	\end{align*}
	
	It remains to show $\cC^\bullet(\rho) = s_*$. Suppose that $\cC^\bullet(\rho) < s_*$. Then by Lemma~\ref{le:biw} applied for $x_1 = \cC^\bullet(\rho)$ and $a_1 = 1$ it follows that there exist $\epsilon>0$ and $\theta>1$ with
	\begin{align}
		\label{eq:derboundfornow}
		W_{\cB'}\bigl(\cC^\bullet(\rho) + \epsilon,(\theta^j \cC^\bullet(\rho^j))_{j \ge 2};1 + \epsilon,\boldsymbol{1};\boldsymbol{1}\bigr) < \infty.
	\end{align}
	For $\rho < r < \sqrt{\rho}$, compare two sequences $f$ and $g$ containing $c_n^\bullet$ copies of $r^n$ and $\rho^n$, respectively, for each $n \ge 1$. For the $\ell^p$-norm  we have for all $j \ge 2$ that $\|f\|_j - \|g\|_j \le \|f-g\|_j \le \|f-g\|_2$. In other words,
	\begin{align*}
		\cC^\bullet(r^j)^{1/j} - \cC^\bullet(\rho^j)^{1/j} \le \left(\sum_{n \ge 1} c_n^\bullet (r^n - \rho^n)^j\right)^{1/j} \le \left(\cC^\bullet(r^2) - 2\cC^\bullet(r\rho) + \cC^\bullet(\rho^2)\right)^{1/2}.
	\end{align*}
	The upper bound does not depend on $j$. For $r$ sufficiently close to $\rho$ it is bounded by $(\theta - 1)\rho \le (\theta -1) \cC^\bullet(\rho^j)^{1/j}$. Hence we arrive at
	\begin{align*}
		\cC^\bullet(r^j) \le \theta^j \cC^\bullet(\rho^j), \qquad j \ge 2.
	\end{align*}
	Using~\eqref{eq:derboundfornow} it follows that
	\begin{align*}
		W_{\cB'}\bigl(\cC^\bullet(\rho) + \epsilon,(\cC^\bullet(r^j))_{j \ge 2};\boldsymbol{1};\boldsymbol{1}\bigr) \le W_{\cB'}\bigl(\cC^\bullet(\rho) + \epsilon,(\theta^j \cC^\bullet(\rho^j))_{j \ge 2};\boldsymbol{1};\boldsymbol{1}\bigr) < \infty.
	\end{align*}
	For $i \ge 2$ we have $r^i \le r^2 < \rho$. Hence we may set $x=r^i$ in~\eqref{eq:block}, yielding
	\[
		W_{\cB'}\bigl((\cC^\bullet(r^{ij}))_{j \ge 1};\boldsymbol{1};\boldsymbol{1}\bigr) \le \log\frac{\cC^\bullet(r^i)}{r^i} = O(r^i), \qquad i \to \infty.
	\]
	It follows that
	\[
		\mathscr{E}(r,\cC^\bullet(\rho) + \epsilon) < \infty.
	\]
	Thus, $\mathscr{E}(x,u)$ is analytic for $|x| < r$ and $|u| < \cC^\bullet(\rho) + \epsilon$.
	
	Since $\mathscr{E}(\rho,\cC^\bullet(\rho)) = \cC^\bullet(\rho)$ it follows by~\eqref{eq:cm} and the implicit function theorem that $\cC^\bullet(x)$ can be extended analytically to a neighbourhood of $\rho$. This contradicts Pringsheim's theorem~\cite[Theorem~IV.6]{MR2483235}. Hence we have $\cC^\bullet(\rho) = s_*$. This also verifies $\rho < s_*$ and the proof is complete.
\end{proof}

\section{The population of subcritical branching processes}

\label{sec:branching}

Let $(\xi,\eta)$ denote a pair of random non-negative integers with $\Ex{\xi} < 1$. The corresponding reducible branching tree $\mfT$ starts with a single vertex of type $1$. Vertices of type two are infertile. Any vertex of type one receives typed offspring according to an independent copy of $(\xi, \eta)$, with $\xi$ corresponding to the number of type-one children and $\eta$ to the number of type-two children. We let $\#_i \mfT$ denote the total number of vertices of type $i \in \{1,2\}$ of $\mfT$. The aim of this section is to determine a uniform asymptotic formula for $\Pr{\#_2 \mfT= n}$ as $n \to \infty$ when $(\xi, \eta)$ depends on a parameter and satisfies specific regularity assumptions.

\subsection{General estimates for parameter-dependent random variates}

The following lemma is essentially a parameter-dependent simplified version of Hwang's quasi-powers theorem \cite{zbMATH01199954}.

\begin{lemma}
	\label{le:tilt}
	Let $I$ be a compact metric space and let $J$ be a compact interval containing zero in its interior. For each $\theta \in I$ let $A_\theta \colon J \to ]0,\infty[$ and $\lambda_\theta \colon J \to \ndR$ be functions with $A_\theta(0) = 1$ and $\lambda_\theta(0) = 0$. We assume that for each $\theta\in I$ the function $\lambda_\theta(s)$ is twice continuously differentiable in $s$ and that $A_\theta(s)$, $\lambda_\theta(s)$, $\lambda_\theta'(s)$ and $\lambda_\theta''(s)$ are continuous in $(s,\theta) \in J \times I$.
	
	For each $\theta \in I$ let $(X_n(\theta))_{n \ge 1}$ be a sequence of real-valued random variables. Suppose that
	\begin{align}
		\label{eq:tiltme}
		\Ex{e^{sX_n(\theta)}} \sim A_\theta(s) e^{n\lambda_\theta(s)}
	\end{align}
	uniformly for $s \in J$ and $\theta \in I$ as $n \to \infty$. Then for any convergent sequence $(\theta_n)_{n \ge 1}$ in $I$ with limit $\theta_0 := \lim_{n \to \infty} \theta_n $ we have
	\[
		\frac{X_n(\theta_n) - n\lambda_{\theta_n}'(0)}{\sqrt{n}} \convd \mathcal{N}(0,\lambda_{\theta_0}''(0)), \qquad n \to \infty.
	\]
	Furthermore,
	\[
		\sup_{\theta \in I} \Exb{\exp\left(\frac{|X_n(\theta) - n\lambda_\theta'(0)|}{\sqrt{n}}\right)} = O(1).
	\]
	For each $\delta > 0$ there is a constant $c_\delta > 0$ such that
	\[
		\sup_{\theta \in I} \Pr{|X_n(\theta) - n\lambda_\theta'(0)| > \delta n} = O(e^{-c_\delta n}).
	\]
\end{lemma}
\begin{proof}
	By~\eqref{eq:tiltme} we have for each $\theta \in I$ and $s \in J$ that
	\[
		\lambda_\theta(s) = \lim_{n \to \infty} n^{-1}\log \Ex{e^{sX_n(\theta)}}.
	\]
	The function $s \mapsto n^{-1}\log \Ex{e^{sX_n(\theta)}}$ is convex. See~\cite[Lemma~2.2.5(a)]{MR2571413} for a general criterion. Hence $\lambda_\theta$ is convex. In particular, $\lambda_\theta''(0) \ge 0$.
	
	Using  Taylor's formula and the fact that $J \times I$ is compact we obtain
	\begin{align}
		\label{eq:ttay}
		\left|\lambda_\theta(s) - s\lambda_\theta'(0) - \frac{s^2}{2}\lambda_\theta''(0)\right| \le \frac{s^2}{2} \sup_{|x| \le |s|} |\lambda_\theta''(x) - \lambda_\theta''(0)| = o(s^2)
	\end{align}
	uniformly for $\theta \in I$ as $s \to 0$. Let $t \in \ndR$ be fixed. For all sufficiently large $n$ we have $t/\sqrt{n} \in J$. Hence
	\[
		n\lambda_\theta(t / \sqrt{n}) = t\sqrt{n}\lambda_\theta'(0) + t^2 \lambda_\theta''(0)/2 + o(1)
	\]
	uniformly for $\theta \in I$. Note that $A_\theta(t/\sqrt{n}) = 1 + o(1)$ uniformly for $\theta \in I$. Hence by~\eqref{eq:tiltme}
	\begin{align*}
		\Ex{e^{tX_n(\theta)/\sqrt{n}}} \sim A_\theta(t / \sqrt{n}) \exp\left(n\lambda_\theta(t / \sqrt{n})\right) \sim \exp\left(t\sqrt{n}\lambda_\theta'(0) + t^2\lambda_\theta''(0) / 2\right).
	\end{align*}
	Multiplying both sides by $\exp(-t\sqrt{n}\lambda_\theta'(0))$ yields
	\begin{align}
		\label{eq:yb}
		\Exb{\exp\left(t\frac{X_n(\theta) - n\lambda_\theta'(0)}{\sqrt{n}}\right)} = \exp\left(\frac{t^2}{2}\lambda_\theta''(0)\right) + o(1)
	\end{align}
	uniformly for $\theta \in I$. Since $\lambda_{\theta_n}''(0) \to \lambda_{\theta_0}''(0)$, it follows by the continuity theorem for moment-generating functions that
	\[
		\frac{X_n(\theta_n) - n\lambda_{\theta_n}'(0)}{\sqrt{n}} \convd \mathcal{N}(0,\lambda_{\theta_0}''(0)), \qquad n \to \infty.
	\]
	This includes the case $\lambda_{\theta_0}''(0) = 0$, in which the limiting distribution has  mass one at zero.
	
	Since $\sup_{\theta \in I} \lambda_\theta''(0) < \infty$, taking $t = \pm 1$ in~\eqref{eq:yb} and using  $e^{|x|} \le e^x + e^{-x}$ yields
	\[
		\sup_{\theta \in I} \Exb{\exp\left(\frac{|X_n(\theta) - n\lambda_\theta'(0)|}{\sqrt{n}}\right)} = O(1).
	\]
	Let $\delta > 0$. By~\eqref{eq:ttay} we may choose $s_0 > 0$ sufficiently small so that $[-s_0,s_0] \subset J$ and for all $\theta \in I$ 
	\[
		\lambda_\theta(s_0) - s_0\lambda_\theta'(0) \le \frac{\delta s_0}{2}, \qquad \lambda_\theta(-s_0) + s_0\lambda_\theta'(0) \le \frac{\delta s_0}{2}.
	\]
	Since $A_\theta(s)$ is bounded on $J \times I$, it follows by~\eqref{eq:tiltme} that uniformly for $\theta \in I$ 
	\begin{align*}
		\Ex{e^{s_0|X_n(\theta) - n\lambda_\theta'(0)|}} \le e^{-ns_0\lambda_\theta'(0)} \Ex{e^{s_0X_n(\theta)}} + e^{ns_0 \lambda_\theta'(0)} \Ex{e^{-s_0X_n(\theta)}} = O(e^{s_0\delta n/2}).
	\end{align*}
	By Markov's inequality it follows that
	\begin{align*}
		\Pr{|X_n(\theta) - n\lambda_\theta'(0)| > \delta n} \le e^{-s_0\delta n} \Ex{e^{s_0|X_n(\theta) - n\lambda_\theta'(0)|}} = O(e^{-s_0\delta n/2})
	\end{align*}
	uniformly for $\theta \in I$. This completes the proof.
\end{proof}

The next estimate is a parameter-dependent version of a special case of~\cite[Lem.~6.6]{Stufler2026Cubic}, which in turn is an application of general estimates for subexponential random variates~\cite{MR3097424}. The proof only needs very minor adaptations, which we leave to the reader.

\begin{lemma}
	\label{le:comp}
	Let $I$ be a compact metric space. For each $\theta \in I$ let $P_\theta(z)$ and $G_\theta(z,w)$ be power series with non-negative coefficients where each coefficient is continuous in $\theta$. Suppose that for some $\beta>1$ and a continuous function $c: I \to ]0,\infty[$ we have
	\[
	[z^n]P_\theta(z) \sim c(\theta)n^{-\beta}, \qquad n \to \infty,
	\]
	uniformly for $\theta \in I$. Suppose that for some $\epsilon > 0$
	\[
	\sup_{\theta \in I} G_\theta(1 + \epsilon,P_\theta(1) + \epsilon) < \infty.
	\]
	Then $P_\theta(1)< \infty$, the sum is continuous in $\theta$, and
	\[
	n^\beta [z^n]G_\theta(z,P_\theta(z)) = c(\theta)\frac{\partial G_\theta}{\partial w}(1,P_\theta(1)) + o(1), \qquad n \to \infty,
	\]
	uniformly for $\theta \in I$.
\end{lemma}

Finally, we record how sufficiently strong deviation bounds imply moment estimates. The proof by $n / X_n(\theta) \le n$ is straightforward and therefore omitted.

\begin{lemma}
	\label{le:recip}
	Let $I$ be a compact space. Let $a: I \to ]0,\infty[$ be continuous. For each $\theta \in I$ let $X_n(\theta)$ be a random positive integer. Suppose that for any $\delta > 0$
	\[
		\sup_{\theta \in I} \Prb{\Bigl|\frac{X_n(\theta)}{n} - a(\theta)\Bigr| > \delta} = o(n^{-1}).
	\]
	Then uniformly for $\theta \in I$ we have
	\[
		\Exb{\frac{n}{X_n(\theta)}} = \frac{1}{a(\theta)} + o(1).
	\]
\end{lemma}

\subsection{The total population}

Our aim is to verify the following local asymptotics for subcritical branching processes. The asymptotic formula~\eqref{eq:tree} may be viewed as a uniform local counterpart of a tail asymptotic due to Asmussen and Foss~\cite[Thm.~1(ii)]{zbMATH07163694}.

\begin{theorem}
	\label{thm:tree}
	Let $I$ be a compact metric space. For each $\theta \in I$ let $(\xi_\theta,\eta_\theta)$ be a pair of random non-negative integers satisfying $\mu_\theta := \Ex{\xi_\theta} < 1$. Let $\mfT_\theta$ be the corresponding reducible branching tree. We assume that for all $i,j \ge 0$ the probability $\Pr{\xi_\theta = i,\, \eta_\theta = j}$ is continuous in $\theta \in I$. Suppose that there are integers $i_0, j_0 \ge 0$ such that for all $\theta \in I$
	\[
		\Pr{\xi_\theta = i_0,\, \eta_\theta = j_0} > 0, \qquad \Pr{\xi_\theta = i_0,\, \eta_\theta = j_0 + 1} > 0.
	\]
	Let $J$ be a compact interval whose interior contains zero. For each parameter $\theta \in I$ let $c_\theta: J \to ]0,\infty[$ and $\lambda_\theta \colon J \to \ndR$ be functions with $\lambda_\theta(0) = 0$. We assume that $\lambda_\theta$ is twice continuously differentiable in $s$ and that $c_\theta(s)$, $\lambda_\theta(s)$, $\lambda_\theta'(s)$ and $\lambda_\theta''(s)$ are continuous in $(s,\theta) \in J \times I$.
	
	Suppose that for all integers $k \ge 0$ the function $\Ex{e^{s\eta_\theta}, \xi_\theta = k}$ is finite and continuous in $(s,\theta) \in J \times I$. Furthermore, suppose that for a constant $\beta > 2$
	\begin{align}
		\label{eq:law}
		\Ex{e^{s\eta_\theta}, \xi_\theta = k} \sim c_\theta(s) k^{-\beta} e^{k\lambda_\theta(s)}, \qquad k \to \infty
	\end{align}
	uniformly for $s \in J$ and $\theta \in I$. Then $0 < \Ex{\eta_\theta} + (1 - \mu_\theta)\lambda_\theta'(0) < \infty$ for all $\theta \in I$. Moreover,
	\begin{align}
		\label{eq:tree}
		\Pr{\#_2 \mfT_\theta = n} \sim \frac{c_\theta(0) \bigl(\Ex{\eta_\theta} + (1 - \mu_\theta)\lambda_\theta'(0)\bigr)^{\beta - 1}}{(1 - \mu_\theta)^{\beta}} n^{-\beta}, \qquad n \to \infty
	\end{align}
	uniformly in $\theta \in I$. For each $\delta > 0$ there is a constant $C_\delta > 0$ such that
	\begin{align}
		\label{eq:freq}
		\sup_{\theta \in I} \Prb{\Bigl|\#_1 \mfT_\theta - \frac{n}{\Ex{\eta_\theta} + (1 - \mu_\theta)\lambda_\theta'(0)}\Bigr| > \delta n,\, \#_2 \mfT_\theta = n} = O(e^{-C_\delta n}).
	\end{align}
\end{theorem}

For the rest of this section we assume the hypotheses of Theorem~\ref{thm:tree} and verify several intermediate results before finalising its proof.  All following estimates are uniform in $\theta \in I$. In order to simplify notation we are going to suppress the dependence on $\theta$.

Our strategy is to apply Lemma~\ref{le:sum} to the sum
\[
	\Pr{\#_2 \mfT = n} = \sum_{m \ge 1} p_{m,n}, \qquad p_{m,n} := \Pr{\#_1 \mfT = m,\, \#_2 \mfT = n}.
\]
Let $(\xi_i,\eta_i)_{i \ge 1}$ denote independent copies of $(\xi,\eta)$. By a standard application of the cycle lemma (see, for example,~\cite[Lem.~19, Eq.~(19)]{zbMATH06918043}), we have
\begin{align}
	\label{eq:dwass}
	p_{m,n} = \frac{1}{m} \Prb{\sum_{i = 1}^m \xi_i = m - 1,\, \sum_{i = 1}^m \eta_i = n}.
\end{align}
For $z \in \ndC$ with $\mfR(z) \in J$ let
\[
	M_m(z) := \sum_{n \ge 0} e^{zn} p_{m,n}.
\]
This way $M_m(0) = \Pr{\#_1 \mfT = m}$. If $M_m(0) > 0$, then
\[
	M_m(s)/M_m(0) = \Ex{e^{s \#_2 \mfT} \mid \#_1 \mfT = m}.
\] 
For $s \in J$ we let
\[
	H(s) = H_\theta(s) := \log \Ex{e^{s\eta + (1 - \xi)\lambda(s)}}.
\]

\begin{lemma}
	\label{le:td}
	The function $H(s)$ is finite and continuous for $(s,\theta) \in J \times I$. There is  $s_0 > 0$ with $[-s_0,s_0] \subset J$ such that $H'(s)$ and $H''(s)$ exist and are continuous for $(s,\theta) \in [-s_0,s_0] \times I$. It holds that $H(0) = 0$ and
	\begin{align*}
		H'(0) &= \Ex{\eta} + (1 - \mu)\lambda'(0) > 0, \\
		H''(0) &= \Va{\eta - \xi\lambda'(0)} + (1 - \mu)\lambda''(0) > 0.
	\end{align*}
\end{lemma}
\begin{proof}
	For $k \ge 0$ let $f_k(s) := \Ex{e^{s\eta + (1 - k)\lambda(s)}, \xi = k}$. Let $s_0 > 0$ with $[-2s_0,2s_0] \subset J$. For each fixed $k \ge 0$ we have
	\begin{align}
		\label{eq:derif}
		f_k(s) = e^{(1 - k)\lambda(s)} \sum_{j \ge 0} e^{sj} \Pr{\xi = k,\, \eta = j}.
	\end{align}
	Since $I$ is compact we have by continuity
	\[
		\sup_{\theta \in I} \Ex{e^{2s_0\eta_\theta},\, \xi_\theta = k} < \infty.
	\]
	Hence uniformly for $s \in [-s_0, s_0]$ and $\theta \in I$ we have as $n \to \infty$
	\begin{align*}
		\sum_{j > n} j^2 e^{sj} \Pr{\xi = k,\, \eta = j} \le \Bigl(\sup_{j > n} j^2 e^{-s_0 j}\Bigr) \Ex{e^{2s_0\eta},\, \xi = k} = o(1).
	\end{align*}
	Hence the series of first and second derivatives in~\eqref{eq:derif} converge uniformly. It follows that $f_k(s)$ is twice continuously differentiable in $s$ for $(s,\theta) \in [-s_0,s_0] \times I$, with coefficient-wise differentiation.
	
	By~\eqref{eq:law} we have uniformly for $s \in J$
	\[
		f_k(s) \sim c(s)e^{\lambda(s)} k^{-\beta}, \qquad k \to \infty.
	\]
	Hence $e^{H(s)} = \sum_{k \ge 0} f_k(s) < \infty$, and the sum is continuous jointly in $s$ and $\theta$. Next we show that we may differentiate twice with respect to $s$ when $|s| \le s_0$. By~\eqref{eq:derif} we have
	\begin{align*}
		f_k'(s) &= \Ex{(\eta + (1 - k)\lambda'(s)) e^{s\eta + (1 - k)\lambda(s)},\, \xi = k}, \\
		f_k''(s) &= \Ex{(\eta + (1 - k)\lambda'(s))^2 e^{s\eta + (1 - k)\lambda(s)},\, \xi = k} + (1 - k)\lambda''(s) f_k(s).
	\end{align*}
	Since $\lambda''$ is uniformly bounded and $f_k(s) = O(k^{-\beta})$, we have $(1 - k)\lambda''(s) f_k(s) = O(k^{1 - \beta})$. We are going to bound the other summand of $f_k''(s)$. For $h := \pm 1/\sqrt{k}$ we have $s + h \in J$ for large enough $k$. By Taylor's formula
	\begin{align*}
		(k - 1)|\lambda(s + h) - \lambda(s) - h\lambda'(s)| \le \frac{(k - 1)h^2}{2} \sup_{x \in J} |\lambda''(x)| = O(1).
	\end{align*}
	Using $f_k(s + h) = O(k^{-\beta})$ by~\eqref{eq:law} it follows that
	\begin{align*}
		\Ex{e^{s\eta + (1 - k)\lambda(s)} e^{h(\eta + (1 - k)\lambda'(s))},\, \xi = k} &= f_k(s + h) e^{(k - 1)(\lambda(s + h) - \lambda(s) - h\lambda'(s))} \\
		&= O(k^{-\beta}).
	\end{align*}
	Note that
	\begin{align*}
		u^2 \le k\bigl(e^{u/\sqrt{k}} + e^{-u/\sqrt{k}}\bigr), \qquad u \in \ndR, \quad k \ge 1.
	\end{align*}
 	Applying this for $u := \eta + (1 - k)\lambda'(s)$ it follows that 
	\[
		\Ex{u^2 e^{s\eta + (1 - k)\lambda(s)},\, \xi = k} \le k \Ex{\bigl(e^{u/\sqrt{k}} + e^{-u/\sqrt{k}}\bigr) e^{s\eta + (1 - k)\lambda(s)},\, \xi = k} = O(k^{1 - \beta}).
	\]
	Hence $f_k''(s) = O(k^{1 - \beta})$. Using $|u| \le 1 + u^2$ it follows that
	\begin{align*}
		|f_k'(s)| \le f_k(s) + \Ex{(\eta + (1 - k)\lambda'(s))^2 e^{s\eta + (1 - k)\lambda(s)},\, \xi = k} = O(k^{1 - \beta}).
	\end{align*}
	These bounds hold uniformly for $(s,\theta) \in [-s_0,s_0] \times I$. Since $\sum_{k \ge 1} k^{1 - \beta} < \infty$, it follows that $H'(s)$ and $H''(s)$ are continuous in $(s,\theta) \in [-s_0,s_0] \times I$.
	
	We may differentiate $e^{H(s)} = \sum_{k \ge 0} f_k(s)$ coefficient-wise, yielding
	\begin{align*}
		e^{H(s)} H'(s) = \sum_{k \ge 0} f_k'(s), \qquad e^{H(s)} \bigl(H''(s) + H'(s)^2\bigr) = \sum_{k \ge 0} f_k''(s).
	\end{align*}
	Using $\lambda(0) = H(0) = 0$ it follows that
	\begin{align*}
		H'(0) &= \Ex{\eta + (1 - \xi)\lambda'(0)}, \\
		H''(0) + H'(0)^2 &= \Ex{(\eta + (1 - \xi)\lambda'(0))^2} + (1 - \mu)\lambda''(0).
	\end{align*}
	Since $\Ex{\xi}< \infty$ it follows that $\Ex{\eta} < \infty$ and
	\begin{align*}
		H'(0) &= \Ex{\eta} + (1 - \mu)\lambda'(0), \\
		H''(0) &= \Va{\eta - \xi\lambda'(0)} + (1 - \mu)\lambda''(0).
	\end{align*}
	It remains to verify that $H'(0), H''(0)>0$. By~\eqref{eq:law} it holds that
	\[
		\lambda(s) = \lim_{k \to \infty} \frac{1}{k} \log \Ex{e^{s\eta},\, \xi = k}.
	\]
	We have that $\lambda(s)$ increases monotonically since $\eta \ge 0$. Furthermore, $\lambda(s)$ is convex by a general criterion. See~\cite[Lemma~2.2.5(a)]{MR2571413}. Hence $\lambda'(0), \lambda''(0) \ge 0$.
	
	Our assumptions $\Pr{\xi = i_0,\, \eta = j_0} > 0$ and $\Pr{\xi = i_0,\, \eta = j_0 + 1} > 0$ entail $\Ex{\eta} > 0$ and $\Va{\eta - \xi\lambda'(0)} > 0$. Since $\mu < 1$, it follows that $H'(0) > 0$ and $H''(0) > 0$.
\end{proof}

For each $s \in J$ let $\mathbb{P}_s$ denote the probability measure under which $(\xi_i, \eta_i)_{i \ge 1}$ are independent with distribution
\begin{align}
	\label{eq:ps}
	\mathbb{P}_s(\xi = k,\, \eta = j) = e^{sj + (1 - k)\lambda(s) - H(s)} \Pr{\xi = k,\, \eta = j}, \qquad k,j \ge 0.
\end{align}
Let $\mu(s) := \mathbb{E}_s[\xi]$. This way, $\mu(0) = \mu$.  By~\eqref{eq:dwass} we have
\[
	\mathbb{P}_s\Biggl(\sum_{i = 1}^m \xi_i = m - 1,\, \sum_{i = 1}^m \eta_i = n\Biggr) = e^{sn + \lambda(s) - mH(s)} m p_{m,n}.
\]
Hence for all $s \in J$ and $t \in \ndR$
\begin{align}
	\label{eq:tmid}
	M_m(s + it) = \frac{e^{mH(s) - \lambda(s)}}{m} \mathbb{E}_s\Bigl[e^{i t\sum_{j = 1}^m \eta_j}, \sum_{j = 1}^m \xi_j = m - 1\Bigr],
\end{align}
with $i$ denoting the imaginary unit.

For our next observation we proceed along lines similar to those in the proof~\cite[Thm. 19.34]{MR2908619} by Janson. For fixed $s,\theta$ the estimate is a special case of a local large deviation theorem by Denisov, Dieker and Shneer~\cite[Cor.~2.1]{MR2440928}.

\begin{lemma}
	\label{le:tm}
	The function $\mu(s)$ is continuous for $(s,\theta) \in J \times I$. We may decrease $s_0>0$ so that $\sup_{|s| \le s_0,\, \theta \in I} \mu(s) < 1$ and
	\begin{align}
		\label{eq:tsum}
		\mathbb{P}_s\biggl(\sum_{i = 1}^m \xi_i = m - 1\biggr) \sim \frac{c(s)e^{\lambda(s) - H(s)}}{(1 - \mu(s))^{\beta}} m^{1 - \beta}, \qquad m \to \infty
	\end{align}
	uniformly for $s \in [-s_0, s_0]$ and $\theta \in I$. Moreover, we have uniformly
	\begin{align}
		\label{eq:tmf}
		M_m(s) \sim \frac{c(s)e^{-H(s)}}{(1 - \mu(s))^{\beta}} m^{-\beta} e^{mH(s)}, \qquad m \to \infty.
	\end{align}
\end{lemma}
\begin{proof}
	By~\eqref{eq:ps} and~\eqref{eq:law} it follows that
	\begin{align}
		\label{eq:psk}
		\mathbb{P}_s(\xi = k) \sim c(s)e^{\lambda(s) - H(s)} k^{-\beta}, \qquad k \to \infty
	\end{align}
	uniformly for $s \in J$ and $\theta \in I$. Hence $\mu(s) = \sum_{k \ge 1} k \mathbb{P}_s(\xi = k)$ converges uniformly. Every summand is continuous in $(s,\theta)$ and $\mu(0) < 1$ for each $\theta \in I$. Hence we may decrease $s_0$ so that $\sup_{|s| \le s_0,\, \theta \in I} \mu(s) < 1$.
	
	Fix $0 < \delta < \min\{1,\beta - 2\}$ and set
	\[
		\gamma := \frac{\delta}{2\beta} \Bigl(1 - \max_{|s| \le s_0,\, \theta \in I} \mu(s)\Bigr) > 0, \qquad r := \frac{\delta \log m}{2\gamma m}.
	\]
	Then $e^{r\gamma m} = m^{\delta/2}$ and $rm(1 - \mu(s)) \ge \beta \log m$. By~\eqref{eq:psk} and $2 - \beta < -\delta$ we have
	\[
		\mathbb{E}_s[\xi^2, \xi < \gamma m] = O\Bigl(\sum_{1 \le k < \gamma m} k^{-\delta}\Bigr) = O(m^{1 - \delta})
	\]
	and hence
	\begin{align*}
		\mathbb{E}_s[e^{r\xi}, \xi < \gamma m] &\le 1 + r\mu(s) + \frac{r^2}{2}e^{r\gamma m}\mathbb{E}_s[\xi^2, \xi < \gamma m] \\
		&= 1 + r\mu(s) + O\bigl((\log m)^2 m^{-1 - \delta/2}\bigr) \\
		&= 1 + r\mu(s) + o(m^{-1}).
	\end{align*}
	By Markov's inequality and our choice of $\gamma$ it follows that
	\begin{align}
		\label{eq:allsmall}
		\mathbb{P}_s\biggl(\sum_{i = 1}^m \xi_i = m - 1,\, \max_{i \le m} \xi_i < \gamma m\biggr) &\le e^{-r(m - 1)} \bigl(\mathbb{E}_s[e^{r\xi}, \xi < \gamma m]\bigr)^m \\
		&\le \exp\bigl(-rm(1 - \mu(s)) + o(1)\bigr) \nonumber\\
		&\le \exp\bigl(-\beta\log m + o(1)\bigr) \nonumber\\
		&= O(m^{-\beta}). \nonumber
	\end{align}

	Set $\overline{X}_m := \frac{1}{m-1}\sum_{i=1}^{m-1}\xi_i\mathbf{1}_{\{\xi_i < \gamma m\}}$. By~\eqref{eq:psk} we have
	\begin{align*}
		\mathbb{P}_s\Bigl(\max_{i < m} \xi_i \ge \gamma m\Bigr) &\le (m - 1)\mathbb{P}_s(\xi \ge \gamma m) = O(m^{2 - \beta}), \\
		\mathbb{E}_s[\overline{X}_m] &= \mu(s) - \mathbb{E}_s[\xi,\, \xi \ge \gamma m] = \mu(s) + O(m^{2 - \beta}), \\
		\operatorname{Var}_s(\overline{X}_m) &\le \frac{1}{m-1}\mathbb{E}_s[\xi^2,\, \xi < \gamma m] = O(m^{-\delta}).
	\end{align*}
	It follows that for any $\epsilon>0$ we have by Chebyshev's inequality for $m$ large enough
	\begin{align*}
		\mathbb{P}_s\biggl(\biggl|\frac{1}{m-1}\sum_{i=1}^{m-1}\xi_i - \mu(s)\biggr| > \epsilon\biggr) &\le \mathbb{P}_s\Bigl(\max_{i<m}\xi_i \ge \gamma m\Bigr) + \mathbb{P}_s\Bigl(|\overline{X}_m - \mu(s)| > \epsilon\Bigr) \\
		&\le (m - 1)\mathbb{P}_s(\xi \ge \gamma m) + \frac{4}{\epsilon^2}\operatorname{Var}_s(\overline{X}_m) \\
		&= O(m^{-\delta}).
	\end{align*}
	Since $1 - \mu(s) \ge 2\beta\gamma/\delta > \gamma$ and $x \mapsto x^{-\beta}$ is uniformly continuous on $[\gamma,1]$ we obtain
	\[
		\mathbb{E}_s\biggl[\biggl(\frac{m-1-\sum_{i=1}^{m-1}\xi_i}{m}\biggr)^{-\beta},\, m-1-\sum_{i=1}^{m-1}\xi_i \ge \gamma m\biggr] = (1-\mu(s))^{-\beta} + o(1).
	\]
	Hence by~\eqref{eq:psk}
	\begin{align}
		\label{eq:yoopsk}
		\mathbb{P}_s\Bigl(\sum_{i=1}^m \xi_i = m-1, \xi_m \ge \gamma m\Bigr) &= \sum_{k \ge \gamma m} \mathbb{P}_s\Bigl(m-1 - \sum_{i=1}^{m-1} \xi_i = k\Bigr) \mathbb{P}_s(\xi = k) \\
		&\sim \frac{c(s)e^{\lambda(s) - H(s)}}{(1 - \mu(s))^{\beta}} m^{-\beta}. \nonumber
	\end{align}
	By conditioning on $\xi_2,\ldots,\xi_{m}$ and using~\eqref{eq:psk}, we obtain
	\begin{align*}
		\mathbb{P}_s\Bigl(\sum_{i=1}^m \xi_i = m-1, \xi_1 \ge \gamma m, \xi_2 \ge \gamma m\Bigr) \le \mathbb{P}_s(\xi \ge \gamma m) \sup_{k \ge \gamma m} \mathbb{P}_s(\xi = k) = O(m^{1 - 2\beta}).
	\end{align*}
	Hence by the Bonferroni inequalities,~\eqref{eq:allsmall} and~\eqref{eq:yoopsk} it follows that
	\begin{align*}
		\mathbb{P}_s\Bigl(\sum_{i=1}^m \xi_i = m-1\Bigr) &= \mathbb{P}_s\Bigl(\sum_{i=1}^m \xi_i = m-1,\, \max_{i \le m}\xi_i \ge \gamma m\Bigr) + O(m^{-\beta}) \\
		&= m\mathbb{P}_s\Bigl(\sum_{i=1}^m \xi_i = m-1,\, \xi_m \ge \gamma m\Bigr) + O(m^{-\beta} + m^{3 - 2\beta}) \\
		&\sim \frac{c(s)e^{\lambda(s) - H(s)}}{(1 - \mu(s))^{\beta}} m^{1 - \beta}
	\end{align*}
	uniformly for $|s| \le s_0$ and $\theta \in I$. Here we used that $m^{-\beta} + m^{3 - 2\beta} = o(m^{1 - \beta})$ since $\beta > 2$. This verifies \eqref{eq:tsum}, and we obtain readily
	\begin{align*}
		M_m(s) &= \frac{e^{mH(s)-\lambda(s)}}{m}\mathbb{P}_s\Bigl(\sum_{i=1}^m \xi_i = m-1\Bigr) \sim \frac{c(s)e^{-H(s)}}{(1-\mu(s))^{\beta}} m^{-\beta} e^{mH(s)}.
	\end{align*}
\end{proof}
	
\begin{lemma}
	There are constants $C_1, C_2 > 0$ such that
	\begin{align}
		\label{eq:tcf}
		|M_m(s + it)| \le C_1 M_m(s) e^{-C_2mt^2}
	\end{align}
	for all $m \ge 1$, $|s| \le s_0$, $|t| \le \pi$ and $\theta \in I$.
\end{lemma}
\begin{proof}
	By~\eqref{eq:tmf} we have for all large enough $m$ that $M_m(s) > 0$. Hence by~\eqref{eq:tmid}
	\begin{align}
		\label{eq:tcond}
		\frac{M_m(s + it)}{M_m(s)} = \mathbb{E}_s\biggl[e^{it\sum_{j = 1}^m \eta_j} \,\biggm|\, \sum_{j = 1}^m \xi_j = m - 1\biggr].
	\end{align}
	Note that
	\[
		\mathbb{E}_s\Bigl[e^{it\sum_{j = 1}^m \eta_j} \mid \xi_1,\ldots,\xi_m\Bigr] = \prod_{j = 1}^m \mathbb{E}_s[e^{it\eta_j} \mid \xi_j].
	\]
	For some $\epsilon>0$ we have uniformly
	\[
		\mathbb{P}_s(\xi = i_0) \ge 2\epsilon, \qquad \mathbb{P}_s(\eta = j_0 \mid \xi = i_0) \ge \epsilon, \qquad  \mathbb{P}_s(\eta = j_0 + 1 \mid \xi = i_0) \ge \epsilon.
	\]
	Hence
	\begin{align*}
		\bigl|\mathbb{E}_s[e^{it\eta} \mid \xi = i_0] - \epsilon e^{itj_0} - \epsilon e^{it(j_0 + 1)}\bigr| \le \sum_{j \ge 0} \mathbb{P}_s(\eta = j \mid \xi = i_0) - 2\epsilon   = 1 - 2\epsilon.
	\end{align*}
	For $|t| \le \pi$ it follows that
	\begin{align*}
		\bigl|\mathbb{E}_s[e^{it\eta} \mid \xi = i_0]\bigr| &\le \epsilon |1 + e^{it}| + 1 - 2\epsilon = 1 - 2\epsilon(1 - \cos(t/2)) = 1 - 4\epsilon \sin^2(t/4) \\
		&\le 1 - \epsilon t^2/\pi^2 \le e^{-\epsilon t^2/\pi^2}.
	\end{align*}
	Let $N_m$ denote the number of indices $1 \le j \le m$ with $\xi_j = i_0$. Then
	\[
		\prod_{j = 1}^m \bigl|\mathbb{E}_s[e^{it\eta_j} \mid \xi_j]\bigr| \le e^{-\epsilon t^2 N_m/\pi^2}.
	\]
	By~\eqref{eq:tcond} it follows that
	\begin{align*}
		\frac{|M_m(s + it)|}{M_m(s)} &\le \mathbb{E}_s\biggl[e^{-\epsilon t^2 N_m/\pi^2} \,\biggm|\, \sum_{j = 1}^m \xi_j = m - 1\biggr] \\
		&\le e^{-\epsilon^2 mt^2/\pi^2} + \mathbb{P}_s\biggl(N_m < \epsilon m \,\biggm|\, \sum_{j = 1}^m \xi_j = m - 1\biggr).
	\end{align*}
	Under $\mathbb{P}_s$ we have that $N_m$ follows a binomial distribution with parameters $m$ and $\mathbb{P}_s(\xi = i_0) \ge 2\epsilon$. Applying Hoeffding's inequality yields $\mathbb{P}_s(N_m < \epsilon m) \le e^{-2\epsilon^2 m}$. Using~\eqref{eq:tsum} we obtain for  $|t| \le \pi$ and $m$ large enough
	\begin{align*}
		\mathbb{P}_s\biggl(N_m < \epsilon m \,\biggm|\, \sum_{j = 1}^m \xi_j = m - 1\biggr) = O(m^{\beta - 1} e^{-2\epsilon^2 m}) = o(e^{-\epsilon^2 m}) \le e^{-\epsilon^2 mt^2/\pi^2}.
	\end{align*}
	Hence
	\[
		\frac{|M_m(s + it)|}{M_m(s)} \le 2 e^{-\epsilon^2 mt^2/\pi^2}.
	\]	
	This verifies~\eqref{eq:tcf} for large enough $m$. The remaining finitely many values for $m$ follow by adjusting the constants since $|M_m(s + it)| \le M_m(s)$.
\end{proof}
 
We set
\[
	x_{m,n} := \frac{n - mH'(0)}{\sqrt{m}}.
\]
For $|s| \le s_0$ Fourier inversion yields
\begin{align}
	\label{eq:tinv}
	e^{sn} p_{m,n} = \frac{1}{2\pi} \int_{-\pi}^{\pi} e^{-itn} M_m(s + it)\,\dd t.
\end{align}
	
\begin{lemma}
	Uniformly for $\theta \in I$ and $n \ge 0$
	\begin{align}
		\label{eq:joint}
		m^{\beta + 1/2} p_{m,n} = \frac{c(0)}{(1 - \mu)^{\beta}} \varphi_{H''(0)}(x_{m,n}) + o(1), \qquad m \to \infty.
	\end{align}
\end{lemma}
\begin{proof}
	By~\eqref{eq:tmf} we have uniformly for $s \in [-s_0, s_0]$ and $\theta \in I$
	\[
		\Exb{e^{s\#_2 \mfT} \mid \#_1 \mfT = m} = \frac{M_m(s)}{M_m(0)} \sim \frac{c(s)e^{-H(s)}}{c(0)} \Bigl(\frac{1 - \mu}{1 - \mu(s)}\Bigr)^{\beta} e^{mH(s)}, \qquad m \to \infty.
	\]
	Hence Lemma~\ref{le:tilt} applies, yielding a uniform central limit theorem for the conditioned population $(\#_2 \mfT \mid \#_1 \mfT = m)$. For the corresponding characteristic functions, it follows that for each fixed $t \in \ndR$ we have uniformly for $\theta \in I$
	\begin{align}
		\label{eq:tlim}
		e^{-it\sqrt{m}H'(0)} \frac{M_m(it/\sqrt{m})}{M_m(0)} = e^{-t^2 H''(0)/2} + o(1), \qquad m \to \infty.
	\end{align}
	Applying \eqref{eq:tinv} for $s=0$ and $t/\sqrt{m}$ instead of $t$ yields
	\[
		\frac{\sqrt{m}\,p_{m,n}}{M_m(0)} = \frac{1}{2\pi} \int_{-\pi\sqrt{m}}^{\pi\sqrt{m}} e^{-it x_{m,n}} e^{-it\sqrt{m}H'(0)} \frac{M_m(it/\sqrt{m})}{M_m(0)} \,\dd t.
	\]
	By Fourier inversion
	\[
		\varphi_{H''(0)}(x_{m,n}) = \frac{1}{2\pi} \int_{-\infty}^{\infty} e^{-it x_{m,n}} e^{-t^2 H''(0)/2}\,\dd t
	\]
	and hence
	\begin{multline*}
		2\pi \Bigl|\frac{\sqrt{m}\,p_{m,n}}{M_m(0)} - \varphi_{H''(0)}(x_{m,n})\Bigr| \\
		\le \int_{-\infty}^{\infty} \Bigl|\one_{\{|t| \le \pi\sqrt{m}\}} e^{-it\sqrt{m}H'(0)} \frac{M_m(it/\sqrt{m})}{M_m(0)} - e^{-t^2 H''(0)/2}\Bigr|\,\dd t.
	\end{multline*}
	For $t$ fixed the integrand tends to zero as $m \to \infty$ uniformly in $\theta$ by~\eqref{eq:tlim}. By~\eqref{eq:tcf} we have
	\[
		\frac{|M_m(it/\sqrt{m})|}{M_m(0)} \le C_1 e^{-C_2 m(t/\sqrt{m})^2} = C_1 e^{-C_2 t^2}, \qquad |t| \le \pi\sqrt{m}.
	\]
	Hence we may apply dominated convergence (since $H''(0)>0$ is bounded away from zero uniformly in $\theta$ by Lemma~\ref{le:td}), yielding by~\eqref{eq:tmf} at $s = 0$
	\begin{align*}
		m^{\beta + 1/2} p_{m,n} &= m^{\beta} M_m(0) \Bigl(\varphi_{H''(0)}(x_{m,n}) + o(1)\Bigr) \\
		&= \frac{c(0)}{(1 - \mu)^{\beta}} \varphi_{H''(0)}(x_{m,n}) + o(1)
	\end{align*}
	as $m \to \infty$ uniformly for $n \ge 0$ and $\theta \in I$.
\end{proof}
	
\begin{lemma}
	There are $C,b > 0$ such that for all $m \ge 1$, $n \ge 0$ and $\theta \in I$
	\begin{align}
		\label{eq:ptail}
		p_{m,n} \le C m^{-\beta - 1/2} \exp\Bigl(-b \frac{(n - mH'(0))^2}{m + n}\Bigr).
	\end{align}
\end{lemma}
\begin{proof}
	Uniformly for $\theta \in I$ and $s \in [-s_0, s_0]$ we have by~\eqref{eq:tcf} and~\eqref{eq:tinv} 
	\begin{align*}
		e^{sn} p_{m,n} \le \frac{C M_m(s)}{2\pi} \int_{-\pi}^{\pi} e^{-bmt^2}\,\dd t \le \frac{C M_m(s)}{2\pi\sqrt{m}} \int_{\ndR} e^{-bt^2}\,\dd t = O(m^{-1/2} M_m(s)).
	\end{align*}
	By~\eqref{eq:tmf} we have $M_m(s) = O(m^{-\beta} e^{mH(s)})$. Hence for some $C > 0$
	\begin{align}
		\label{eq:tenatnight}
		p_{m,n} \le C m^{-\beta - 1/2} \exp(mH(s) - sn).
	\end{align}
	Note that $p_{m,n}$ does not depend on $s$. By Lemma~\ref{le:td} and compactness of $I \times [-s_0, s_0]$ there is $K > 0$ with $H''(s) \le K$ and $1 + H'(0) \le Ks_0$. Using $H(0) = 0$ we obtain by Taylor's formula 
	\begin{align*}
		mH(s) - sn \le -s(n - mH'(0)) + \frac{Km}{2}s^2 \le -s(n - mH'(0)) + \frac{K(m + n)}{2}s^2.
	\end{align*}
	The upper bound is minimal for $s = \frac{n - mH'(0)}{K(m + n)}$ and $\frac{|n - mH'(0)|}{K(m + n)} \le \frac{1 + H'(0)}{K} \le s_0$. For this value of $s$ the upper bound evaluates to
	\[
		-\frac{(n - mH'(0))^2}{K(m + n)} + \frac{(n - mH'(0))^2}{2K(m + n)} = -\frac{(n - mH'(0))^2}{2K(m + n)}.
	\]
	By~\eqref{eq:tenatnight} it follows that
	\[
		p_{m,n} \le C m^{-\beta - 1/2} \exp\left(-\frac{(n - mH'(0))^2}{2K(m + n)}\right).
	\]
	This completes the proof.
\end{proof}

We are now ready to finalise the proof of the main assertion of this section.

\begin{proof}[Proof of Theorem~\ref{thm:tree}]
	We first prove~\eqref{eq:freq}. Recall that by Lemma~\ref{le:td} we have that $H'(0) = \Ex{\eta} + (1 - \mu)\lambda'(0)>0$ and that this derivative is bounded away from zero and infinity.  Let $\delta > 0$ and suppose that $|m - n/H'(0)| > \delta n$. Then
	\begin{align*}
		m + n \le \Bigl|m - \frac{n}{H'(0)}\Bigr| + \Bigl(1 + \frac{1}{H'(0)}\Bigr)n \le \Bigl(1 + \frac{1 + 1/H'(0)}{\delta}\Bigr) \Bigl|m - \frac{n}{H'(0)}\Bigr|.
	\end{align*}
	Hence
	\begin{align*}
		\frac{(n - mH'(0))^2}{m + n} \ge \frac{\delta H'(0)^2}{\delta + 1 + 1/H'(0)} \Bigl|m - \frac{n}{H'(0)}\Bigr| \ge \frac{\delta^2 H'(0)^2}{\delta + 1 + 1/H'(0)} n.
	\end{align*}
	By~\eqref{eq:ptail} and $\sum_{m \ge 1} m^{-\beta - 1/2} < \infty$ it follows that for some $C_\delta > 0$
	\begin{align*}
		\Prb{\Bigl|\#_1 \mfT - \frac{n}{H'(0)}\Bigr| > \delta n,\, \#_2 \mfT = n} = O(e^{-C_\delta n})
	\end{align*}
	uniformly for $\theta \in I$. This proves~\eqref{eq:freq}.
	
	In order to verify~\eqref{eq:tree} we apply Lemma~\ref{le:sum} to the sum $\sum_{m \ge 1} p_{m,n}$. By~\eqref{eq:joint} the first hypothesis of that lemma holds with $H_\theta'(0)$ instead of $\mu(\theta)$, $A(\theta) = \frac{c_\theta(0)}{(1 - \mu_\theta)^{\beta}}$ (with $\mu_\theta = \Ex{\xi_\theta}$) and $\sigma^2(\theta) = H_\theta''(0)$. By compactness of $I$ we may choose positive constants $c_1,c_2,\delta$ with $c_1 + \delta < \frac{1}{H'(0)} < c_2 - \delta$ uniformly for $\theta \in I$. For $c_1 n \le m \le c_2 n$
	\[
		\frac{(n - mH'(0))^2}{m + n} = \frac{m}{m + n} x_{m,n}^2 \ge \frac{c_1}{1 + c_1} x_{m,n}^2.
	\]
	Hence by~\eqref{eq:ptail}
	\[
		p_{m,n} \le C m^{-\beta - 1/2} \exp\Bigl(-\frac{bc_1}{1 + c_1} x_{m,n}^2\Bigr) = O\Bigl(\frac{m^{-\beta - 1/2}}{1 + x_{m,n}^2}\Bigr).
	\]
	If $m \notin [c_1 n,c_2 n]$, then $|m - n/H'(0)| > \delta n$ and hence by~\eqref{eq:freq}
	\[
		\sum_{m \notin [c_1 n,c_2 n]} p_{m,n} \le \sum_{m\,:\,|m - n/H'(0)| > \delta n} p_{m,n} = O(e^{-C_\delta n}) = o(n^{-\beta}).
	\]
	Thus all assumptions of Lemma~\ref{le:sum} are satisfied. It follows that
	\[
		\Pr{\#_2 \mfT = n} = \sum_{m \ge 1} p_{m,n} \sim \frac{c(0) H'(0)^{\beta - 1}}{(1 - \mu)^{\beta}} n^{-\beta}
	\]
	uniformly for $\theta \in I$. This verifies~\eqref{eq:tree}.
\end{proof}

\section{Coefficient asymptotics for planar networks}

\label{sec:cafp}

For the weight sequence $s_j = \varrho^j$, $j \ge 2$, with $s_* = \varrho$ considered in Section~\ref{sec:nweights} we set
\begin{align}
	\label{eq:ordinary}
	y_1(x,z) := xz, \qquad y_j(x,z) := x^j, \qquad j \ge 2.
\end{align}
For the weight sequence $s_j = \cC^\bullet(\rho^j)$, $j \ge 2$, with $s_* = \cC^\bullet(\rho)$ of Section~\ref{sec:cweights} we set
\begin{align}
	\label{eq:rooted}
	y_1(x,z) := x, \qquad y_j(x,z) := \cC^\bullet((\rho z)^j), \qquad j \ge 2.
\end{align}
In both cases we let $\boldsymbol{y}(x,z) := (y_j(x,z))_{j \ge 1}$. Recall that $s_* = \varrho$ for~\eqref{eq:ordinary} by Corollary~\ref{co:conca} and $s_* = \cC^\bullet(\rho)$ for~\eqref{eq:rooted} by Corollary~\ref{pro:cweights}. Hence in both cases $\boldsymbol{y}(s_*,1) = (s_*,\bs)$.

The aim of this section is to apply Theorem~\ref{thm:tree} in order to prove the following uniform asymptotic estimates on unlabelled planar networks.

\begin{theorem}
	\label{thm:net}
	In each of the settings~\eqref{eq:ordinary} and~\eqref{eq:rooted} there exist a positive real-analytic function $R(z,a_1)$ with $R(1,1) = s_*$  and a positive continuous function $K(z,a_1)$ with
	\begin{align}
		\label{eq:net}
		[x^n]\mN^+(\boldsymbol{y}(x,z);a_1) \sim K(z,a_1) n^{-5/2} R(z,a_1)^{-n}
	\end{align}
	uniformly for all real $(z,a_1)$ in a neighbourhood of $(1,1)$. Moreover,
	\begin{align}
		\label{eq:sign}
		\frac{\partial R}{\partial a_1}(1,1) < 0, \qquad \frac{\partial R}{\partial z}(1,1) < 0.
	\end{align}
\end{theorem}

To this end, we first set up a corresponding system of equations and verify the conditions of Theorem~\ref{thm:tree}.

\begin{lemma}
	\label{le:higher}
	For each $\epsilon > 0$ there is a $\delta > 0$ such that
	\begin{align}
		\label{eq:higher}
		y_j(s_* + \delta,1 + \delta) \le (1 + \epsilon)^j s_j, \qquad j \ge 2.
	\end{align}
	The series $\mN_2^+(\boldsymbol{y}(x,z);a_1)$ and $\mE^\pm(\boldsymbol{y}(x,z);a_1)$  do not depend on $a_1$ and are analytic in $(x,z)$ in a neighbourhood of $(s_*,1)$.
\end{lemma}
\begin{proof}
	In the setting~\eqref{eq:ordinary} we set $\delta = \epsilon s_*$. Then 
	\[
		y_j(s_* + \delta,1 + \delta) =  (1+\epsilon)^j \varrho^j = (1 + \epsilon)^j s_j.
	\]
	In the other setting~\eqref{eq:rooted} we select $0 < \delta < \epsilon$ with $(\rho(1 + \delta))^2 < \rho$. We have $\cC^\bullet(x) \sim x$ as $x \downarrow 0$ and hence
	\[
		\frac{\cC^\bullet((\rho(1 + \delta))^j)}{(1 + \epsilon)^j \cC^\bullet(\rho^j)} \sim \Bigl(\frac{1 + \delta}{1 + \epsilon}\Bigr)^j \to 0, \qquad j \to \infty.
	\]
	This verifies~\eqref{eq:higher} for large enough $j$. We may decrease $\delta$ to cover the remaining finitely many values of $j$.
	
	For $\epsilon>0$ sufficiently small we may apply~\eqref{eq:nj} and~\eqref{eq:epm} with $t = \epsilon$ so that by~\eqref{eq:higher} we have $\mN_2^+(\boldsymbol{y}(s_* + \delta,1 + \delta);a_1)  < \infty$ and $\mE^\pm(\boldsymbol{y}(s_* + \delta,1 + \delta);a_1)  < \infty$. This completes the proof.
\end{proof}

\begin{lemma}
	\label{le:scalar}
	There is a power series $W(x,z,a_1,t)$ with non-negative coefficients that is analytic in a neighbourhood of $(s_*,1,1,Q(s_*,\zeta(s_*)))$ so that
	\begin{align}
		\label{eq:fact}
		F(x,z,a_1,u) := W(x,z,a_1,Q(y_1(x,z),u))
	\end{align}
	satisfies
	\begin{align}
		\label{eq:single}
		\mN^+(\boldsymbol{y}(x,z);a_1) = F\bigl(x,z,a_1,\mN^+(\boldsymbol{y}(x,z);a_1)\bigr).
	\end{align}
	The solution of~\eqref{eq:single} is unique as a formal power series in $x,z,a_1$. Moreover,
	\begin{align}
		\label{eq:alow}
		W(x,z,a_1,t) \ge_{\mathrm{coeff}} a_1 + y_1(x,z)a_1^2 + t + \frac{y_2(x,z)}{2}.
	\end{align}
\end{lemma}
\begin{proof}
	Consider the system
	\begin{align*}
		u = \Phi^+(\boldsymbol{x},a_1,u,v), \qquad v = \Phi^-(\boldsymbol{x},a_1,u,v)
	\end{align*}
	from~\eqref{eq:tmns}. We set $\boldsymbol{x} = \boldsymbol{y}(x,z)$ and replace the term $Q(y_1(x,z),L^+)$ in the exponent of $\Phi^+$ by a placeholder variable $t$. This yields the modified system
	\begin{align*}
		u &= (1 + a_1)\exp\Bigl(L^+ - u + t + \mE^+  + D^+\bigl(y_1(x,z),y_2(x,z),L^+,\mN_2^+,L^-\bigr)\Bigr)\\
		&\quad\, - 1 - (L^+ - u), \\
		v &= 2\exp\Bigl(L^- - v + \mE^- + D^-\bigl(y_1(x,z),y_2(x,z),L^+,\mN_2^+,L^-\bigr)\Bigr) - 1 - L^- + v.
	\end{align*}
	Here we evaluate $\mE^\pm$ and $\mN_2^+$  at $(\boldsymbol{y}(x,z);a_1)$ and
	\begin{align*}
		L^+ &= L^+(\boldsymbol{y}(x,z),a_1,u,v) = \frac{u}{1 - y_1(x,z)u}, \\
		L^- &= L^-(\boldsymbol{y}(x,z),a_1,u,v) = v + (y_1(x,z) + y_2(x,z)v)\mN_2^+.
	\end{align*}
	At $x = z = 0$ the right-hand sides of the modified system simplify to $(1 + a_1)e^t - 1$ and $1$. In particular, any monomial involving $u$ or $v$ on the right-hand sides has a factor $x$ or $z$. Hence the modified system admits a unique formal power series solution
	\[
		u = V^+(x,z,a_1,t), \qquad v = V^-(x,z,a_1,t)
	\]
	with non-negative coefficients.	By~\eqref{eq:tmcp} and~\eqref{eq:tmns} it follows that
	\[
		V^\pm\bigl(x,z,a_1,Q(y_1(x,z),\mN^+(\boldsymbol{y}(x,z);a_1))\bigr) = \mU^\pm(\boldsymbol{y}(x,z);a_1).
	\]
	At the point $(x,z,a_1) = (s_*,1,1)$ we obtain by~\eqref{eq:mcp}
	\[
		V^\pm(s_*,1,1,Q(s_*,\zeta(s_*))) = \mU^\pm(\bs_*).
	\]
	We apply the implicit function theorem to the modified system at the point
	\[
		(x,z,a_1,t,u,v) = (s_*,1,1,Q(s_*,\zeta(s_*)),\mU^+(\bs_*),\mU^-(\bs_*)).
	\]
	Both right-hand sides are analytic at this point. To see this, note that $\mE^\pm(\boldsymbol{y}(x,z);a_1)$ and $\mN_2^+(\boldsymbol{y}(x,z);a_1)$ are analytic at that point by Lemma~\ref{le:higher},  and by~\eqref{eq:tmcp} we have
	\[
		1 - s_*\mU^+(\bs_*) = \frac{1}{1 + s_*\zeta(s_*)} > 0
	\]
	so $L^\pm(\boldsymbol{y}(x,z),a_1,u,v)$ are analytic there, and $D^\pm$ are analytic at $\boldsymbol{w}_*$ by~\eqref{eq:wbound} and Lemma~\ref{le:dana}.
	
	When substituting $Q(y_1(x,z),L^+)$ by $t$ we only decrease the first diagonal entry of the Jacobian $J_\Phi$. By~\eqref{eq:mjb} it follows that the Jacobian of the modified system with respect to $(u,v)$ has row sums bounded by $1/5$.
	
	Thus the implicit function theorem applies, yielding a locally unique analytic solution $(\hat{u},\hat{v})$ in a neighbourhood of $\boldsymbol{p} := (s_*,1,1,Q(s_*,\zeta(s_*)))$ with
	\[
		(\hat{u}(\boldsymbol{p}),\hat{v}(\boldsymbol{p})) = (\mU^+(\bs_*),\mU^-(\bs_*)).
	\]
	Hence by local uniqueness
	\[
		(V^+(r\boldsymbol{p}),V^-(r\boldsymbol{p})) = (\hat{u}(r\boldsymbol{p}),\hat{v}(r\boldsymbol{p}))
	\]
	for all $r < 1$ sufficiently close to one. Hence $V^\pm(r\boldsymbol{p})$ admit, as power series in $r$ with non-negative coefficients, an analytic continuation through $r=1$. By Pringsheim's theorem~\cite[Theorem~IV.6]{MR2483235} it follows that their radii of convergence are strictly larger than one. All coordinates of $\boldsymbol{p}$ are positive. Hence it follows that $V^\pm$ converge in a neighbourhood of $\boldsymbol{p}$.
	
	Since $1 - s_* V^+(\boldsymbol{p}) = 1 - s_*\mU^+(\bs_*) > 0$, the power series
	\[
		W(x,z,a_1,t) := \frac{V^+(x,z,a_1,t)}{1 - y_1(x,z)V^+(x,z,a_1,t)}
	\]
	has non-negative coefficients and converges in a neighbourhood of $\boldsymbol{p}$. By~\eqref{eq:tmcp} it satisfies~\eqref{eq:single}.
	
	To verify that the solution of~\eqref{eq:single} is unique as a formal power series, suppose that some series $u = u(x,z,a_1)$ satisfies $u = W(x,z,a_1,Q(y_1(x,z),u))$. Since $Q(0,u) = 0$ and $W(0,0,a_1,0) = a_1$ we have $u(0,0,0) = 0$. By~\eqref{eq:qdef} we have that $Q(y_1(x,z),u)$ is a multiple of $x^2$. Hence the monomials with total degree at most one in $u$ are the same as those of $W(x,z,a_1,0)$, and for each $n \ge 2$ the monomials of total degree $n$  of $W(x,z,a_1,Q(y_1(x,z),u))$ depend only on monomials of $u$ with total degree at most $n - 2$. This determines all coefficients of $u$ by induction. Thus $u$ is uniquely determined.
	
	It remains to verify~\eqref{eq:alow}. The series composition of two links contributes $y_2(x,z)$ to $\mS_2^+(\boldsymbol{y}(x,z);a_1)$. Hence 
	\[
		\mE^+(\boldsymbol{y}(x,z);a_1) \ge_{\mathrm{coeff}} \frac{1}{2}\mS_2^+(\boldsymbol{y}(x,z);a_1) \ge_{\mathrm{coeff}} \frac{y_2(x,z)}{2}.
	\]
	In the first equation of the modified system we may apply $(1 + a_1)e^w \ge_{\mathrm{coeff}} 1 + a_1 + w$, yielding
	\[
		V^+ \ge_{\mathrm{coeff}} a_1 + t + \mE^+(\boldsymbol{y}(x,z);a_1) \ge_{\mathrm{coeff}} a_1 + t + \frac{y_2(x,z)}{2}.
	\]
	Hence
	\[
	W \ge_{\mathrm{coeff}} V^+ + y_1(x,z)(V^+)^2 \ge_{\mathrm{coeff}} a_1 + y_1(x,z)a_1^2 + t + \frac{y_2(x,z)}{2}.
	\]
	This completes the proof.
\end{proof}

\begin{lemma}
	\label{le:fk}
	There exist a real neighbourhood $\Omega$ of $(s_*,1,1)$ and a  continuous function $C: \Omega \to ]0, \infty[$ such that on $\Omega$ the functions $F(x,z,a_1,\zeta(y_1(x,z)))$ and $[u^k]F(x,z,a_1,u)$, $k \ge 0$, are real analytic, we have uniformly
	\begin{align}
		\label{eq:fk}
		\zeta(y_1(x,z))^k [u^k]F(x,z,a_1,u) \sim C(x,z,a_1) k^{-5/2}, \qquad k \to \infty,
	\end{align}
	and
	\[
		(x,z,a_1) \mapsto \frac{\partial F}{\partial u}(x,z,a_1,\zeta(y_1(x,z)))
	\]
	is continuous and strictly smaller than one.
\end{lemma}
\begin{proof}
	By~\eqref{eq:fact} we have
	\[
		F\bigl(x,z,a_1,\zeta(y_1(x,z))\bigr) = W\bigl(x,z,a_1,Q(y_1(x,z),\zeta(y_1(x,z)))\bigr).
	\]
	By Proposition~\ref{pro:ccurv} the functions $\zeta(y_1(x,z))$ and $Q(y_1(x,z),\zeta(y_1(x,z)))$ are rational expressions of $\chi^{-1}(y_1(x,z))$. Recall that $\chi'(t) < 0$ for $0 < t < 1$. By Lemma~\ref{le:scalar}  it follows that the function $F\bigl(x,z,a_1,\zeta(y_1(x,z))\bigr)$ is real-analytic in a neighbourhood of $(s_*,1,1)$. In particular, it is finite at $(s_* + \epsilon,1 + \epsilon,1 + \epsilon)$ for some $\epsilon > 0$. Since $\zeta(y_1(x,z)) > 0$ it follows that $[u^k]F(s_* + \epsilon,1 + \epsilon,1 + \epsilon, u) < \infty$ for all $k \ge 0$.
	
	We apply Lemma~\ref{le:comp} for $\beta = 5/2$, $I$ a sufficiently small compact set of parameters $(x,z,a_1)$ with $(s_*,1,1)$ in its interior and
	\[
		P(u) := Q(y_1(x,z),\zeta(y_1(x,z))u), \qquad G(u,t) := W(x,z,a_1,t).
	\]
	This way, $G(u,P(u)) = F(x,z,a_1,\zeta(y_1(x,z))u)$. By Proposition~\ref{pro:kcore}  we have uniformly in $I$	
	\[
		[u^k]P(u) \sim \frac{1 + 2p}{2 \cdot 3^5 y_1(x,z)\zeta(y_1(x,z)) (u_0 v_0)^3 \sqrt{2\pi p}} k^{-5/2},
	\]
	where $u_0$, $v_0$ and $p$ are evaluated at $y_1(x,z)$. Every coefficient of $P(u)$ is continuous since $[u^k]Q(y_1(x,z),u)$ is a polynomial in $x$ and $z$. Every coefficient of $G(u,t)$ is continuous by Lemma~\ref{le:scalar}. Since $P(1) = Q(y_1(x,z),\zeta(y_1(x,z)))$ is continuous there is $\epsilon>0$ such that $G(1 + \epsilon,P(1) + \epsilon)$ is uniformly bounded. By~\eqref{eq:alow} we have
	\[
	\frac{\partial G}{\partial t}(1,P(1)) = \frac{\partial W}{\partial t}\bigl(x,z,a_1,Q(y_1(x,z),\zeta(y_1(x,z)))\bigr) \ge 1.
	\]
	Thus Lemma~\ref{le:comp} applies, yielding~\eqref{eq:fk}.
	
	By~\eqref{eq:fk} the series for $ \frac{\partial F}{\partial u}(x,z,a_1,\zeta(y_1(x,z)))$ converges uniformly in a neighbourhood of $(s_*,1,1)$. In particular, it is continuous on that neighbourhood. Hence it remains to verify
	\begin{align}
		\label{eq:comme}
		\frac{\partial F}{\partial u}(s_*,1,1,\zeta(y_1(s_*,1))) < 1.
	\end{align}
	
	If a pole-preserving automorphism of a planar network has $f$ internal vertices as fixed points, then it fixes $f + 2$ vertices in total. Hence there are at most $3(f + 2)$ edges between fixed points. By~\eqref{eq:nsum} and~\eqref{eq:mdb2} it follows that
	\[
		\frac{\partial \mN^+}{\partial a_1}(\bs_*) \le 3s_* \frac{\partial \mN^+}{\partial x_1}(\bs_*) + 6\mN^+(\bs_*) < \infty.
	\]
	Recall that $\mN^+(\bs_*) = \zeta(s_*)$ by~\eqref{eq:mcp}. By~\eqref{eq:single} it follows that
	\begin{align*}
		\frac{\partial \mN^+}{\partial a_1}(\bs_*) = \frac{\partial F}{\partial a_1}(s_*,1,1,\zeta(s_*)) + \frac{\partial F}{\partial u}(s_*,1,1,\zeta(s_*)) \frac{\partial \mN^+}{\partial a_1}(\bs_*).
	\end{align*}
	By~\eqref{eq:fact} and~\eqref{eq:alow} we have $F(x,z,a_1,u) \ge_{\mathrm{coeff}} a_1$ and $\frac{\partial F}{\partial a_1}(x,z,a_1,u) \ge_{\mathrm{coeff}} 1$. Hence
	\[
		\Bigl(1 - \frac{\partial F}{\partial u}(s_*,1,1,\zeta(s_*))\Bigr) \frac{\partial \mN^+}{\partial a_1}(\bs_*) \ge 1.
	\]
	Since $\frac{\partial \mN^+}{\partial a_1}(\bs_*) < \infty$ this verifies~\eqref{eq:comme} and completes the proof.
\end{proof}

\begin{lemma}
	\label{le:rad}
	On a real neighbourhood of $(z,a_1) = (1,1)$ there is a real-analytic solution $x = R(z,a_1)$ to
	\begin{align}
		\label{eq:bdry}
		F(x,z,a_1,\zeta(y_1(x,z))) = \zeta(y_1(x,z))
	\end{align}
	that satisfies
	\begin{align*}
		R(1,1) = s_*, \qquad \frac{\partial R}{\partial a_1}(1,1) < 0, \qquad \frac{\partial R}{\partial z}(1,1) < 0.
	\end{align*}
\end{lemma}
\begin{proof}
	By Lemma~\ref{le:fk} the function
	\[
		f(x,z,a_1) := F(x,z,a_1,\zeta(y_1(x,z))) - \zeta(y_1(x,z))
	\]
	is real analytic on a neighbourhood $\Omega \subset \ndR^3$ of $(s_*,1,1)$ and satisfies $f(s_*,1,1) = 0$ by~\eqref{eq:single} and~\eqref{eq:mcp}. By Lemma~\ref{le:fk} we have for $0 \le u \le \zeta(s_*)$
	\[
		\frac{\partial F}{\partial u}(s_*,1,1,u) \le \frac{\partial F}{\partial u}(s_*,1,1,\zeta(s_*)) < 1.
	\]
	Hence $F(s_*,1,1,u) - u$ decreases to zero as $u \uparrow \zeta(s_*)$. Recall that $\zeta$ is decreasing. Hence for $x \ge s_*$, $z \ge 1$ and $a_1 \ge 1$ sufficiently close to $(s_*,1,1)$ we have that $\zeta(y_1(x,z)) \le \zeta(s_*)$  and thus $F(s_*,1,1,\zeta(y_1(x,z))) \ge \zeta(y_1(x,z))$. Hence
	\begin{align}
		\label{eq:interim}
		f(x,z,a_1) \ge F(x,z,a_1,\zeta(y_1(x,z))) - F(s_*,1,1,\zeta(y_1(x,z))).
	\end{align}
	By~\eqref{eq:fact} and~\eqref{eq:alow} the power series
	\[
		F(x,z,a_1,u) - a_1 - y_1(x,z)a_1^2 - \frac{y_2(x,z)}{2}
	\]
	has non-negative coefficients.  Since $x \ge s_*$, $z \ge 1$,  $a_1 \ge 1$  and $y_1(s_*,1) = s_*$ and $y_2(s_*,1) = s_2$ it follows that
	\begin{align*}
		F(x,z,a_1,u) - a_1 - y_1(x,z)a_1^2 - \frac{y_2(x,z)}{2}	\ge F(s_*,1,1,u) - 1 - s_* - \frac{s_2}{2}.
	\end{align*}
	Hence by~\eqref{eq:interim}
	\begin{align}
		\label{eq:bosi}
		f(x,z,a_1) \ge a_1 - 1 + y_1(x,z)a_1^2 - s_* + \frac{y_2(x,z) - s_2}{2}.
	\end{align}
	Since both sides of~\eqref{eq:bosi} vanish at $(s_*,1,1)$ it follows that
	\[
		\frac{\partial f}{\partial x}(s_*,1,1) \ge 1, \qquad \frac{\partial f}{\partial a_1}(s_*,1,1) \ge 1 + 2s_*.
	\]
	In the setting~\eqref{eq:ordinary} we obtain likewise $\frac{\partial f}{\partial z}(s_*,1,1) \ge s_*$, and in the setting~\eqref{eq:rooted} we have $y_2(x,z) = \cC^\bullet((\rho z)^2)$ and obtain $\frac{\partial f}{\partial z}(s_*,1,1) \ge \rho^2(\cC^\bullet)'(\rho^2) > 0$. 
	
	Since $f(s_*,1,1) = 0$ and $\frac{\partial f}{\partial x}(s_*,1,1) > 0$ we may apply the implicit function theorem, yielding that there exists a real-analytic function $R$ in a neighbourhood of $(1,1)$ that satisfies $R(1,1) = s_*$ and
	\[
		f(R(z,a_1),z,a_1) = 0.
	\]
	Differentiating this identity with respect to $w \in \{z,a_1\}$ and evaluating at $(z,a_1) = (1,1)$ yields
	\[
		\frac{\partial f}{\partial x}(s_*,1,1) \frac{\partial R}{\partial w}(1,1) + \frac{\partial f}{\partial w}(s_*,1,1) = 0.
	\]
	Since all three partial derivatives of $f$ at $(s_*,1,1)$ are strictly positive, it follows that
	\[
		\frac{\partial R}{\partial z}(1,1) < 0, \qquad \frac{\partial R}{\partial a_1}(1,1) < 0.
	\]
	This completes the proof.
\end{proof}

With this we are ready to finalise the proof of Theorem~\ref{thm:net}.

\begin{proof}[Proof of Theorem~\ref{thm:net}]
	Let $R(z,a_1)$ be as in Lemma~\ref{le:rad}, defined on a sufficiently small compact set $I$ with $(1,1)$ in its interior. In particular,
	\begin{align*}
		R(1,1) = s_*, \qquad \frac{\partial R}{\partial a_1}(1,1) < 0, \qquad \frac{\partial R}{\partial z}(1,1) < 0.
	\end{align*}
	By~\eqref{eq:bdry} we have
	\[
		F\bigl(R(z,a_1),z,a_1,\zeta(y_1(R(z,a_1),z))\bigr) = \zeta(y_1(R(z,a_1),z)).
	\]
	Let $(\xi,\eta)$ denote random non-negative integers with probability generating function 
	\begin{align}
		\label{eq:offs}
		\Ex{p^\xi q^\eta} = \frac{F\bigl(R(z,a_1)q,z,a_1,\zeta(y_1(R(z,a_1),z))p\bigr)}{\zeta(y_1(R(z,a_1),z))}.
	\end{align}
	The distribution of $(\xi, \eta)$ depends on the parameter $(z,a_1) \in I$.	We are going to verify the hypotheses of Theorem~\ref{thm:tree}. By Lemma~\ref{le:fk} we have
	\[
		\mu := \Ex{\xi} = \frac{\partial F}{\partial u}\bigl(R(z,a_1),z,a_1,\zeta(y_1(R(z,a_1),z))\bigr) < 1.
	\]
	By~\eqref{eq:alow} it follows that
	\begin{align*}
		\Pr{\xi = 0,\, \eta = 0} &\ge \frac{a_1}{\zeta(y_1(R(z,a_1),z))} > 0, \\
		\Pr{\xi = 0,\, \eta = 1} &\ge \frac{y_1(R(z,a_1),z)a_1^2}{\zeta(y_1(R(z,a_1),z))} > 0.
	\end{align*}
	Let $C: \Omega \to ]0,\infty[$ be as in Lemma~\ref{le:fk} and let $J$ denote a compact interval containing zero in its interior such that $(R(z,a_1)e^s,z,a_1) \in \Omega$ for all $(z,a_1) \in I$ and $s \in J$. Such an interval exists since $R(1,1) = s_*$. By~\eqref{eq:offs} we have for all $j,k \ge 0$
	\begin{align*}
		\Pr{\xi = k,\, \eta = j} &= R(z,a_1)^j \zeta(y_1(R(z,a_1),z))^{k - 1} [x^j u^k]F(x,z,a_1,u), \\
		\Ex{e^{s\eta},\, \xi = k} &= \zeta(y_1(R(z,a_1),z))^{k - 1} [u^k]F(R(z,a_1)e^s,z,a_1,u).
	\end{align*}
	By Lemma~\ref{le:fk} these expressions are finite and continuous for $(z,a_1) \in I$ and $s \in J$. Furthermore, by~\eqref{eq:fk} we have uniformly as $k \to \infty$
	\begin{align*}
		\Ex{e^{s\eta},\, \xi = k} \sim \frac{C(R(z,a_1)e^s,z,a_1)}{\zeta(y_1(R(z,a_1),z))} k^{-5/2} \Bigl(\frac{\zeta(y_1(R(z,a_1),z))}{\zeta(y_1(R(z,a_1)e^s,z))}\Bigr)^k.
	\end{align*}
	Hence~\eqref{eq:law} holds with $\beta = 5/2$ and
	\begin{align*}
		c(s) = \frac{C(R(z,a_1)e^s,z,a_1)}{\zeta(y_1(R(z,a_1),z))},  \qquad \lambda(s) = \log\frac{\zeta(y_1(R(z,a_1),z))}{\zeta(y_1(R(z,a_1)e^s,z))}.
	\end{align*}
	The function $c$ is continuous and positive, and $\lambda$ is real analytic in $(s,z,a_1)$ with $\lambda(0) = 0$. Let $\mfT$ be the reducible branching tree with offspring distribution given by~\eqref{eq:offs}.
	We have verified all requirements of Theorem~\ref{thm:tree} for $\beta=5/2$, yielding
	\begin{align}
		\label{eq:christmastree}
		\Pr{\#_2\mfT = n} \sim \frac{c(0) \bigl(\Ex{\eta} + (1 - \mu)\lambda'(0)\bigr)^{3/2}}{(1 - \mu)^{5/2}} n^{-5/2}, \qquad n \to \infty
	\end{align}
	uniformly for $(z,a_1) \in I$. By construction we have
	\[
		\Ex{q^{\#_2\mfT}} = \Exb{q^\eta \bigl(\Ex{q^{\#_2\mfT}}\bigr)^\xi}.
	\]
	Hence the power series $\zeta(y_1(R(z,a_1),z))\Ex{q^{\#_2\mfT}}$ is a solution to the equation
	\[
		u = F(R(z,a_1)q,z,a_1,u).
	\]
	By~\eqref{eq:single} the series $\mN^+(\boldsymbol{y}(R(z,a_1)q,z);a_1)$ also solves this equation. By the same arguments as in the proof of Lemma~\ref{le:scalar} the solution is unique, yielding
	\[
		\mN^+(\boldsymbol{y}(R(z,a_1)q,z);a_1) = \zeta(y_1(R(z,a_1),z))\Ex{q^{\#_2\mfT}}.
	\]
	Taking the coefficient of $q^n$ we obtain
	\[
		R(z,a_1)^n [x^n]\mN^+(\boldsymbol{y}(x,z);a_1) = \zeta(y_1(R(z,a_1),z))\Pr{\#_2\mfT = n}.
	\]
	Since $\zeta(y_1(R(z,a_1),z))c(0) = C(R(z,a_1),z,a_1)$, it follows by~\eqref{eq:christmastree} 
	\[
		[x^n]\mN^+(\boldsymbol{y}(x,z);a_1) \sim K(z,a_1) n^{-5/2} R(z,a_1)^{-n}, \qquad n \to \infty
	\]
	uniformly for $(z,a_1) \in I$ with
	\[
		K(z,a_1) := \frac{C(R(z,a_1),z,a_1) \bigl(\Ex{\eta} + (1 - \mu)\lambda'(0)\bigr)^{3/2}}{(1 - \mu)^{5/2}}.
	\]
	By Lemma~\ref{le:fk} and Lemma~\ref{le:td} the functions $\mu$ and $\Ex{\eta} + (1 - \mu)\lambda'(0)$ are continuous in $(z,a_1)$. Since $\mu < 1$ and $\Ex{\eta} + (1 - \mu)\lambda'(0) > 0$ it follows that the function $K$ is continuous and positive. Hence the proof is complete.
\end{proof}

\section{Two-connected planar graphs}

Recall that by~\eqref{eq:bed} counting unlabelled two-connected planar graphs with a directed root edge essentially reduces to counting unlabelled  planar networks. We are going to use the asymptotic formulas and concentration inequalities of the preceding sections in order to deduce counting formulas for unrooted and vertex-rooted two-connected planar graphs.

Recall that $\boldsymbol{y}(x,z) := (y_j(x,z))_{j \ge 1}$ with the coefficients given either by~\eqref{eq:ordinary} or~\eqref{eq:rooted}. For all non-negative integers $n,k \ge 0$ set
\[
	b_{n,k}(z) := [x^n a_1^k] W_{\cB}(\boldsymbol{y}(x,z);a_1,\boldsymbol{1};\boldsymbol{1}).
\]

\begin{lemma}
	\label{le:edge}
	Uniformly for  $(z,a_1)$ in some real neighbourhood of $(1,1)$ 
	\begin{align}
		\label{eq:brefme}
		\sum_{k \ge 1} k b_{n,k}(z)a_1^k \sim \frac{a_1 y_1(R(z,a_1),z)^2 K(z,a_1)}{2(1 + a_1)} n^{-5/2} R(z,a_1)^{-n}, \qquad n \to \infty.
	\end{align}
\end{lemma}
\begin{proof}
	By~\eqref{eq:bed} and~\eqref{eq:bn} 
	\begin{align*}
		\sum_{n,k \ge 0} k b_{n,k}(z)x^n a_1^k &= a_1 \frac{\partial W_{\cB}}{\partial a_1}(\boldsymbol{y}(x,z);a_1,\boldsymbol{1};\boldsymbol{1}) \\
		&= \frac{a_1 y_1(x,z)^2}{2} W_{\cB_{0,1}}^+(\boldsymbol{y}(x,z);a_1,\boldsymbol{1};\boldsymbol{1}) \\
		&= \frac{a_1 y_1(x,z)^2}{2(1 + a_1)} \bigl(1 + \mN^+(\boldsymbol{y}(x,z);a_1)\bigr).
	\end{align*}
	Using $y_1(x,z) = x y_1(1,z)$ we obtain by~\eqref{eq:net} as $n$ becomes large
	\begin{align*}
		\sum_{k \ge 1} k b_{n,k}(z)a_1^k &= \frac{a_1 y_1(1,z)^2}{2(1 + a_1)} [x^{n - 2}]\mN^+(\boldsymbol{y}(x,z);a_1) \\
		&\sim \frac{a_1 y_1(1,z)^2 K(z,a_1)}{2(1 + a_1)} n^{-5/2} R(z,a_1)^{2 - n}.
	\end{align*}
	Since $R(z,a_1)y_1(1,z) = y_1(R(z,a_1),z)$ this completes the proof.
\end{proof}

Lemma~\ref{le:edge} for $a_1 = 1$ allows us to define a random positive integer $E_n(z)$ by
\begin{align*}
	\Pr{E_n(z) = k} = \frac{k b_{n,k}(z)}{\sum_{j \ge 1} j b_{n,j}(z)}, \qquad k \ge 1
\end{align*}
for $z$ in some sufficiently small neighbourhood of $1$ and $n$ sufficiently large. This way
\[
	\Exb{\frac{n}{E_n(z)}} = \sum_{k \ge 1} \frac{n}{k}\frac{k b_{n,k}(z)}{\sum_{j \ge 1} j b_{n,j}(z)} = \frac{n \sum_{k \ge 1} b_{n,k}(z)}{\sum_{j \ge 1} j b_{n,j}(z)}.
\]
In other words
\begin{align}
	\label{eq:unmark}
	\sum_{k \ge 1} b_{n,k}(z) = \frac{1}{n}\Exb{\frac{n}{E_n(z)}} \sum_{k \ge 1} k b_{n,k}(z).
\end{align}

\begin{lemma}
	\label{le:edgeconc}
	Uniformly for all $z$ in some real neighbourhood of $1$ we have that for each $\delta > 0$ there exists $c_\delta > 0$ with
	\[
		\Prb{\Bigl|\frac{E_n(z)}{n} + \frac{1}{R(z,1)}\frac{\partial R}{\partial a_1}(z,1)\Bigr| > \delta} = O(e^{-c_\delta n}).
	\]
	
\end{lemma}
\begin{proof}
	By Lemma~\ref{le:edge} there exist a compact interval $I$ containing $1$ in its interior and some compact interval $J$ containing $0$ in its interior such that~\eqref{eq:brefme} holds uniformly for $(z, a_1) = (z, e^s)$ with $(z,s)\in I \times J$. Using $y_1(x,z) = x y_1(1,z)$ it follows that
	\begin{align*}
		\Ex{e^{sE_n(z)}} = \frac{\sum_{k \ge 1} k b_{n,k}(z)e^{sk}}{\sum_{k \ge 1} k b_{n,k}(z)} \sim \frac{2e^s}{1 + e^s} \Bigl(\frac{R(z,e^s)}{R(z,1)}\Bigr)^2 \frac{K(z,e^s)}{K(z,1)} \Bigl(\frac{R(z,1)}{R(z,e^s)}\Bigr)^n.
	\end{align*}
	We may apply Lemma~\ref{le:tilt} with parameter $\theta = z$ and $X_n(z) = E_n(z)$. Indeed,~\eqref{eq:tiltme} holds with
	\begin{align*}
		A_z(s) = \frac{2e^s}{1 + e^s} \Bigl(\frac{R(z,e^s)}{R(z,1)}\Bigr)^2 \frac{K(z,e^s)}{K(z,1)}, \qquad \lambda_z(s) = \log\frac{R(z,1)}{R(z,e^s)}.
	\end{align*}
	The function $A_z(s)$ is continuous and positive and $\lambda_z(s)$ is real analytic in $(z,s)$. Moreover, $A_z(0) = 1$, $\lambda_z(0) = 0$ and $\lambda_z'(0) = -\frac{1}{R(z,1)}\frac{\partial R}{\partial a_1}(z,1)$. Thus Lemma~\ref{le:tilt} applies and readily yields the asserted deviation inequality.
\end{proof}

\begin{lemma}
	\label{le:blocks}
	Let $R$ and $K$ be as in Theorem~\ref{thm:net}. Then uniformly for all $z$ in a  real neighbourhood of $1$
	\begin{align}
		\label{eq:blocks}
		[x^n]W_{\cB}(\boldsymbol{y}(x,z);\boldsymbol{1};\boldsymbol{1}) \sim B(z)n^{-7/2} R(z,1)^{-n}, \qquad n \to \infty, 
	\end{align}
	for a positive and continuous function $B$ given by
	\[
		B(z) = \frac{y_1(R(z,1),z)^2 K(z,1)}{4} \Bigl(-\frac{1}{R(z,1)}\frac{\partial R}{\partial a_1}(z,1)\Bigr)^{-1}.
	\]
\end{lemma}
\begin{proof}
	By~\eqref{eq:sign}  we have $-\frac{1}{R(z,1)}\frac{\partial R}{\partial a_1}(z,1)>0$ for all $z$ in some neighbourhood of~$1$. Hence by Lemma~\ref{le:edgeconc} and Lemma~\ref{le:recip} it follows that uniformly
	\[
		\Exb{\frac{n}{E_n(z)}} = \Bigl(-\frac{1}{R(z,1)}\frac{\partial R}{\partial a_1}(z,1)\Bigr)^{-1} + o(1).
	\]
	By~\eqref{eq:unmark} and Lemma~\ref{le:edge}  it follows that 
	\begin{align}
		\label{eq:aall}
		\sum_{k \ge 1} b_{n,k}(z) &\sim \frac{y_1(R(z,1),z)^2 K(z,1)}{4n} \Exb{\frac{n}{E_n(z)}} n^{-5/2} R(z,1)^{-n} \\
		&\sim B(z)n^{-7/2} R(z,1)^{-n}. \nonumber
	\end{align}
	
	It remains to treat the summand for $k=0$. Let $\epsilon > 0$ be as in Lemma~\ref{le:biw} for $x_1 = s_*$ and $a_1 = 0$. By~\eqref{eq:higher} and $y_1(s_*,1) = s_*$ it follows that there is $\delta > 0$ with
	\[
		y_1(s_* + \delta,1 + \delta) \le s_* + \epsilon, \qquad y_j(s_* + \delta,1 + \delta) \le (1 + \epsilon)^j s_j, \qquad j \ge 2.
	\]
	Hence for $0 \le z \le 1 + \delta$ we have
	\begin{align*}
		(s_* + \delta)^n b_{n,0}(z)  \le \sum_{m \ge 0} (s_* + \delta)^m b_{m,0}(1 + \delta) = W_{\cB}(\boldsymbol{y}(s_* + \delta,1 + \delta);0,\boldsymbol{1};\boldsymbol{1}) < \infty.
	\end{align*}
	Since $R(1,1) = s_*$ we have $R(z,1) \le s_* + \delta/2$ for $z$ sufficiently close to $1$. Hence uniformly
	\[
		n^{7/2} R(z,1)^n b_{n,0}(z) = O\Bigl(n^{7/2} \Bigl(\frac{s_* + \delta/2}{s_* + \delta}\Bigr)^n\Bigr) = o(1).
	\]
	Thus~\eqref{eq:aall} remains valid with the sum ranging over $k \ge 0$ instead, yielding~\eqref{eq:blocks}.
\end{proof}

\begin{corollary}
	With $B$ and $R$ defined for the setting~\eqref{eq:ordinary} we have
	\begin{align}
		\label{eq:bcount}
		b_n \sim \kappa_2 n^{-7/2}\varrho^{-n}, \qquad b_n^\bullet \sim \kappa_2^\bullet n^{-5/2}\varrho^{-n},
	\end{align}
	where
	\[
	\kappa_2 = B(1), \qquad \kappa_2^\bullet = -\frac{B(1)}{\varrho}\frac{\partial R}{\partial z}(1,1).
	\]
\end{corollary}
\begin{proof}
	In the setting~\eqref{eq:ordinary} we have $\boldsymbol{y}(x,1) = (x,x^2,\ldots)$ and $R(1,1) = \varrho$. By~\eqref{eq:blocks} it follows that
	\[
		b_n = [x^n]W_{\cB}(x,x^2,\ldots;\boldsymbol{1};\boldsymbol{1}) \sim B(1)n^{-7/2}\varrho^{-n}.
	\]
	Let $F_n$ denote the number of fixed points of a symmetry selected uniformly at random from $\Sym_{\cB}[n]$. Since $W_{\cB^\bullet} = x_1 \frac{\partial W_{\cB}}{\partial x_1}$ we have
	\[
		b_n^\bullet = \frac{1}{n!} \sum_{(G,\sigma) \in \Sym_{\cB}[n]} v_1(\sigma) = b_n\Ex{F_n}.
	\]
	By~\eqref{eq:blocks} for $z = e^s$ and $z = 1$ we obtain uniformly for $s$ in some real neighbourhood of $0$
	\begin{align*}
		\Ex{e^{sF_n}} = \frac{[x^n]W_{\cB}(xe^s,x^2,x^3,\ldots;\boldsymbol{1};\boldsymbol{1})}{b_n} \sim \frac{B(e^s)}{B(1)} \Bigl(\frac{\varrho}{R(e^s,1)}\Bigr)^n.
	\end{align*}
	Hence we may apply Lemma~\ref{le:tilt} to $F_n$ with $\lambda(s) = \log(\varrho/R(e^s,1))$. With~\eqref{eq:sign} we obtain
	\[
		\frac{F_n}{n} \convp \lambda'(0) = -\frac{1}{\varrho}\frac{\partial R}{\partial z}(1,1) > 0.
	\]
	Since $0 \le F_n/n \le 1$, it follows that
	\[
		b_n^\bullet/(n b_n) = \Ex{F_n/n} \to \lambda'(0).
	\]
	This completes the proof.
\end{proof}

\begin{corollary}
	With $B$ and $R$ defined for the setting~\eqref{eq:rooted} we have uniformly for all $z$ in a real neighbourhood of $1$
	\begin{align}
		\label{eq:derived}
		[x^n]W_{\cB'}(\boldsymbol{y}(x,z);\boldsymbol{1};\boldsymbol{1}) \sim \frac{B(z)}{R(z,1)} n^{-5/2} R(z,1)^{-n}.
	\end{align}
\end{corollary}
\begin{proof}
	In the setting~\eqref{eq:rooted} it follows from~\eqref{eq:blocks} that
	\begin{align*}
		[x^n]W_{\cB'}(\boldsymbol{y}(x,z);\boldsymbol{1};\boldsymbol{1}) &= (n + 1)[x^{n + 1}]W_{\cB}(\boldsymbol{y}(x,z);\boldsymbol{1};\boldsymbol{1}) \\
		&\sim (n + 1) B(z) (n + 1)^{-7/2} R(z,1)^{-n - 1} \\
		&\sim \frac{B(z)}{R(z,1)} n^{-5/2} R(z,1)^{-n}. \qedhere
	\end{align*}
\end{proof}

\section{Connected and arbitrary planar graphs}

Throughout this section we let
\begin{align*}
	y_1(x,z) := x, \qquad y_j(x,z) := \cC^\bullet((\rho z)^j), \qquad j \ge 2
\end{align*}
be defined as in the setting~\eqref{eq:rooted}. In particular,
\[
	R(1,1) = s_* = \cC^\bullet(\rho)
\]
by Theorem~\ref{thm:net} and~\eqref{eq:crad}. Recall from~\eqref{eq:block} that $\cC^\bullet(x) = \mathscr{E}(x,\cC^\bullet(x))$.

\subsection{An associated branching tree}

Since $\cC^\bullet(\rho) < \infty$ by~\eqref{eq:crad} we may define random non-negative integers $(\xi, \eta)$ with probability generating function
\begin{align}
	\label{eq:claw}
	\Ex{x^\xi y^\eta} = \frac{\mathscr{E}(\rho y,\cC^\bullet(\rho)x)}{\cC^\bullet(\rho)}.
\end{align}
Let $\mfT$ denote the corresponding reducible branching tree. This is precisely the tree studied by Stufler~\cite{zbMATH06918043} in the context of random graphs from general block-weighted classes. The focus of~\cite{zbMATH06918043} is on subcritical classes for which the tree is critical, whereas here for the critical class of unlabelled planar graphs we verify below that this tree is subcritical.

\begin{lemma}
	\label{le:ec}
	Let $B$ and $R$ be as in Lemma~\ref{le:blocks}. For $z$ restricted to some real neighbourhood of $1$ we have that  $\mathscr{E}(\rho z,R(z,1))$ is finite and continuous, and we have uniformly
	\begin{align}
		\label{eq:ek}
		[u^k]\mathscr{E}(\rho z,u) \sim \mathscr{E}(\rho z,R(z,1)) \frac{B(z)}{R(z,1)} k^{-5/2} R(z,1)^{-k}.
	\end{align}
\end{lemma}
\begin{proof}
	Note that
	\begin{align}
		\label{eq:efac}
		\mathscr{E}(\rho z,u) = \rho z \exp\Bigl(\sum_{i \ge 2} \frac{1}{i} W_{\cB'}\bigl((\cC^\bullet((\rho z)^{ij}))_{j \ge 1};\boldsymbol{1};\boldsymbol{1}\bigr)\Bigr) \exp\bigl(W_{\cB'}(\boldsymbol{y}(u,z);\boldsymbol{1};\boldsymbol{1})\bigr).
	\end{align}
	Let $z_0 > 1$ satisfy $(\rho z_0)^2 < \rho$. For $i \ge 2$ we may set $x = (\rho z_0)^i$ in~\eqref{eq:block}, yielding
	\[
		W_{\cB'}\bigl((\cC^\bullet((\rho z_0)^{ij}))_{j \ge 1};\boldsymbol{1};\boldsymbol{1}\bigr) \le \log\frac{\cC^\bullet((\rho z_0)^i)}{(\rho z_0)^i} = O((\rho z_0)^i), \qquad i \to \infty
	\]
	since $\cC^\bullet(x) = x + O(x^2)$ as $x \to 0$. Hence the first exponential in~\eqref{eq:efac} is analytic in a neighbourhood of $z = 1$.
	
	For the second exponential set
	\[
		P(u) := W_{\cB'}(\boldsymbol{y}(R(z,1)u,z);\boldsymbol{1};\boldsymbol{1}), \qquad G(u,v) := e^v.
	\]
	By~\eqref{eq:derived} we have uniformly for $z$ in a real neighbourhood of $1$
	\begin{align}
		\label{eq:punif}
		[u^k]P(u) = R(z,1)^k [u^k]W_{\cB'}(\boldsymbol{y}(u,z);\boldsymbol{1};\boldsymbol{1}) \sim \frac{B(z)}{R(z,1)} k^{-5/2}, \qquad k \to \infty.
	\end{align}
	Let $\epsilon > 0$ be as in Lemma~\ref{le:biw} for $x_1 = 0$ and $a_1 = 1$. Let $0 < \delta \le \epsilon$ be as in~\eqref{eq:higher}. Since $y_1(\delta,1 + \delta) = \delta$ and $y_j(\delta,1 + \delta) = y_j(s_* + \delta,1 + \delta)$ for $j \ge 2$, it follows that
	\begin{align}
		\label{eq:bext}
		W_{\cB}(\boldsymbol{y}(\delta,1 + \delta);\boldsymbol{1};\boldsymbol{1}) + W_{\cB'}(\boldsymbol{y}(\delta,1 + \delta);\boldsymbol{1};\boldsymbol{1}) < \infty.
	\end{align}
	On some neighbourhood of one the series $[u^k]W_{\cB'}(\boldsymbol{y}(u,z);\boldsymbol{1};\boldsymbol{1})$ is analytic for each $k \ge 0$. Hence $[u^k]P(u)$ is continuous in $z$. By~\eqref{eq:punif} it follows that  $P(1)$ converges uniformly in some neighbourhood of $1$. Hence $P(1)$ is continuous and $G(1 + \epsilon,P(1) + \epsilon) = e^{P(1) + \epsilon}$ remains uniformly bounded. This allows us to apply Lemma~\ref{le:comp}, yielding
	\[
		[u^k]\exp(P(u)) \sim e^{P(1)} \frac{B(z)}{R(z,1)} k^{-5/2}, \qquad k \to \infty.
	\]
	Since the first exponential in~\eqref{eq:efac} is independent of $u$ we have that $\mathscr{E}(\rho z,R(z,1))$ is finite and continuous in $z$ and
	\begin{align*}
		\frac{R(z,1)^k [u^k]\mathscr{E}(\rho z,u)}{\mathscr{E}(\rho z,R(z,1))} = e^{-P(1)} [u^k]\exp(P(u))		\sim \frac{B(z)}{R(z,1)} k^{-5/2}.
	\end{align*}
	This completes the proof.
\end{proof}

\begin{lemma}
	\label{le:coffs}
	The offspring distribution~\eqref{eq:claw} satisfies the hypotheses of Theorem~\ref{thm:tree} with $\beta = 5/2$ and $\mu := \Ex{\xi} < 1/20$. With the notation of~\eqref{eq:law} and Lemma~\ref{le:td} we have
	\begin{align}
		\label{eq:cd}
		c(0) = \frac{B(1)}{\cC^\bullet(\rho)}, \qquad H'(0) = \Ex{\eta} - \frac{1 - \mu}{\cC^\bullet(\rho)} \frac{\partial R}{\partial z}(1,1) > 1.
	\end{align}
\end{lemma}
\begin{proof}
	By~\eqref{eq:cm} we readily obtain
	\[
		\mu = \frac{\partial \mathscr{E}}{\partial u}(\rho,\cC^\bullet(\rho)) < \frac{1}{20}.
	\]
	The contribution of the link graph to $W_{\cB'}$ in~\eqref{eq:efac} readily yields
	\[
		\Pr{\xi = 0,\, \eta = 3} > 0, \qquad \Pr{\xi = 0,\, \eta = 4} > 0.
	\]
	By Lemma~\ref{le:ec} it follows that for $s$ in a real neighbourhood of $0$ the expectation $\Ex{e^{s\eta},\, \xi = k}$ is finite and continuous for all $k \ge 0$, and uniformly on that neighbourhood as $k \to \infty$
	\begin{align*}
		\Ex{e^{s\eta},\, \xi = k} &= \cC^\bullet(\rho)^{k - 1} [u^k]\mathscr{E}(\rho e^s,u) \sim \frac{\mathscr{E}(\rho e^s,R(e^s,1))}{\cC^\bullet(\rho)} \frac{B(e^s)}{R(e^s,1)} k^{-5/2} \Bigl(\frac{\cC^\bullet(\rho)}{R(e^s,1)}\Bigr)^k.
	\end{align*}
	Hence~\eqref{eq:law} holds for~\eqref{eq:claw} with
	\[
		c(s) = \frac{\mathscr{E}(\rho e^s,R(e^s,1))}{\cC^\bullet(\rho)} \frac{B(e^s)}{R(e^s,1)} >0, \qquad \lambda(s) = \log\frac{\cC^\bullet(\rho)}{R(e^s,1)}.
	\]
	The function $c$ is continuous and positive with $c(0) = \frac{B(1)}{\cC^\bullet(\rho)}$. The function $\lambda$ is real analytic and $\lambda(0) = 0$ since $R(1,1) = \cC^\bullet(\rho)$. Moreover
	\[
		\lambda'(0) = -\frac{1}{\cC^\bullet(\rho)} \frac{\partial R}{\partial z}(1,1) > 0
	\]
	by~\eqref{eq:sign}. Since $\eta \ge 1$  and $\Pr{\eta = 3}>0$ we have $\Ex{\eta}>1$. Since $\mu < 1$  it follows that $H'(0) = \Ex{\eta} + (1 - \mu)\lambda'(0) > 1$ by Lemma~\ref{le:td}. 
\end{proof}

\subsection{Rooted connected planar graphs}

As established by Stufler~\cite[Lem.~20, Eq.~(9)]{zbMATH06918043} in a more general context, the progeny of the branching tree $\mfT$ has a probability generating series that may be expressed in terms of the cycle index sum or Walsh index series of $\cC^\bullet$:
\begin{align}
		\label{eq:ctree}
		\Ex{x^{\#_1\mfT} y^{\#_2\mfT}} = \frac{W_{\cC^\bullet}(\rho yx,(\rho y)^2,(\rho y)^3,\ldots;\boldsymbol{1};\boldsymbol{1})}{\cC^\bullet(\rho)}.
\end{align}

\begin{corollary}
	\label{co:rootcount}
	With $\mu$ and $H'(0)$ as in Lemma~\ref{le:coffs}, we have 
	\begin{align*}
		c_n^\bullet \sim \kappa_1^\bullet n^{-5/2}\rho^{-n}, \qquad \kappa_1^\bullet = \frac{B(1)H'(0)^{3/2}}{(1 - \mu)^{5/2}}.
	\end{align*}
	Let $F_n$ denote the number of fixed points in a symmetry selected uniformly at random from $\Sym_{\cC^\bullet}[n]$. For each $\delta > 0$ there is a $c_\delta > 0$ such that
	\begin{align}
		\label{eq:fixed}
		\Prb{\Bigl|F_n - \frac{n}{H'(0)}\Bigr| > \delta n} = O(e^{-c_\delta n}).
	\end{align}
\end{corollary}
\begin{proof}
	Note that $\Ex{y^{\#_2\mfT}} = \frac{\cC^\bullet(\rho y)}{\cC^\bullet(\rho)}$.  By Lemma~\ref{le:coffs} we may apply Theorem~\ref{thm:tree}, yielding by~\eqref{eq:ctree}
	\begin{align*}
		\frac{\rho^n c_n^\bullet}{\cC^\bullet(\rho)} = \Pr{\#_2\mfT = n} \sim \frac{c(0)H'(0)^{3/2}}{(1 - \mu)^{5/2}} n^{-5/2} = \frac{B(1)}{\cC^\bullet(\rho)} \frac{H'(0)^{3/2}}{(1 - \mu)^{5/2}} n^{-5/2}.
	\end{align*}
	Moreover, $\Ex{x^{F_n}} = \Ex{x^{\#_1\mfT} \mid \#_2\mfT = n}$. Hence~\eqref{eq:freq} yields 
	\begin{align*}
		\Prb{\Bigl|F_n - \frac{n}{H'(0)}\Bigr| > \delta n} = \frac{\Prb{\Bigl|\#_1\mfT - \frac{n}{H'(0)}\Bigr| > \delta n,\, \#_2\mfT = n}}{\Pr{\#_2\mfT = n}} = O(n^{5/2} e^{-C_\delta n}).
	\end{align*}
	Taking $c_\delta = C_\delta/2$ verifies~\eqref{eq:fixed}.
\end{proof}

\subsection{Connected planar graphs}

Drmota, Fusy, Kang, Kraus and Ru\'e~\cite[Sec.~6.3]{MR2873207} observed in the general context of block-stable graph classes that an automorphism of a connected graph with no fixed points maps precisely one block of the graph to itself, and consequently
\begin{align}
	\label{eq:centre}
	W_{\cC}(0,x^2,x^3,\ldots;\boldsymbol{1};\boldsymbol{1}) = W_{\cB}(0,\cC^\bullet(x^2),\cC^\bullet(x^3),\ldots;\boldsymbol{1};\boldsymbol{1}).
\end{align}

\begin{lemma}
	\label{le:lce}
	For some $x_0>1$
	\[
		[x^n] W_{\cC}(0,x^2,x^3,\ldots;\boldsymbol{1};\boldsymbol{1}) = O((\rho x_0)^{-n}), \qquad n \to \infty.
	\]
\end{lemma}
\begin{proof}
	Let $\delta > 0$ be as in~\eqref{eq:bext} and set $x_0 := 1 + \delta$. By~\eqref{eq:centre} it follows that
	\begin{align*}
		(\rho x_0)^n [x^n] W_{\cC}(0,x^2,x^3,\ldots;\boldsymbol{1};\boldsymbol{1}) \le W_{\cB}(\boldsymbol{y}(0,x_0);\boldsymbol{1};\boldsymbol{1}) \le W_{\cB}(\boldsymbol{y}(\delta,x_0);\boldsymbol{1};\boldsymbol{1}) < \infty.
	\end{align*}
\end{proof}

\begin{corollary}
	\label{co:conne}
	We have
	\begin{align*}
		c_n \sim \kappa_1 n^{-7/2}\rho^{-n}, \qquad \kappa_1 = H'(0)\kappa_1^\bullet.
	\end{align*}
\end{corollary}
\begin{proof}
	Let $F_n$ be as in Corollary~\ref{co:rootcount}. Since $W_{\cC^\bullet} = x_1 \frac{\partial W_{\cC}}{\partial x_1}$ we have
	\begin{align*}
		c_n^\bullet \Exb{\frac{1}{F_n}} = \sum_{k = 1}^n [x^n z^k] W_{\cC}(xz,x^2,x^3,\ldots;\boldsymbol{1};\boldsymbol{1}) = c_n - [x^n] W_{\cC}(0,x^2,x^3,\ldots;\boldsymbol{1};\boldsymbol{1}).
	\end{align*}
	By~\eqref{eq:fixed} and Lemma~\ref{le:recip} we have $\Exb{\frac{n}{F_n}} = H'(0) + o(1)$. Hence by  Lemma~\ref{le:lce} and Corollary~\ref{co:rootcount} it follows that for some $x_0 > 1$
	\begin{align*}
		c_n &= \frac{c_n^\bullet}{n} \Exb{\frac{n}{F_n}} + O((\rho x_0)^{-n}) \sim H'(0)\kappa_1^\bullet n^{-7/2}\rho^{-n}.
	\end{align*}
\end{proof}

\subsection{Arbitrary planar graphs}

The ordinary generating series $\cG(x) := \sum_{n \ge 0} g_n x^n$ of arbitrary planar graphs is related to the ordinary generating series $\cC(x)$ of connected planar graphs via the multiset relation
\begin{align*}
	\cG(x) = \exp\Bigl(\sum_{j \ge 1} \frac{\cC(x^j)}{j}\Bigr).
\end{align*}

By Corollary~\ref{co:conne} a general result by Stufler~\cite[Lem.~3.2]{zbMATH07359155} applies, yielding
\begin{align}
	\label{eq:endboss}
	g_n \sim \cG(\rho)c_n.
\end{align}
The asymptotic formulas for $b_n$ and $b_n^\bullet$ are given by~\eqref{eq:bcount} and those for $c_n^\bullet$ and $c_n$ by Corollaries~\ref{co:rootcount} and~\ref{co:conne}. With this the proof of Theorem~\ref{te:main} is complete.  

We may also determine the limiting distribution of the component sizes. Let $G_n$ denote a uniform random unlabelled planar graph on $n$ vertices. Let $\mathrm{frag}(G_n)$ denote the \emph{fragment} obtained by deleting a single (arbitrarily chosen) largest connected component of $G_n$. By Stufler~\cite[Thm.~3.1]{zbMATH07359155} the asymptotic formula $c_n \sim \kappa_1 n^{-7/2}\rho^{-n}$ implies that 
\[
	\mathrm{frag}(G_n) \convd G
\]
with $G$ denoting the Boltzmann geometric random graph introduced by McDiarmid~\cite[Sec.~6.4]{zbMATH06751659}. Its distribution is given by
\[
	\Pr{G = H} = \frac{\rho^{|H|}}{\cG(\rho)}
\]
for each unlabelled planar graph $H$, including the empty graph. In particular, 
\[
	\Pr{G_n \text{ is connected}} \to 1/\cG(\rho).
\]

\section*{Acknowledgement}
The computational results have been achieved using the Austrian Scientific Computing (ASC) infrastructure. This research was funded in part by the Austrian Science Fund (FWF) 10.55776/F1002 and 10.55776/PAT6732623. For open access purposes, the author has applied a CC BY public copyright licence to any author-accepted manuscript version arising from this submission.

\bibliographystyle{abbrv}
\bibliography{uplanar}

\begin{thebibliography}{10}

\bibitem{zbMATH07163694}
S.~Asmussen and S.~Foss.
\newblock Regular variation in a fixed-point problem for single- and
  multi-class branching processes and queues.
\newblock {\em Adv. Appl. Probab.}, 50(A):47--61, 2018.

\bibitem{zbMATH05799449}
J.~P. Bell, S.~N. Burris, and K.~A. Yeats.
\newblock Characteristic points of recursive systems.
\newblock {\em Electron. J. Comb.}, 17(1):34, 2010.
\newblock Id/No r121.

\bibitem{MR1946145}
E.~A. Bender, Z.~Gao, and N.~C. Wormald.
\newblock The number of labeled 2-connected planar graphs.
\newblock {\em Electron. J. Combin.}, 9(1):Research Paper 43, 13, 2002.

\bibitem{zbMATH03836076}
E.~A. Bender and L.~B. Richmond.
\newblock The asymptotic enumeration of rooted convex polyhedra.
\newblock {\em J. Comb. Theory, Ser. B}, 36:276--283, 1984.

\bibitem{zbMATH03897726}
E.~A. Bender and N.~C. Wormald.
\newblock Almost all convex polyhedra are asymmetric.
\newblock {\em Can. J. Math.}, 37:854--871, 1985.

\bibitem{zbMATH04059436}
E.~A. Bender and N.~C. Wormald.
\newblock The number of rooted convex polyhedra.
\newblock {\em Can. Math. Bull.}, 31(1):99--102, 1988.

\bibitem{MR1629341}
F.~Bergeron, G.~Labelle, and P.~Leroux.
\newblock {\em Combinatorial species and tree-like structures}, volume~67 of
  {\em Encyclopedia of Mathematics and its Applications}.
\newblock Cambridge University Press, Cambridge, 1998.
\newblock Translated from the 1994 French original by Margaret Readdy, With a
  foreword by Gian-Carlo Rota.

\bibitem{MR2350456}
M.~Bodirsky, {\'E}.~Fusy, M.~Kang, and S.~Vigerske.
\newblock Enumeration and asymptotic properties of unlabeled outerplanar
  graphs.
\newblock {\em Electron. J. Combin.}, 14(1):Research Paper 66, 24, 2007.

\bibitem{zbMATH05255661}
M.~Bodirsky, C.~Gr{\"o}pl, and M.~Kang.
\newblock Generating unlabeled connected cubic planar graphs uniformly at
  random.
\newblock {\em Random Struct. Algorithms}, 32(2):157--180, 2008.

\bibitem{MR168485}
W.~G. Brown.
\newblock Enumeration of triangulations of the disk.
\newblock {\em Proc. London Math. Soc. (3)}, 14:746--768, 1964.

\bibitem{MR2465772}
G.~Chapuy, E.~Fusy, M.~Kang, and B.~Shoilekova.
\newblock A complete grammar for decomposing a family of graphs into
  3-connected components.
\newblock {\em Electron. J. Combin.}, 15(1):Research Paper 148, 39, 2008.

\bibitem{MR2571413}
A.~Dembo and O.~Zeitouni.
\newblock {\em Large deviations techniques and applications}, volume~38 of {\em
  Stochastic Modelling and Applied Probability}.
\newblock Springer-Verlag, Berlin, 2010.
\newblock Corrected reprint of the second (1998) edition.

\bibitem{MR1393702}
A.~Denise, M.~Vasconcellos, and D.~J.~A. Welsh.
\newblock The random planar graph.
\newblock {\em Congr. Numer.}, 113:61--79, 1996.
\newblock Festschrift for C. St. J. A. Nash-Williams.

\bibitem{MR2440928}
D.~Denisov, A.~B. Dieker, and V.~Shneer.
\newblock Large deviations for random walks under subexponentiality: the
  big-jump domain.
\newblock {\em Ann. Probab.}, 36(5):1946--1991, 2008.

\bibitem{MR2873207}
M.~Drmota, {\'E}.~Fusy, M.~Kang, V.~Kraus, and J.~Ru{\'e}.
\newblock Asymptotic study of subcritical graph classes.
\newblock {\em SIAM J. Discrete Math.}, 25(4):1615--1651, 2011.

\bibitem{MR2483235}
P.~Flajolet and R.~Sedgewick.
\newblock {\em Analytic combinatorics}.
\newblock Cambridge University Press, Cambridge, 2009.

\bibitem{MR3097424}
S.~Foss, D.~Korshunov, and S.~Zachary.
\newblock {\em An introduction to heavy-tailed and subexponential
  distributions}.
\newblock Springer Series in Operations Research and Financial Engineering.
  Springer, New York, second edition, 2013.

\bibitem{zbMATH05564308}
A.~Gagarin, G.~Labelle, P.~Leroux, and T.~Walsh.
\newblock Structure and enumeration of two-connected graphs with prescribed
  three-connected components.
\newblock {\em Adv. Appl. Math.}, 43(1):46--74, 2009.

\bibitem{MR2524178}
A.~Gagarin, G.~Labelle, P.~Leroux, and T.~Walsh.
\newblock Structure and enumeration of two-connected graphs with prescribed
  three-connected components.
\newblock {\em Adv. in Appl. Math.}, 43(1):46--74, 2009.

\bibitem{MR2047234}
S.~Gerke and C.~McDiarmid.
\newblock On the number of edges in random planar graphs.
\newblock {\em Combin. Probab. Comput.}, 13(2):165--183, 2004.

\bibitem{zbMATH05859407}
O.~Gim{\'e}nez and M.~Noy.
\newblock Asymptotic enumeration and limit laws of planar graphs.
\newblock {\em J. Am. Math. Soc.}, 22(2):309--329, 2009.

\bibitem{zbMATH03110757}
F.~Harary.
\newblock The number of linear, directed, rooted and connected graphs.
\newblock {\em Trans. Am. Math. Soc.}, 78:445--463, 1955.

\bibitem{zbMATH03155303}
F.~Harary.
\newblock Unsolved problems in the enumeration of graphs.
\newblock {\em Publ. Math. Inst. Hung. Acad. Sci., Ser. A}, 5:63--95, 1960.

\bibitem{zbMATH01199954}
H.-K. Hwang.
\newblock On convergence rates in the central limit theorems for combinatorial
  structures.
\newblock {\em Eur. J. Comb.}, 19(3):329--343, 1998.

\bibitem{MR2908619}
S.~Janson.
\newblock Simply generated trees, conditioned {G}alton-{W}atson trees, random
  allocations and condensation.
\newblock {\em Probab. Surv.}, 9:103--252, 2012.

\bibitem{zbMATH06841878}
M.~Kang and P.~Spr{\"u}ssel.
\newblock Symmetries of unlabelled planar triangulations.
\newblock {\em Electron. J. Comb.}, 25(1):38, 2018.
\newblock Id/No p1.34.

\bibitem{zbMATH04055646}
V.~A. Liskovets and T.~R. Walsh.
\newblock Ten steps to counting planar graphs.
\newblock Combinatorics, graph theory, and computing, {Proc}. 18th {Southeast}.
  {Conf}., {Boca} {Raton}/{Fl}. 1987, {Congr}. {Numerantium} 60, 269-277
  (1987)., 1987.

\bibitem{MR2418771}
C.~McDiarmid.
\newblock Random graphs on surfaces.
\newblock {\em J. Combin. Theory Ser. B}, 98(4):778--797, 2008.

\bibitem{zbMATH06751659}
C.~McDiarmid.
\newblock On random graphs from a minor-closed class.
\newblock In {\em Random graphs, geometry and asymptotic structure}, pages
  102--120. Cambridge: Cambridge University Press, 2016.

\bibitem{MR0218275}
R.~C. Mullin and P.~J. Schellenberg.
\newblock The enumeration of {$c$}-nets via quadrangulations.
\newblock {\em J. Combinatorial Theory}, 4:259--276, 1968.

\bibitem{MR3727618}
M.~Noy.
\newblock Random planar graphs and beyond.
\newblock In {\em Proceedings of the {I}nternational {C}ongress of
  {M}athematicians---{S}eoul 2014. {V}ol. {IV}}, pages 407--430. Kyung Moon Sa,
  Seoul, 2014.

\bibitem{zbMATH07680235}
M.~Noy, C.~Requil{\'e}, and J.~Ru{\'e}.
\newblock Enumeration of labelled 4-regular planar graphs. {II}: {Asymptotics}.
\newblock {\em Eur. J. Comb.}, 110:19, 2023.
\newblock Id/No 103661.

\bibitem{MR1973264}
D.~Osthus, H.~J. Pr\"{o}mel, and A.~Taraz.
\newblock On random planar graphs, the number of planar graphs and their
  triangulations.
\newblock {\em J. Combin. Theory Ser. B}, 88(1):119--134, 2003.

\bibitem{zbMATH03781197}
L.~B. Richmond and N.~C. Wormald.
\newblock The asymptotic number of convex polyhedra.
\newblock {\em Trans. Am. Math. Soc.}, 273:721--735, 1982.

\bibitem{zbMATH06918043}
B.~Stufler.
\newblock Random enriched trees with applications to random graphs.
\newblock {\em Electron. J. Comb.}, 25(3):81, 2018.
\newblock Id/No p3.11.

\bibitem{zbMATH07359155}
B.~Stufler.
\newblock Unlabelled {Gibbs} partitions.
\newblock {\em Comb. Probab. Comput.}, 29(2):293--309, 2020.

\bibitem{zbMATH07665039}
B.~Stufler.
\newblock Local convergence of random planar graphs.
\newblock {\em J. Eur. Math. Soc. (JEMS)}, 25(1):1--73, 2023.

\bibitem{Stufler2026Cubic}
B.~Stufler.
\newblock Asymptotic enumeration of unlabelled cubic planar graphs.
\newblock {\em arXiv:2606.17992}, 2026.

\bibitem{MR130841}
W.~T. Tutte.
\newblock A census of planar triangulations.
\newblock {\em Canadian J. Math.}, 14:21--38, 1962.

\bibitem{zbMATH03187384}
W.~T. Tutte.
\newblock A census of planar maps.
\newblock {\em Can. J. Math.}, 15:249--271, 1963.

\bibitem{MR0146823}
W.~T. Tutte.
\newblock A census of planar maps.
\newblock {\em Canad. J. Math.}, 15:249--271, 1963.

\bibitem{zbMATH03702699}
T.~R.~S. Walsh.
\newblock Counting unlabelled three-connected and homeomorphically irreducible
  two- connected graphs.
\newblock {\em J. Comb. Theory, Ser. B}, 32:12--32, 1982.

\bibitem{zbMATH03008955}
H.~Whitney.
\newblock 2-isomorphic graphs.
\newblock {\em Am. J. Math.}, 55:245--254, 1933.

\end{thebibliography}

\end{document}